\documentclass[psamsfonts]{amsart}
\usepackage{amssymb,amsfonts,array}
\usepackage{stmaryrd}
\usepackage{amsmath}
\usepackage{tikz-cd}
\usepackage{graphicx}
\usepackage{mathtools}
\usepackage{tabulary}
\usepackage[all,arc]{xy}
\usepackage{enumerate}
\usepackage{easyReview}
\usepackage{mathrsfs}
\usepackage{xcolor}

\usepackage[hidelinks]{hyperref}
\hypersetup{
colorlinks=true,
linkcolor=blue,
filecolor=blue,
urlcolor=blue,
citecolor=cyan}

\usepackage{bm}
\usepackage{bbm}
\usepackage{dsfont}
\usepackage{pgfplots}
\usepackage{tikz}
\usepackage{multirow}
\usetikzlibrary{cd,shapes,arrows,positioning,calc}
\usepackage{tikz}
\usetikzlibrary{intersections,through,backgrounds}
\usepackage{tkz-base}
\usepackage{tkz-euclide}
\usepackage{geometry}
\usepackage[OT2,T1]{fontenc}
\DeclareSymbolFont{cyrletters}{OT2}{wncyr}{m}{n}
\DeclareMathSymbol{\Sha}{\mathalpha}{cyrletters}{"58}

\newtheorem{thm}{Theorem}[section]

\newtheorem{prop}[thm]{Proposition}
\newtheorem{lemma}[thm]{Lemma}

\theoremstyle{definition}
\newtheorem{defn}[thm]{Definition}

\newtheorem{remark}[thm]{Remark}
\newtheorem{Constr}[thm]{Construction}

\theoremstyle{remark}

\newcommand{\AAA}{\mathbb{A}}
\newcommand{\BB}{\mathbb{B}}
\newcommand{\FF}{\mathbb{F}}
\newcommand{\CC}{\mathbb{C}}
\newcommand{\TT}{\mathbb{T}}
\newcommand{\QQ}{\mathbb{Q}}
\newcommand{\GG}{\mathbb{G}}
\newcommand{\RR}{\mathbb{R}}

\newcommand{\ZZ}{\mathbb{Z}}
\newcommand{\LL}{\mathbb{L}}

\newcommand{\XX}{\mathbb{X}}

\newcommand{\cA}{\mathcal{A}}

\newcommand{\cO}{\mathcal{O}}
\newcommand{\cE}{\mathcal{E}}
\newcommand{\cG}{\mathcal{G}}
\newcommand{\cS}{\mathcal{S}}
\newcommand{\cW}{\mathcal{W}}
\newcommand{\cH}{\mathcal{H}}
\newcommand{\cF}{\mathcal{F}}
\newcommand{\cK}{\mathcal{K}}
\newcommand{\cI}{\mathcal{I}}
\newcommand{\cU}{\mathcal{U}}

\newcommand{\cP}{\mathcal{P}}
\newcommand{\cX}{\mathcal{X}}
\newcommand{\cZ}{\mathcal{Z}}

\newcommand{\sE}{\mathsf{E}}
\newcommand{\sV}{\mathsf{V}}
\newcommand{\sF}{\mathsf{F}}

\newcommand{\sD}{\mathsf{D}}
\newcommand{\sG}{\mathsf{G}}
\newcommand{\sX}{\mathsf{X}}

\newcommand{\sK}{\mathsf{K}}
\newcommand{\sI}{\mathsf{I}}

\newcommand{\op}{\mathrm{op}}

\newcommand{\Hk}{\mathrm{Hk}}
\newcommand{\Nt}{\mathrm{Nt}}
\newcommand{\Sh}{\mathrm{Sh}}
\newcommand{\Igs}{\mathrm{Igs}}
\newcommand{\Aff}{\mathrm{Aff}}
\newcommand{\perf}{\mathrm{perf}}
\newcommand{\Frob}{\mathrm{Frob}}
\newcommand{\Isoc}{\mathrm{Isoc}}

\newcommand{\Sht}{\mathrm{Sht}}
\newcommand{\Gal}{\mathrm{Gal}}

\newcommand{\Rep}{\mathrm{Rep}}
\newcommand{\Ind}{\mathrm{Ind}}
\newcommand{\Pro}{\mathrm{Pro}}

\newcommand{\std}{\mathrm{std}}
\newcommand{\loc}{\mathrm{loc}}
\newcommand{\End}{\mathrm{End}}
\newcommand{\Hom}{\mathrm{Hom}}
\newcommand{\Adm}{\mathrm{Adm}}

\newcommand{\GL}{\mathrm{GL}}
\newcommand{\diag}{\mathrm{diag}}

\newcommand{\Loc}{\mathrm{Loc}}
\newcommand{\unip}{\mathrm{unip}}
\newcommand{\Shv}{\mathrm{Shv}}
\newcommand{\Coh}{\mathrm{Coh}}

\newcommand{\CohSpr}{\mathrm{CohSpr}}

\newcommand{\spec}{\mathrm{spec}}

\newcommand{\coker}{\mathrm{coker}}
\newcommand{\Cone}{\mathrm{Cone}}
\newcommand{\Aut}{\mathrm{Aut}}
\newcommand{\ext}{\mathrm{ext}}
\newcommand{\LR}{\mathrm{LR}}
\newcommand{\CH}{\mathrm{CH}}
\newcommand{\Spa}{\mathrm{Spa}}
\newcommand{\Spd}{\mathrm{Spd}}
\newcommand{\ULA}{\mathrm{ULA}}
\newcommand{\corr}{\mathrm{corr}}

\newcommand{\glob}{\mathrm{glob}}

\newcommand{\ord}{\mathrm{ord}}
\newcommand{\unr}{\mathrm{unr}}
\newcommand{\St}{\mathrm{st}}

\newcommand{\Res}{\mathrm{Res}}

\newcommand{\Spec}{\operatorname{Spec}}

\title{Arithmetic level raising theorem for some unitary Shimura varieties mod $p$ II}
\author{Zijie Tao}
\address{University of Michigan}
\email{zijietao@umich.edu}

\begin{document}

\maketitle
\begin{abstract}
    Based on the generalized Ihara lemma \cite{Yan25}, we give a categorical proof of the arithmetic level raising theorem for a kind of even dimensional unitary Shimura varieties. This greatly generalizes the result of \cite{Tao24}, which only prove the theorem for a specific unitary Shimura variety of dimension $4.$
\end{abstract}
\tableofcontents
\section{Introduction}
Let \(Y\) be a smooth projective variety over a number field \(F\), and set
\(V_\ell=H^{2r-j-1}_{\mathrm{\acute{e}t}}(Y_{\overline F},\mathbf Q_\ell(r))\)
for \(0\leq j\leq 2r-1\). In \cite[Conjecture 5.3]{BK90}, it is conjectured that the \(\ell\)-adic regulator induces an isomorphism $\mathrm{CH}^r(Y,j)\otimes\mathbf Q_\ell\simeq H^1_g(F,V_\ell)$ 
under which the classes integral at all finite places correspond to
\(H^1_f(F,V_\ell)\). For \(j=0\), the regulator map is the usual Abel--Jacobi map when restricting to the homologically trivial cycles. Furthermore, given a pure motive $M$ of weight $-1$ over a number field $F$ satisfying $M\simeq M^\vee(1),$ it is conjectured in \cite{Nek06} that $$\ord_{s=0}L(M,s)=\dim_{E_\lambda}H_f^1(F,M_\lambda),$$ where $E$ is the coefficient field and $M_\lambda$ is the $\lambda$-adic realization of $M.$ A version of Abel-Jacobi map on special fibers can be used to prove such a conjecture as in \cite{LT20} and \cite{LTX+22}.
In this paper, we study a related map for \(j=1\) with finite coefficients. Several related works have been done before as in \cite{Zho23} and \cite{Tao24}. It is expected that this can be used to prove a relation between the order of the $L$-function of a pure motive $M$ at zero and the dimension of the the unramified Galois cohomology of the \'etale realization of $M.$ However, in this case, the weight of $M$ is $-2$ and we do not focus on the value of the $L$-function at the central point, i.e. at $\frac{w+1}{2}=-\frac{1}{2},$ but at $0,$ which is $\frac{1}{2}$ away from the central point.

In this paper, let $\sF^+$ be a totally real field and $\sE_0$ be a imaginary quadratic field. Let $\sF=\sF^+\sE_0$ be a CM quadratic extension over $\sF^+.$ Let $\sD$ be a division algebra over $\sF$ of dimension $n^2$ equipped with an involution $*$ by viewing it as the endomorphism ring of $V=\sD^\op$ as $\sD^\op$-module. Associated to the pair $(\sD,*),$ we can define a unitary similitude group $\sG$ over $\QQ.$ Furthermore, following \cite{Kot92}, we can associate it with a PEL type Shimura datum $(\sG,\sX).$ 

Fix a prime $p$ that splits in $\sE_0$ such that there exists an unramified finite place $v$ of $\sF$ above $p.$ Denote by $\mathfrak{p}$ (resp. $v^+$) the place of $\sE_0$ (resp. $\sF^+$) lying below $v.$ Then $v^+$ splits into $v$ and $v^c$ in $\sF.$ Also assume that $\sD$ splits at $v$ and $v^c.$ 
Then there is a natural isomorphism:
\[
\mathsf{G}(\mathbb{Q}_p)
\cong \mathbb{Q}_p^{\times}
\times \mathrm{GL}_n(\mathsf{F}_v)
\times \prod_{\substack{w \mid \mathfrak{p} \\ w \neq v}}
\mathsf{D}_{\mathsf{F}_w}^{\times}.
\]
Assume $F=\sF_v$ and $k_F$ be its residue field. Let $q=|k_F|.$ This gives a decomposition $\sG_{\QQ_p}\simeq G_0\times H$ with $H$ a connected reductive group over $\QQ_p$ and $G_0:=\Res_{F/\QQ_p}\GL_n.$
Fix a neat open compact subgroup $K^p=\prod_{r\neq p}K_r\subseteq \sG(\AAA_f^p)$ and an Iwahori subgroup $K_p^v\subseteq H(\QQ_p).$  Let $\sK_v=\GL_n(O_F)\subseteq \GL_n(F)$ be a hyperspecial subgroup and $\sI\subseteq \GL_n(F)$ be the Iwahori subgroup as the preimage of the upper-triangular Borel subgroup under the reduction map. Let $K_v\subseteq \GL_n(F)$ be an open compact subgroup which can be either $\sK_v$ or $\sI.$ Let $K=K_vK^v_pK^p.$
Suppose $\sF_v\neq \QQ_p,$ then pick two embeddings $\tau^\circ,\tau^\bullet:\sF^+\hookrightarrow \overline\QQ_p$ that induces the valuation $v^+$ on $\sF^+.$ Denote $(\sG_1,\sX_1)$ to be the Shimura datum when $(\sD,*)$ has signature $(1,n-1)$ at $\tau^\circ,$ $(n-1,1)$ at $\tau^\bullet$ and $(0,n)$ at other places of $\sF_+.$ Denote $(\sG_0,\sX_0)$ to be the Shimura datum when $(\sD,*)$ has signature $(0,n)$ at $\tau^\circ,$ $(n,0)$ at $\tau^\bullet$ and $(0,n)$ at other places of $\sF_+.$
 For the Shimura datum $(\sG,\sX)=(\sG_0,\sX_0), (\sG_1,\sX_1),$  there is a smooth and proper unitary Shimura variety $\Sh_K(\sG,\sX)$ defined over a number field $\sE.$ After fixing a prime $\wp$ of $\sE,$ there exists a canonical integral model $\mathscr{S}_K(\sG,\sX)$ defined over $O_{\sE_\wp},$ which is proper and is smooth if $K_v=\sK_v.$

By \cite{Kot92}, there is an extended Shimura variety $\Sh^{\ext}_K(\sG_1,\sX_1)$ over $\sE$ which is disjoint union of $\Sh_K(\sG_1,\sX_1).$ Denote the canonical integral model over $O_F$ and special fiber over $k_F$ by $\mathscr{S}_K^{\ext}(\sG_1,\sX_1)$ and $\overline{\Sh}_K^{\ext}(\sG_1,\sX_1)$ respectively. Let $k=\overline{\FF}_p.$ Denote by $\overline{\Sh}_K^{\ext}(\sG_1,\sX_1)$ the special fiber over $k_F$ and $\overline{\Sh}_K^{\ext}(\sG_1,\sX_1)_k$ the geometric special fiber over $k.$ After interpreting $\overline{\Sh}_K^{\ext}(\sG_1,\sX_1)$ as a moduli space of abelian varieties as in \cite{Kot92}, denote its basic locus by $\overline{\Sh}_K^{\ext}(\sG_1,\sX_1)_{b_1}.$ The dimension of $\overline{\Sh}_K^{\ext}(\sG_1,\sX_1)$ is $2n-2.$ The dimension of $\overline{\Sh}_K^{\ext}(\sG_1,\sX_1)_{b_1}$ is $n-1.$

Now let $K_v=\sK_v.$ Recall the higher chow groups defined in \cite{Blo86a,Blo86b}.  We focus on $\CH^n(\overline{\Sh}_K^{\ext}(\sG_1,\sX_1),1,\Lambda)$ and $\CH^1(\overline{\Sh}_K^{\ext}(\sG_1,\sX_1)_{b_1},1,\Lambda).$ Here $\Lambda=\overline{\FF}_\ell.$ By the natural cycle class map and proper pushforward, we get 
$$\mathrm{Cycl}:\CH^n(\overline{\Sh}_{K}^{\ext}(\sG_1,\sX_1),1,\Lambda)\rightarrow H^{2n-1}_{\acute{e}t}(\overline{\Sh}_{K}^{\ext}(\sG_1,\sX_1),\Lambda(n))$$ and $$
\mathrm{Gys}:\CH^1(\overline{\Sh}_K^{\ext}(\sG_1,\sX_1)_{b_1},1,\Lambda)\rightarrow \CH^n(\overline{\Sh}_{K}^{\ext}(\sG_1,\sX_1),1,\Lambda).$$ 
Then $\mathrm{Cycl}\circ\mathrm{Gys}$ gives a map 
$$
\CH^1(\overline{\Sh}_K^{\ext}(\sG_1,\sX_1)_{b_1},1,\Lambda)\rightarrow H^{2n-1}_{\acute{e}t}(\overline{\Sh}_{K}^{\ext}(\sG_1,\sX_1),\Lambda(n)).
$$
More assumption is needed to pass the map to $H^1(k_F,H^{2n-2}_{\acute{e}t}(\overline{\Sh}_{K}^{\ext}(\sG_1,\sX_1)_{k},\Lambda(n))).$ Fix a finite set $S$ of primes of $\QQ$ such that $\sF$ and $\sG$ are unramified away from $S$ and $K^S=\prod_{r\notin S}K_r$ is a product of hyperspecial subgroups. Also assume that $p,\ell\in S.$ Then we can define the abstract Hecke algebra $\mathbb{T}^{S}
:= \bigotimes_{r \notin S}^{\prime}\Lambda\bigl[K_r \backslash \sG(\mathbb{Q}_r) / K_r\bigr].$ Choose a maximal ideal $\mathfrak{m}\subseteq \TT^S$ which is cohomologically generic to be defined in Definition~\ref{G:cohomological generic}. Then by \cite[Theorem 1.5]{YZ25}, $H^{i}_{\acute{e}t}(\overline{\Sh}_{K}^{\ext}(\sG_1,\sX_1)_{k},\Lambda(n))_\mathfrak{m}$ is nonzero if and only if $i=2n-2.$ After localizing at $\mathfrak{m}$ and using Hochschild-Serre spectral sequence, there is a so-called level-raising map
$$
\LR:\CH^1(\overline{\Sh}_K^{\ext}(\sG_1,\sX_1)_{b_1},1,\Lambda)_\mathfrak{m}\rightarrow H^1(k_F,H^{2n-2}_{\acute{e}t}(\overline{\Sh}_{K}^{\ext}(\sG_1,\sX_1)_{k},\Lambda(n))_{\mathfrak{m}}).
$$
Note that for arbitrary maximal ideal $\mathfrak{m}\subseteq \TT^S,$ if $\mathrm{R}\Gamma(\Sh_{K^v}^{\mathrm{ext}}(\sG_0,\sX_0)_{\overline{\QQ}_p},\Lambda)_\mathfrak{m}\neq 0,$ we can associate a Galois representation $\rho_\mathfrak{m}:\Gal(\overline{F}/F)\rightarrow \GL_n(\Lambda),$ which is unramified if $\mathrm{R}\Gamma(\Sh_{K^v\sK_v}^{\mathrm{ext}}(\sG_0,\sX_0)_{\overline{\QQ}_p},\Lambda)_\mathfrak{m}\neq 0$ by \cite[Proposition 2.4]{Yan25} and \cite[Proposition 2.9]{Yan25}.

To study the map $\LR,$ we need to understand the cohomology of unitary Shimura varieties. Here we apply the method in \cite{Yan25}.
Let $\mu_1$ be the Hodge cocharacter associated to $(\sG_1,\sX_1)$ and $\mu_{1,1}$ and $\mu_{1,2}$ be its projection to $G_0$ and $H$ after fixing an isomorphism $\iota_p:\CC\simeq \overline{\QQ}_p.$ Let $\overline{\Sh}_{K}^{\ext}(\sG_1,\sX_1)_{k}^{\perf}$ be the perfection of $\overline{\Sh}_{K}^{\ext}(\sG_1,\sX_1)_{k}.$ Similar to \cite[Proposition 4.3]{Yan25}, there exist perfect stacks $\Igs_{K^v}^1,\Sht^\loc_{\cK_v,\mu_{1,1}}$ and $\Isoc_{G_0,\leq \mu_{1,1}^*}$ such that $\overline{\Sh}_{K}^{\ext}(\sG_1,\sX_1)_{k}^{\perf}\simeq \Igs_{K^v}^1\times_{\Isoc_{G_0,\leq \mu_{1,1}^*}}\Sht^\loc_{\cK_v,\mu_{1,1}}.$ Here $\cK_v$ is the hyperspecial group scheme over $\ZZ_p$ determined by $\sK_v.$ $\Igs_{K^v}^1$ parametrizes points of $\overline{\Sh}_{K}^{\ext}(\sG_1,\sX_1)_{k}^{\perf}$ up to quasi-isogeny which only depend on $K^v$ with an extra isomorphism on $H$-isocrstals and $\Sht^\loc_{\cK_v}$ can be viewed as moduli space of $p$-divisible groups and $\Isoc_{G_0,\leq \mu_{1,1}^*}$ can be viewed as moduli space of $G_0$-isocrystals. Denote by $\Frob_v,\Frob_{\Igs_{K^v}^1},\Frob_{\Sht^\loc_{\cK_v,\mu_{1,1}}}$ the Frobenius action on $\overline{\Sh}_{K}^{\ext}(\sG_1,\sX_1)_{k}^{\perf},\Igs_{K^v}^1,\Sht^\loc_{\cK_v,\mu_{1,1}}$ respectively. Then $\Frob_v=\Frob_{\Igs_{K^v}^1}\times \Frob_{\Sht^\loc_{\cK_v,\mu_{1,1}}}.$ Let $\cH^v=\Lambda[K^v_p\backslash G(F)/K^v_p]$ and $T_{(p^{-[F:\QQ_p]},1)}:=\mathbbm{1}_{K^v_p(p^{-[F:\QQ_p]},1)K^v_p}\in \cH^v.$
By the moduli interpretation above, $\Frob_{\Igs_{K^v}^1}$ acts on $\mathrm{R}\Gamma(\Sh_{K^v\sK_v}^{\mathrm{ext}}(\sG_a,\sX_a)_k,\Lambda)$ by $T_{(p^{-[F:\QQ_p]},1)}$ for $a=0,1.$

Let $G=\GL_n$ defined over $F.$ Take $B$ the Borel subgroup of $G$ consisting of upper triangular matrices and $T$ be the maximal split torus of $B.$ Fix a pinning $(B,T,e)$ of $G$ and let $\hat G$ be the dual group of $G.$ Take $\sI$ to be the Iwahori subgroup of $G(F)$ as the preimage of $B(k_F)$ under reduction. Fix a pinning $(\hat B,\hat T,\hat e)$ of $\hat G$ by $\hat B\simeq B, \hat T\simeq T$ under the isomorphism $\hat G\simeq \GL_n.$

Note that $q^{\frac{1-n}{2}}\rho_\mathfrak{m}(\Frob_v)^{\mathrm{ss}}$ defines an element $\xi_{\mathfrak{m},v}\in (\hat T\sslash W)(\Lambda).$ Let \(E_{\xi_{\mathfrak{m},v}}\subseteq\Lambda^\times\) be the set of eigenvalues of an element in the conjugacy class \(\xi\). Define a set $Q_{\xi_{\mathfrak{m},v}}=\{(a,b)\in E_{\xi_{\mathfrak{m},v}}\times E_{\xi_{\mathfrak{m},v}}\mid a=qb\}.$ Let \(x=\operatorname{diag}(x_1,\ldots,x_n)\in\varsigma^{-1}(\xi_{\mathfrak{m},v})\) be a lift of \(\xi_{\mathfrak{m},v}\) in \(\widehat{T}(\Lambda)\).
Define \[P_x=\bigl\{(a,b)\in Q_{\xi_{\mathfrak{m},v}}\mid\text{if }x_i=a\text{ and }x_j=b,\text{ then }i<j\bigr\}\] as a subset of \(Q_{\xi_{\mathfrak{m},v}}\).
Define the formal stack 
\[\widehat{L}_{\xi_{\mathfrak{m},v}}\simeq\operatorname{Spf}\left(\frac{\Lambda[v_i]_{i\in Q_{\xi_{\mathfrak{m},v}}}[[u_1,\ldots,u_n]]}{(u_iv_i)_{i\in Q_{\xi_{\mathfrak{m},v}}}}\right)\big/\widehat{T}.\]
For a subset $P\subset Q_{\xi_{\mathfrak{m},v}}$, let $X_P\subseteq\widehat{L}_{\xi_{\mathfrak{m},v}}$ be the closed substack defined by the equations $v_i=0$ for every $i\in Q_{\xi_{\mathfrak{m},v}}\setminus P$. Take $x_\std=\diag(x_1,\dots,x_n)\in \hat T(\Lambda)$ be a lift of $\xi_{\mathfrak{m},v}$ such that $x_i=qx_j$ only if $j=i+1.$ Take $\tilde u_1,\dots,\tilde u_n$ such that $u_i=\tilde u_i-\frac{x_{i}}{x_{i+1}}\tilde u_{i+1}.$ This gives the universal eigenvalue of $\Frob_v.$ Let $\cH_\cI=\Lambda[\sI\backslash\GL_n(F)/\sI]$ be the affine Hecke algebra.
Then we can show that:
\begin{prop}\label{I: Modification of Yang's result}
    Assume that $T_{(p^{-[F:\QQ_p]},1)}$ acts trivially on $\mathrm{R}\Gamma\!\left(
  \operatorname{Sh}_{K^v\sI}^{\ext}
  (\sG_a,\sX_a)_{\overline{\mathbb{Q}}_p},
  \Lambda(d_a/2)
\right)[d_a],$ for $a=0,1$ and $d_a=\dim \operatorname{Sh}_{K^v \sI}^{\ext}
    (\sG_a,\sX_a).$
    There are $\mathcal{H}_\sI\times \TT^S\times \Frob_v^{\ZZ}$-equivariant isomorphisms
    $${
  \mathrm{R}\Gamma\!\left(
    \operatorname{Sh}_{K^v \sI}^{\ext}
    (\sG_0,\sX_0)_{\overline{\mathbb{Q}}_p},
    \Lambda
  \right)
}_{\mathfrak{m}}
\simeq
\bigoplus_{\substack{
  x \in \bar{\varsigma}^{-1}(\xi_{\mathfrak{m},v})
}}
\operatorname{Hom}_{
  \operatorname{ProCoh}\!\left(
    \widehat{\mathcal{L}}_{[x_{\mathfrak{m},v}]}
  \right)
}\!\left(
  \mathcal{O}_{X_{P_x}},
  \overline{\mathfrak{I}}_{\mathfrak{m}}^{0}(-\chi)
\right).$$
$${
  \mathrm{R}\Gamma\!\left(
    \operatorname{Sh}_{K^v \sI}^{\ext}
    (\sG_1,\sX_1)_{\overline{\mathbb{Q}}_p},
    \Lambda(n-1)
  \right)
}_{\mathfrak{m}}[2n-2]
\simeq
\bigoplus_{\substack{
  1 \leq i,j \leq n \\
  x \in \bar{\varsigma}^{-1}(\xi_{\mathfrak{m},v})
}}
\operatorname{Hom}_{
  \operatorname{ProCoh}\!\left(
    \widehat{\mathcal{L}}_{[\xi_{\mathfrak{m},v}]}
  \right)
}\!\left(
  \mathcal{O}_{X_{P_x}}(\varepsilon_i-\varepsilon_j),
  \overline{\mathfrak{I}}_{\mathfrak{m}}^{1}(-\chi)
\right).$$ Here $\chi=(1,\dots,1)\in \XX^\bullet(\hat T)$ and $\varepsilon_i\in \XX^\bullet(\hat T)$ for $1\leq i\leq n$ are the fundamental characters. $\overline{\mathfrak{I}}^1_\mathfrak{m}$ is a sheaf to be defined later in Definition~\ref{C: Igusa sheaf}.
\end{prop}

Let $\mathrm{S}:=\mathbbm{1}_{\sI\varpi I_n\sI}\in \cH_\cI.$ Here $\varpi\in O_F$ is a uniformizer.
Now we can state the main result:
\begin{thm}\label{I: Main result}
    Let $\mathsf{L}=\sF\sE_0\sE_1$ with $\sE_0,\sE_1$ the reflex fields of $\operatorname{Sh}_{K^v \sK_v}^{\ext}
    (\sG_0,\sX_0)$ and $\operatorname{Sh}_{K^v \sK_v}^{\ext}
    (\sG_1,\sX_1).$ Then there exists a prime $w$ of $\mathsf{L}$ lying over $v$ such that $\mathsf{L}_w=F.$
    Let $\mathfrak{m}\subseteq \TT^S$ be a maximal ideal such that $\mathrm{R}\Gamma\!\left(
    \operatorname{Sh}_{K^v \sK_v}^{\ext}
    (\sG_0,\sX_0)_{\overline{\mathbb{Q}}_p},
    \Lambda
  \right)_{\mathfrak{m}}\neq 0.$ Assume the following conditions hold:
    \begin{enumerate}
        \item $\ell$ is banal at $v,$ i.e. $\ell\nmid |\GL_n(\FF_q)|,$ where $q$ is the cardinality of $k_F.$
        \item $\xi_{\mathfrak{m},v}$ is regular semisimple and $Q_{\xi_{\mathfrak{m},v}}\neq \emptyset.$ 
        \item $\mathrm{S}$ and $T_{(p^{-[F:\QQ_p]},1)}$ act trivially on $\mathrm{R}\Gamma\!\left(
          \operatorname{Sh}_{K^v\sI}^{\ext}
          (\sG_a,\sX_a)_{\overline{\mathbb{Q}}_p},
          \Lambda(d_a/2)
        \right)_\mathfrak{m}[d_a]$ for $a=0,1.$
        \item $F$ is unramified over $\QQ_p$ and $F\neq \QQ_p.$
        \item $\mathfrak{m}$ is cohomologically generic.
        \item $[F:\QQ_p]\geq 4$ or for each irreducible Jordan-H\"older factor $S$ of $H^{2n-2}_{\acute{e}t}(\operatorname{Sh}_{K^v \sK_v}^{\ext}(\sG_1,\sX_1)_{\overline{\mathbb{Q}}_p},\Lambda(n-1))_\mathfrak{m},$ as a $\Lambda[\Gal_\mathsf{L}]$-module, assume that if $q$ is a generalized eigenvalue of $\Frob_w$ on $S,$ then $1$ is also a generalized eigenvalue.
    \end{enumerate}
    Then $\LR$ is surjective.
\end{thm}
\begin{remark}
\begin{enumerate}
    \item The assumption that $Q_{\xi_{\mathfrak{m},v}}\neq 0$ is to make sure that the target of $\LR$ is nonzero.
    \item The assumption that the action of $\mathrm{S}$ is trivial is the same as the action of $\prod^n_{i=1}\tilde u_i$ is trivial.
    \item Theorem~\ref{I: Main result} greatly generalizes the result in \cite{Tao24}, which only prove the surjectivity for $\sF^+$ a real quadratic extension of $\QQ$ and $n=2,3.$ Moreover, no assumption on absolute irreducibilty of Galois representation is needed here when $[F:\QQ_p]\geq 4.$ 
    while in \cite{Tao24}, we need to assume $\rho_\mathfrak{m}\otimes \bigwedge^{n-1}\rho_\mathfrak{m}^\sigma$ is  absolutely irreducible. Here $\sigma$ is the nontrivial element of $\Gal(\sF^+/\QQ)$ when $[\sF^+:\QQ]=2$ and $\rho_\mathfrak{m}^\sigma:\Gal(\overline{\sF}/\sF)\rightarrow \GL_n(\Lambda)$ is the map sending $g \in \Gal(\overline{\sF}/\sF)$ to $\rho_\mathfrak{m}(\widetilde\sigma g\widetilde\sigma^{-1}),$ where $\tilde \sigma$ is an arbitrary lift of $\sigma$ in $\Gal(\overline{\sF}/\QQ).$
\end{enumerate}
\end{remark}

Traditionally, to prove Theorem~\ref{I: Main result}, we need to pass to a unitary Shimura variety of parahoric level, which has bad reduction. Its weight spectral sequence can give us information of the level-raising map $\LR.$ To find a relation between cohomology groups of  Shimura varieties of hyperspecial level and parahoric level, a version of Ihara lemma is needed. This method is highly based on the geometry and moduli interpretation of unitary Shimura varieties. However, it turns out to be too complicated when the dimension of Shimura varieties gets larger and larger.

Recently, a generalized Ihara lemma was proved in \cite{Yan25}, which used unipotent categorical local Langlands in \cite{Zhu25} without the moduli interpretation explicitly. This motivates us to find a categorical way to prove the surjectivity of $\LR.$ For simplicity of notation, let $X=\mathscr{S}_{K}^{\ext}(\sG_1,\sX_1),Z=\overline{\Sh}_K^{\ext}(\sG_1,\sX_1)_{b_1}$ and $U=X_{k_F}\backslash Z.$ We use $X_\sI$ to denote those counterparts of Iwahori level $\sI$ at $v.$ Let $\iota: U_k\to X_k$ be the open immersion.

By \cite[Corollary 4.7, Proposition 4.9]{KZ24}, there exists $\Psi:\CH^1(Z,1,\Lambda)\simeq H^{2n-1}_{Z}(X_{k_F},\Lambda(n)).$ Consider the excision sequence
\[
\begin{tikzcd}[column sep=3em]
H^{2n-1}_{Z}\bigl(X_{k_F},\Lambda(n)\bigr)_{\mathfrak{m}}
  \arrow[r, "f"]
& H^{2n-1}_{\text{ét}}\bigl(X_{k_F},\Lambda(n)\bigr)_{\mathfrak{m}}
  \arrow[r, "g"]
& H^{2n-1}_{\text{ét}}\bigl(U,\Lambda(n)\bigr)_{\mathfrak{m}}
\end{tikzcd},
\]
then the surjectivity of $\LR$ can be reduced to the surjectivity of $f,$ which is the same as $g=0.$ Using the Hochschild-Serre spectral sequence and the assumption that $\mathfrak{m}$ is cohomologcially generic, the vanishing of $g$ is the same as the vanshing of $g_0:$
\[
H^{1}\!\left(k_{F},
  H^{2n-2}_{\text{ét}}(X_{k},\Lambda(n))_{\mathfrak{m}}
\right)
\xrightarrow{\quad g_{0}\quad}
H^{1}\!\left(k_{F},
  H^{2n-2}_{\text{ét}}(U_{k},\Lambda(n))_{\mathfrak{m}}
\right),
\] which is induced from $g.$

So the key point is that we need to characterize the Galois action on $H^{2n-2}_{\text{ét}}(X_{k},\Lambda(n))_{\mathfrak{m}}$ and $H^{2n-2}_{\text{ét}}(U_{k},\Lambda(n))_{\mathfrak{m}}.$
In \cite[Section 4.3]{Yan25},  the \'etale cohomology group with torsion coefficient of $X_{\sI}$ is identified with the Hom space of coherent sheaves over moduli stack of Langlands parameters under $\cH_\sI\times \TT^S$ action, which is similar to the ``R=T'' result of \cite{LTX+22} formally. As in Proposition~\ref{I: Modification of Yang's result}, we show that the isomorphism is also $\Frob_v^\ZZ$-equivariant under some additional assumptions.
However, for the categorical local Langlands correspondence, only the image of $\text{c-Ind}_\sI^{\GL_n(F)}\Lambda$ is described explicitly in \cite[Theorem 5.4]{Zhu25}. To describe $H^{2n-2}_{\text{ét}}(X_{k},\Lambda(n))_{\mathfrak{m}},$ we need to find a way to descent the result to the hyperspecial level. Let $e_{\sK_v}\in \cH_{\sI}$ be the characteristic function of $\sK_v.$ It is known that
$e_{\sK_v}H^{2n-2}_{\text{ét}}(X_{\sI,\overline{\QQ}_p},\Lambda(n))_{\mathfrak{m}}=H^{2n-2}_{\text{ét}}(X_{\overline{\QQ}_p},\Lambda(n))_{\mathfrak{m}}.$ Using the $\cH_\sI$-equivariance of Proposition~\ref{I: Modification of Yang's result} and an analogue of \cite[Proposition 2.17]{Yan25}, we get the following result:
\begin{prop}\label{I: Descent to hyperspecial level}
    Let $\mathfrak{m}\subseteq \TT^S$ be a maximal ideal such that $\mathrm{R}\Gamma\!\left(
    \operatorname{Sh}_{K^v \sK_v}^{\ext}
    (\sG_0,\sX_0)_{\overline{\mathbb{Q}}_p},
    \Lambda
  \right)_{\mathfrak{m}}\neq 0.$ Assume the following conditions hold:
    \begin{enumerate}
        \item $\ell$ is banal at $v.$
        \item $\xi_{\mathfrak{m},v}$ is regular semisimple.
        \item $T_{(p^{-[F:\QQ_p]},1)}$ acts trivially on $\mathrm{R}\Gamma\!\left(
          \operatorname{Sh}_{K^v\sI}^{\ext}
          (\sG_a,\sX_a)_{\overline{\mathbb{Q}}_p},
          \Lambda(d_a/2)
        \right)_\mathfrak{m}[d_a]$ for $a=0,1.$
        \item $F$ is unramified over $\QQ_p$ and $F\neq \QQ_p.$
        \item $\mathfrak{m}$ is cohomologically generic.
    \end{enumerate}
    Then there are $\mathcal{H}_{\sK_v}\times \TT^S\times \Frob_v^\ZZ$-equivariant isomorphisms $${
  H^{0}\!\left(
    \operatorname{Sh}_{K^v \sK_v}^{\ext}
    (\sG_0,\sX_0)_{\overline{\mathbb{Q}}_p},
    \Lambda
  \right)
}_{\mathfrak{m}}
\simeq
\operatorname{Hom}_{
  \operatorname{ProCoh}\!\left(
    \widehat{\mathcal{L}}_{[\xi_{\mathfrak{m},v}]}
  \right)
}\!\left(
  \mathcal{O}_{X_{\emptyset}},
  \overline{\mathfrak{I}}_{\mathfrak{m}}^{0}(-\chi)
\right)$$
   $${
  H^{2n-2}\!\left(
    \operatorname{Sh}_{K^v \sK_v}^{\ext}
    (\sG_1,\sX_1)_{\overline{\mathbb{Q}}_p},
    \Lambda(n-1)
  \right)
}_{\mathfrak{m}}
\simeq
\bigoplus_{\substack{
  1 \leq i,j \leq n \\
}}
\operatorname{Hom}_{
  \operatorname{ProCoh}\!\left(
    \widehat{\mathcal{L}}_{[\xi_{\mathfrak{m},v}]}
  \right)
}\!\left(
  \mathcal{O}_{X_{\emptyset}}(\varepsilon_i-\varepsilon_j),
  \overline{\mathfrak{I}}_{\mathfrak{m}}^{1}(-\chi)
\right).$$ Here $\chi=(1,\dots,1)\in \XX^\bullet(\hat T)$ and $\cH_{\sK_v}=\Lambda[\sK_v\backslash\GL_n(F)/\sK_v]$ is the spherical Hecke algebra.
\end{prop}

It can be seen from the proof of Proposition~\ref{I: Descent to hyperspecial level} that for $\mathfrak{m}\subseteq \TT^S$ be a maximal ideal such that $\mathrm{R}\Gamma\!\left(
    \operatorname{Sh}_{K^v \sK_v}^{\ext}
    (\sG_0,\sX_0)_{\overline{\mathbb{Q}}_p},
    \Lambda
  \right)_{\mathfrak{m}}\neq 0,$ $\mathrm{R}\Gamma\!\left(
    \operatorname{Sh}_{K^v \sK_v}^{\ext}
    (\sG_1,\sX_1)_{\overline{\mathbb{Q}}_p},
    \Lambda
  \right)_{\mathfrak{m}}\neq 0$ automatically. 
By smooth and proper change, Proposition~\ref{I: Descent to hyperspecial level} gives a description of $H^{2n-2}_{\text{ét}}(X_{k},\Lambda(n))_{\mathfrak{m}}$ with additional Tate twist. Note that this also shows that if $H^{2n-2}_{\acute{e}t}(
    \operatorname{Sh}_{K^v \sK_v}^{\ext}
    (\sG_0,\sX_0)_{\overline{\mathbb{Q}}_p},
    \Lambda
  )_{\mathfrak{m}}\neq 0,$ the cohomology group $H^{2n-2}_{\acute{e}t}(
    \operatorname{Sh}_{K^v \sK_v}^{\ext}
    (\sG_1,\sX_1)_{\overline{\mathbb{Q}}_p},
    \Lambda)_{\mathfrak{m}}\neq 0,$

To deal with $H^{2n-2}_{\text{ét}}(U_{k},\Lambda(n))_{\mathfrak{m}},$ we need to work sheaf-theoretically. We mimic the proof of Hecke compatibility in \cite[Section 4.3]{YZ25} using $S$-operators by passing the Hecke action on the special fiber to the generic fiber using $p$-adic geometry. Let $C$ be a completion of $\overline{\QQ}_p$ and $O_C$ be its ring of integers. Also recall the small diamond functor and big diamond functor in \cite[Section 4.3.2]{YZ25}. Let $\cX=\mathscr{S}_{K^v\sK_v}^{\ext}(\sG_1,\sX_1)^\diamond_{O_C}$ and $\cX_\sI=\mathscr{S}_{K^v\sI}^{\ext}(\sG_1,\sX_1)^\diamond_{O_C}.$ Denote by $j_{\cX_\sI}: \cX_{\sI,C}\to \cX_{\sI}$ the open immersion of the generic fiber and $i_{\cX_\sI}$ be the closed immersion of the special fiber. We will define a cohomological correspondence 
$$
S^{\glob,\corr}_{\cF}:=(\cX_{\sI},j_{\cX_\sI,*}\Lambda(n-1)[2n-2])\to (\cX_{\sI},j_{\cX_\sI,*}\Lambda(n-1)[2n-2]).
$$
Let $f:\cX_\sI\to\cX$ be the projection map and $f_\eta$ be the base change to the generic fiber. Let $e_\eta$ be the average map on $f_{\eta_*}\Lambda(n-1)[2n-2].$ It is shown that $f_{\eta,*}(S_\cF^{\glob,\corr})=e_\eta.$
Then by the uniqueness of extension of cohomological correspondences over $\Spd C$ to those over $\Spd O_C,$ 
$f_*S_\cF^{\glob,\corr}=j_{\cX,*}e_\eta.$ Here $j_{\cX}:\cX_C\to \cX$ is the open immersion of the generic fiber. Let $i_{\cX}$ be the closed immersion of the special fiber.
Using that $X$ is smooth and proper, $i_{\cX}^*f_*S_\cF^{\glob,\corr}(R\Psi(f_{\eta,*}\Lambda(n-1)[2n-2]))=\Lambda(n-1)[2n-2].$ Then by an analogue of \cite[Lemma 4.23]{YZ25}, we get 
\begin{prop}\label{I: nonbasic locus}   
Suppose we are in the condition of Proposition~\ref{I: Descent to hyperspecial level}. 
    There is an $\TT^S\times \Frob_v^\ZZ$-equivariant isomorphism
       $$
    \mathrm{R}\Gamma(U_k,\Lambda(n-1))[2n-2]=\operatorname{Hom}_{
  \operatorname{\Shv^{\widehat \unip}(\Isoc_G,\Lambda)}
}\!\left(
  \iota_!\iota^!T_{V_{\mu_{1,1}}}((i_1)_*\mathrm{c\text{-}Ind}_{\sK_v}^{\GL_n(F)}\Lambda),\cP^{\widehat{\unip}}(\cI gs_{K^v}^1)
\right),
$$
with objects on the right hand side to be defined in Section~\ref{Un} and Section~\ref{G}.
\end{prop}

For $1\leq i\leq n$ such that ${(x_i,x_{i+1})}\in P_{x_{\std}},$ consider the coherent sheaf
$$
\cO_{\unr}:=\cO_{\widehat{L}_{\xi_{\mathfrak{m},v}}}/(v_j)_{j\in Q_{\xi_{\mathfrak{m},v}}}\quad 
\cO_{\unip,j}:=\cO_{\widehat{L}_{\xi_{\mathfrak{m},v}}}/(v_j)_{j\in Q_{\xi_{\mathfrak{m},v}},j\neq i}.
$$
Then by Proposition~\ref{I: Descent to hyperspecial level} and Proposition~\ref{I: nonbasic locus}, we prove that $g_0$ is induced by the natural projection map $\cO_{\unip,i}(\varepsilon_{i+1}-\varepsilon_{i}+\chi)\rightarrow \cO_{\unr}(\varepsilon_{i+1}-\varepsilon_{i}+\chi).$ 
Now we need a modified version of Ihara lemma in \cite[Theorem 2.23]{Yan25}:
\begin{thm}
      Let $\mathsf{L}=\sF\sE_0\sE_1$ with $\sE_0,\sE_1$ the reflex fields of $\operatorname{Sh}_{K^v \sK_v}^{\ext}
    (\sG_0,\sX_0)$ and $\operatorname{Sh}_{K^v \sK_v}^{\ext}
    (\sG_1,\sX_1).$ Then there exists a prime $w$ of $\mathsf{L}$ lying over $v$ such that $\mathsf{L}_w=F.$
    Let $\mathfrak{m}\subseteq \TT^S$ be a maximal ideal such that $\mathrm{R}\Gamma\!\left(
    \operatorname{Sh}_{K^v \sK_v}^{\ext}
    (\sG_0,\sX_0)_{\overline{\mathbb{Q}}_p},
    \Lambda
  \right)_{\mathfrak{m}}\neq 0.$ Assume the following conditions hold:
    \begin{enumerate}
        \item $\ell$ is banal at $v,$ i.e. $\ell\nmid |\GL_n(\FF_q)|,$ where $q$ is the cardinality of $k_F.$
        \item $\xi_{\mathfrak{m},v}$ is regular semisimple and $Q_{\xi_{\mathfrak{m},v}}\neq \emptyset.$ 
        \item $\mathrm{S}$ and $T_{(p^{-[F:\QQ_p]},1)}$ act trivially on $\mathrm{R}\Gamma\!\left(
          \operatorname{Sh}_{K^v\sI}^{\ext}
          (\sG_a,\sX_a)_{\overline{\mathbb{Q}}_p},
          \Lambda(d_a/2)
        \right)_\mathfrak{m}[d_a]$ for $a=0,1.$
        \item $F$ is unramified over $\QQ_p$ and $F\neq \QQ_p.$
        \item $\mathfrak{m}$ is cohomologically generic.
        \item $[F:\QQ_p]\geq 4$ or for each irreducible Jordan-H\"older factor $S$ of $H^{2n-2}_{\acute{e}t}(\operatorname{Sh}_{K^v \sK_v}^{\ext}(\sG_1,\sX_1)_{\overline{\mathbb{Q}}_p},\Lambda(n-1))_\mathfrak{m},$ as a $\Lambda[\Gal_\mathsf{L}]$-module, assume that if $q$ is a generalized eigenvalue of $\Frob_w$ on $S,$ then $1$ is also a generalized eigenvalue.
    \end{enumerate}
    Then we can construct a morphism
    $$
        \gamma: \operatorname{Hom}_{
      \operatorname{ProCoh}\!\left(
        \widehat{\mathcal{L}}_{[\xi_{\mathfrak{m},v}]}
      \right)
    }\!\left(
      \mathcal{O}_{\unip,i}(\varepsilon_{i+1}-\varepsilon_{i}),
      {\mathfrak{I}}_{\mathfrak{m}}^{1}(-\chi)
    \right)\rightarrow \operatorname{Hom}_{
      \operatorname{ProCoh}\!\left(
        \widehat{\mathcal{L}}_{[\xi_{\mathfrak{m},v}]}
      \right)
    }\!\left(
      \mathcal{O}_{\unr}(\varepsilon_{i+1}-\varepsilon_{i}),
      \overline{\mathfrak{I}}_{\mathfrak{m}}^{1}(-\chi)
    \right)
    $$
    to be surjective. Here $\overline{\mathfrak{I}}_{\mathfrak{m}}^{1}$ is to be defined in Definition~\ref{C: Igusa sheaf}.
\end{thm}

As $\gamma$ is surjective, $g_0$ can be described by the map induced by $u_i:\mathcal{O}_{\unip,i}\rightarrow \mathcal{O}_{\unip,i}.$ Denote the Frobenius action on $\operatorname{Hom}_{
  \operatorname{ProCoh}\!\left(
    \widehat{\mathcal{L}}_{[\xi_{\mathfrak{m},v}]}
  \right)
}\!\left(
  \mathcal{O}_{\unip,i}(\varepsilon_{i+1}-\varepsilon_{i}),
  \overline{\mathfrak{I}}_{\mathfrak{m}}^{1}(-\chi)
\right)$ by $\Phi_i.$ Then $u_i$ differ by $q^{-1}\Phi_i-1$ by a unit, which shows that $g_0=0$ considering an additional Tate twist in $g_0.$ Here we get the result.

The organization of the paper is as follows:
In Section~\ref{U}, we recall the basic set-up of unitary Shimura varieties and the relevant representation theory. In Section~\ref{Un}, we recall the unipotent categorical local Langlands. In Section~\ref{G}, we recall the set-up and main result in \cite{Yan25}. In Section~\ref{A}, we recall Bloch's higher chow group and form the main theorem of the paper. In Section~\ref{S}, we recall $S$-operators in \cite{YZ25} and simplify the proof of Theorem~\ref{I: Main result} to a large extent. In Section~\ref{P}, we finish our proof.

\subsection*{Acknowledgements}
This work grew out of a project at the “Algebra and Number Theory” summer school, jointly organized by Peking University and the Academy of Mathematics and Systems Science of the Chinese Academy of Sciences. The author thanks the organizers of the Categorical Langlands Summit, held at the Korea Institute for Advanced Study (KIAS) in June 2026. Without this meeting, the author would not have begun studying Xinwen Zhu’s work on the categorical local Langlands correspondence. The author is deeply grateful to Xiangqian Yang for reading a draft of this paper and offering valuable advice.

\subsection*{AI disclosure}
We used ChatGPT to proofread this
article and for literature search as well as for some concrete calculation.
The mathematics and writing were done by the author. All AI-assisted material was independently verified and revised by the author, who
takes full responsibility for the contents of the paper.

\subsection*{Notation}
\begin{itemize}
    \item All rings are commutative and unital; and ring homomorphisms preserve units.
    \item We use the language of $\infty$-categories. When we say ``category'', we always mean $(\infty,1)$-category unless otherwise stated. All functors are derived. For a category $\mathbf{C},$ we use $\mathbf{C}^\heartsuit$ to denote the heart of $\mathbf{C}.$
    \item Throughout the article, we fix a finite prime $p.$ Fix an isomorphism $\iota_p:\CC\simeq \overline\QQ_p.$
    \item Choose an arbitrary prime $\ell$ not equal to $p.$ Let $\Lambda=\overline{\FF}_\ell.$ 
    \item Let $\sF^+$ be a totally real number field and $\sF/{\sF^+}$ be a CM extension. Let $\Gal_\sF$ be the absolute Galois group of $\sF.$ Denote by $\Sigma_\infty$ the infinite places of $\sF^+.$ For a place $v$ of $\sF,$ denote the geometric Frobenius by $\Frob_v\in \Gal_\sF.$
    \item For a nonarchimedean local field $F$ over $\QQ_p,$ let $O_F$ be its ring of integers and $k_F$ be the residue field of order $q.$
    \item Let $F$ be a nonarchimedean local field over $\QQ_p.$ We call $\GL_n(O_F)\subseteq \GL_n(F)$ the standard hyperspecial subgroup and the preimage of upper triangular matrices under reduction $\GL_n(O_F)\to\GL_n(k_F)$ the standard Iwahori subgroup.
    \item Let $C$ denote the completion of $\overline{\QQ}_p$ and $O_C$ be its ring of integers.
    \item For an nonarchimedean local field $F,$ denote by $\Breve{F}$ the completion of its maximal unramified extension  and $\Breve{O}_F$ be its ring of integers. Let $W_F$ be its Weil group with $I_F,P_F$ the inertia group and wild group respectively.
\end{itemize}

\section{Unitary Shimura varieties}\label{U}

In this section, we introduce the unitary Shimura data and their associated Shimura varieties this paper concerns.
\subsection{Unitary Shimura data}\label{U: unitary Shimura data}
Let $\sF^+$ be a totally real field. Let $\sE_0$ be an imaginary quadratic field and put $\sF=\sF^+\sE_0.$ Write $c$ for the nontrivial element of $\Gal(\sF/\sF^+).$ Fix an integer $n\geq 2$ and a central division algebra $\sD$ of dimension $n^2$ over $\sF.$
Write $\sV=\sD^{\op}$ viewed as a left $\sD^{\op}$-module. Then $\sD=\End_{\sD^{\op}}(\sV).$ 
Equip $\sD^{\op}$ with a positive involution $\star$ inducing $c$ on $\sF.$ Let $<-,->$ be a nondegenerate alternating $\QQ$-bilinear form on $\sV$ satisfying
$$
<bu,v>=<u,b^\star v> \quad (b\in \sD^\op ; u,v\in \sV).
$$
It induces an adjoint involution $*$ on $\sD$ which is compatible with $c$ on $\sF.$ 
For a commutative $\QQ$-algebra $R,$ put 
$$\sG(R):=\{g\in(\sD\otimes_\QQ R)^\times|gg^*=\nu(g)\quad \text{for some } \nu(g)\in R^\times\}.$$ 
This defines the unitary similitude group over $\QQ,$ with similitude character $\nu:\sG\rightarrow \GG_m$

Fix an embedding $\tau_0 :\sE_0 \hookrightarrow \overline{\CC}.$ For $\tau\in \Sigma_\infty=\Hom(\sF^+,\RR),$ write $\tilde \tau$ for the embedding of $\sF$ extending $\tau$ and $\tau_0.$
Let $(a_\tau,n-a_{\tau})$ with $0\leq a_\tau\leq n$ be the signature of $(D,*)$ at $\tau\in \Sigma_\infty.$ Put $J_{a_\tau}
=
\diag\{I_{a_\tau},-I_{n-a_\tau}\}
\in \mathrm{GL}_n(\mathbb{C}).$ We define the unitary similitude group over $\RR$ with signatures $(a_\tau,n-a_\tau)_{\tau\in \Sigma_\infty}$ to be 
$$
\mathrm{G}(
\prod_{\tau\in\Sigma_\infty}\mathrm{U}(a_\tau,n-a_\tau)
)
:=
\left\{
(x_\tau)\in\prod_{\tau\in\Sigma_\infty}\mathrm{GL}_n(\mathbb{C})
\;\middle|\;
\,{}^{t}\overline{x}J_{a_\tau}x=c\cdot J_{a_\tau}
\text{ for some }c\in\mathbb{R}^{\times}
\text{ independent of }\tau
\right\}.$$
Then we have an isomorphism of real Lie groups $\sG(\RR)\simeq \mathrm{G}\left(
\prod_{\tau\in\Sigma_\infty}\mathrm{U}(a_\tau,n-a_\tau)
\right).$ 

Let $\mathbb{S}=\mathrm{Res}_{\CC/\RR}\mathbb{G}_m$ be the Deligne torus. Consider the homomorphism \[
h:\mathbb{S}\longrightarrow\mathsf{G}_{\mathbb{R}},
\qquad
z\longmapsto
\prod_{\tau\in\Sigma_\infty}
\operatorname{diag}\!\left(
zI_{a_\tau},
\bar z I_{n-a_\tau}
\right).
\] Let $\sX$ be the $\sG(\RR)$-conjugacy class of $h$ with its natural complex structure. The pair $(\sG,\sX)$ forms a Shimura datum of PEL type in the sense of \cite{Kot92}. Let $\mu:\mathbb{G}_m\rightarrow \sG_\CC$ be the Hodge cocharacter defined by $\mu(z)=h_\CC(z,1).$ Denote by $\sE=\sE_\mu \subseteq \CC$ the reflex field of $\mu.$ 

Fix a prime $p$ that splits in $\sE_0$ such that there exists an unramified finite place $v$ of $\sF$ above $p.$ Denote by $\mathfrak{p}$ (resp. $v^+$) the place of $\sE_0$ (resp. $\sF^+$) lying below $v.$ Then $v^+$ splits into $v$ and $v^c$ in $\sF.$ We also assume that $\sD$ splits at $v$ and $v^c.$ Let $\Pi_p$ denote the set of places of $\sF$ lying above $\mathfrak{p}.$ There is an isomorphism 
$$\sG_{\QQ_p}\simeq \mathbb{G}_m\times \prod_{v'\in\Pi_p} \mathrm{Res}_{\sF_{v'}/\QQ_p}\sD_{\sF_{v'}}^\times,$$ where $\sD_{\sF_{v'}}$ comes from the decomposition $\sD\otimes_\QQ\QQ_p\cong \prod_{v'\in\Pi_p}\sD_{\sF_{v'}}\times \sD_{\sF_{v'^c}}.$ In particular, $\sD_{\sF_v}\cong \mathrm{M}_n(\sF_v).$ From now on Let $F=\sF_v.$

For later use, we assume $\sF_v\neq \QQ_p.$ Fix an isomorphism $\iota_p:\overline{\CC}\simeq \overline\QQ_p$ such that $\iota_p\circ\tau_0$ induces $\mathfrak{p}.$
Let $\Sigma_{v^+}\subseteq\Sigma_\infty$ consists of the embeddings  $\tau$ for which $\iota_p\circ \tau$ induces $v^+.$ Then $\Sigma_{v^+}$ contains at least two elements. Fix two elements $\tau^\circ,\tau^\bullet\in \Sigma_{v^+}.$ Let $\sG_1$ be an algebraic group with signatures $a_{\tau^\circ}=1,a_{\tau^\bullet}=n-1$ and $0$ at any other place in $\Sigma_{\infty}.$ Let $\sG_0$ denote an algebraic group with signatures $a_{\tau^\circ}=0,a_{\tau^\bullet}=n$ and $0$ at any other place in $\Sigma_{\infty}.$ By \cite[Lemma 4.2]{Yan25}, we can assume that $\sG_1$ is a pure inner twist of $\sG_0$ such that $\sG_1(\AAA_f)\simeq \sG_0(\AAA_f).$ Let $\sE_0,\sE_1\subseteq \CC$ be reflex fields in these two cases. Denote by $\wp_1,\wp_2$ the places of $\sE_0,\sE_1$ induced by $\iota_p.$
Then $\sE_{1,\wp_1}\sE_{2,\wp_2}\subseteq F.$
\subsection{Unitary Shimura variety} \label{U:unitary shimura variety}
Given the unitary Shimura datum $(\sG,\sX)$ as above, there is a unitary Shimura variety $\Sh_K(\sG,\sX)$ defined over $\sE$ for every neat open compact subgroup $K\subseteq \sG(\AAA_f).$ Since $\sG$ is anisotropic modulo center, $\Sh_K(\sG,\sX)$ is proper and smooth over $\sE.$ Moreover, 
$$\Sh_K(\sG,\sX)(\CC)=\sG(\QQ)\backslash\sX\times \sG(\AAA_f)/K.$$ If $\sG$ has signatures $\mathrm{a}_\bullet=(a_\tau,n-a_\tau)_{\tau\in \Sigma_\infty},$ then $\Sh_K(\sG,\sX)$ has dimension $\sum_{\tau\in \Sigma_\infty}a_\tau(n-a_\tau).$
Following \cite{Kot92}, let $$\Sh_K^{\ext}(\sG,\sX)=\coprod_{\ker^1(\QQ,\sG)}\Sh_K(\sG,\sX)$$ be the extended Shimura variety as called in \cite{Yan25}.
Here $\ker^1(\QQ,\sG)$ is defined to be the locally trivial elements of $H^1(\QQ,\sG).$ $\iota_p$ defines a $p$-adic place $\wp$ of $\sE.$ Let $G=\GL_{n,F}$ and $G_0=\Res_{F/\QQ_p}G.$ Put $H=\GG_{m,\QQ_p}\times \prod_{v'\in \Pi_p\\v'\neq v}\Res_{\sF_{v'}/\QQ_p}\sD_{\sF_{v'}}^\times.$ Then $\sG_{\QQ_p}\simeq G_0\times H.$
Assume $K=\prod_{r}K_r$ with $r$ running through all finite places of $\QQ,$ $K^p=\prod_{r\neq p}K_r$ a neat open compact subgroup of $\sG(\AAA_f^{(p)})$ and $K_p\subseteq \sG(\QQ_p)$ an open compact subgroup. We further assume $K_p=K_vK_p^v$ for open compact subgroups $K_v\subseteq \GL_n(F)$ and $K^v_p\subseteq H(\QQ_p).$ Denote by $K^v=K^pK^v_p.$

When $K_v\subseteq \sG(F)=\GL_n(F)$ is either the standard Iwahori or hyperspecial subgroup and $K^v_p$ is an Iwahori subgroup, let $\mathscr{S}^{\ext}_{K}(\sG,\sX)$ be the integral canonical model of $\Sh^{\ext}_{K}(\sG,\sX)$ over $O_{\sE_\wp}.$ Denote by $\overline{\Sh}_K^{\ext}(\sG,\sX)$ the special fiber of the canonical model. Let $\overline{\Sh}_K^{\ext}(\sG,\sX)_k$ be geometric special fiber over $k=\overline{\FF}_p.$ Note that when $K_v$ is hyperspecial, $\mathscr{S}^{\ext}_{K}(\sG,\sX)$ is smooth by an argument of local models as the projection of Hodge cocharacter to $H$ is central.
From now on, we fix a neat open compact subgroup $K^p$ and an Iwahori subgroup $K_p^v.$ 
Later we will treat $\mathscr{S}^{\ext}_{K}(\sG,\sX)$ defined over $O_F$ when $(\sG,\sX)=(\sG_1,\sX_1)$ and $(\sG_0,\sX_0)$ for simplicity.

\subsection{Galois representation and Hecke action}
Let $\Lambda=\overline{\FF}_\ell.$ Fix a finite set $S$ of primes of $\QQ$ such that $\sF$ and $\sG$ are unramified away from $S,$ and the open compact subgroup $K^S=\prod_{r\notin S}K_r$ is a product of hyperspecial subgroups. Assume that $S$ contains $p$ and $\ell.$ Define the abstract Hecke algebra
\[
\mathbb{T}^{S}
:= \bigotimes_{r \notin S}^{\prime}
\Lambda\bigl[K_r \backslash \sG(\mathbb{Q}_r) / K_r\bigr].
\]
Note that $\TT^S$ is a commutative $\Lambda$-algebra under the convolution product. For $r\notin S$ a prime that splits in $\sE_0,$ fix a place $w$ of $\sF$ above $r.$ Thus we have an isomorphism $\sG(\QQ_r)\simeq \QQ_r^\times\times \prod_{w'}\GL_n(\sF_{w'}),$ where $w'$ runs through places of $\sF$ above $r$ lying over the same place of $\sE_0$ as $w.$ We can assume that $K_r=\ZZ_r^\times\times\prod_{w'}\GL_n(O_{\sF_w'}).$ For $1\leq i\leq n,$ denote by $T_{i,w}\in \Lambda[K_r\backslash\sG(\QQ_r)/K_r]$ the characteristic function on 
\[
\mathbb{Z}_r^{\times}
\times \mathrm{GL}_n(\mathcal{O}_{F_w})
\operatorname{diag}(
    \varpi_w I_{i},
    I_{n-i})
\mathrm{GL}_n(\mathcal{O}_{F_w})
\times \prod_{w'\neq w}\mathrm{GL}_n(\mathcal{O}_{F_{w'}}).
\]

\begin{thm}\label{G: generate Galois rep}
    Let $\mathfrak{m}\subseteq \TT^S$ be a maximal ideal such that the localization $\mathrm{R}\Gamma(\Sh_{K^v}(\sG_1,\sX_1),\Lambda)_\mathfrak{m}\neq 0.$ Then there is a (unique) semsimple Galois representation 
    \[
    \rho_{\mathfrak m}\colon
    \operatorname{Gal}(\overline{\sF}/\sF)
    \longrightarrow \mathrm{GL}_n(\Lambda)
    \]
    unramified outside the places above \(S\), such that
    \(\rho_{\mathfrak m}^{c}\simeq
    \rho_{\mathfrak m}^{\vee}\otimes\varepsilon^{1-n}\),
    where \(\varepsilon\) is the cyclotomic character.
    For any prime number \(r\notin S\) that splits in \(\sF\) and a place
    \(w\) of \(F\) above \(r\), the characteristic polynomial of
    \(\rho_{\mathfrak m}(\operatorname{Frob}_w)\) is given by the image of
    \[
    X^n-T_{1,w}X^{n-1}
    +\cdots
    +(-1)^i q_w^{\frac{i(i-1)}{2}}T_{i,w}X^{n-i}
    +\cdots
    +(-1)^n q_w^{\frac{n(n-1)}{2}}T_{n,w}
    \]
    in \(\Lambda[X]\).
    Here \(\operatorname{Frob}_w\) is the geometric Frobenius at \(w\),
    \(q_w\) is the cardinality of the residue field of \(w\), and
    \(T_{i,w}\in\mathbb{T}^{S}\) are the Hecke operators defined above.
\end{thm}
\begin{proof}
    It follows from \cite[Theorem 6.3.1(1)]{CS17}.
\end{proof}

We also need the following definition:
\begin{defn}\label{G:cohomological generic}
    We say a maximal ideal $\mathfrak{m}\subseteq \TT^S$ is \emph{cohomologically generic} if there exists a prime number $r\notin S$ such that either of the following conditions holds:
    \begin{enumerate}
        \item The prime $r$ splits in $\sE_0.$ For any place $w\mid r$ of $F,$ let $x_1,\dots,x_n$ be eigenvalues of $\rho_\mathfrak{m}(\Frob_w).$ Then $x_i/x_j\neq q_w$ for any $i\neq j.$
        \item The prime $r$ is inert in $\sE_0.$ The associated unitary Satake parameter of $\mathfrak{m}$ at $r$ is generic in the sense of \cite[Definition 1.1]{YZ25}.
    \end{enumerate}
\end{defn}

If $\mathfrak{m}$ is cohomologically generic, $\mathrm{R}\Gamma(\Sh_{K}(\sG_a,\sX_a),\Lambda(d_a/2))[d_a]_\mathfrak{m}=H^{d_a}_{\acute{e}t}(\Sh_{K}(\sG_a,\sX_a),\Lambda(d_a/2))_\mathfrak{m}$ with $d_a=\dim \Sh_{K}(\sG_a,\sX_a)$
by \cite[Theorem 1.5]{YZ25}. Here $K$ is a neat open compact subgroup of $\sG(\AAA_f)$ and no extra requirement of $K_v$ is added here as $K_r$ is a hyperspecial subgroup of $\sG(\QQ_r)$ for $r\notin S.$

\subsection{Representations of $\GL_n(\sF_v)$ with banal coefficients}
Let $q$ be the cardinality of $k_F$ and $\varpi\in O_{F}$ be a uniformizer. We assume that $\ell$ is banal, i.e., $\ell\nmid|\GL_n(\FF_q)|.$ We fix a square root $\sqrt{q}\in \Lambda.$ In this subsection, we recall some facts from \cite[Section 2.2, 2.3]{Yan25}. 

Denote \(G=\mathrm{GL}_{n,F}\). Let \(B\subset G\) be the Borel subgroup of upper-triangular matrices. Let \(T\subset B\) be the maximal torus of diagonal matrices. Let \(\mathbb{X}^{\bullet}(T)\) (resp.\ \(\mathbb{X}_{\bullet}(T)\)) be the weight (resp.\ coweight) lattice of \(T\). Let \(\mathbb{X}_{\bullet}^{+}(T)\) (resp.\ \(\mathbb{X}_{\bullet}^{-}(T)\)) be the set of dominant (resp.\ anti-dominant) elements in \(\mathbb{X}_{\bullet}(T)\) associated to \(B\). Let \(N\subset B\) be the unipotent radical. Let \(W=N_G(T)/T\) be the Weyl group of \(G\). If \(\mu\colon\mathbb{G}_m\to T\) is a cocharacter, we denote \(\varpi^\mu:=\mu(\varpi)\in T(F)\). Let \(\widehat{G}=\mathrm{GL}_n\) be the dual group of \(G\) over \(\Lambda\). Let \(\widehat{T}\subset\widehat{B}\subset\widehat{G}\) be the dual Borel subgroup and dual maximal torus. Let \(\varepsilon_i\in\mathbb{X}^{\bullet}(\widehat{T})=\mathbb{X}_{\bullet}(T)\) for \(i=1,\ldots,n\) be the fundamental characters. Let \(\rho\in\frac{1}{2}\mathbb{X}^{\bullet}(T)\) be the half sum of positive roots.

Let \(G(\mathcal{O}_F)\) be the hyperspecial subgroup of \(G(F)\). Denote by
$\mathcal{H}_{\mathrm{sph}}:=\Lambda\bigl[G(\mathcal{O}_F)\backslash G(F)/G(\mathcal{O}_F)\bigr]$ the spherical Hecke algebra. Recall the Satake isomorphism
$\mathcal{H}_{\mathrm{sph}}\simeq\Lambda[\mathbb{X}_{\bullet}(T)]^W\simeq\mathcal{O}(\widehat{T}/\!/W),$
where \(\widehat{T}/\!/W\simeq\widehat{G}/\!/\widehat{G}\) is the GIT quotient of \(\widehat{G}\) by the adjoint action over \(\Lambda\). Let \(\bigwedge^i\mathrm{std}\) be the \(i\)-th exterior power of the standard representation of \(\mathrm{GL}_n\). Then \(\bigwedge^i\mathrm{std}\) is the highest weight representation of \(\mathrm{GL}_n\) with highest weight \(\mu_i=(1^i,0^{n-i})\).
Let
\(\chi_{\bigwedge^i\mathrm{std}}\in\mathcal{O}(\widehat{T}/\!/W)\) denote the character of \(\bigwedge^i\mathrm{std}\). Under the Satake isomorphism, the Hecke operator
\[T_i=\text{characteristic function on }G(\mathcal{O}_F)\varpi^{\mu_i}G(\mathcal{O}_F)\]
is sent to the function \(q^{\frac{i(n-i)}{2}}\chi_{\bigwedge^i\mathrm{std}}\in\mathcal{O}(\widehat{T}/\!/W)\).

Now we introduce the representation category we care about in this article. 

Define the standard Iwahori subgroup $\sI\subseteq G(O_F)$ as the preimage of $B(\FF_q)$ under reduction $G(O_F)\rightarrow G(\FF_q).$ Denote by $\mathcal{H}_\sI:=\Lambda[\sI\backslash G(F)/\sI]$ the Iwahori--Hecke algebra of \(G(F)\).
Let $\widetilde{W}:=N_G(T)(F)/T(\mathcal{O}_F)\simeq\mathbb{X}_{\bullet}(T)\rtimes W$ be the extended affine Weyl group of \(G\). The image of a coweight \(\lambda\in\mathbb{X}_{\bullet}(T)\) in \(\widetilde{W}\) is given by the class of \(\varpi^\lambda\in T(F)\). For each \(w\in\widetilde{W}\), denote by \(\sI w\sI\) the \(\sI\)-double coset in \(G(F)\) corresponding to \(w\). Let \(T_w=1_{\sI w\sI}\) be the characteristic function on \(\sI w\sI\). Then the elements \(T_w\), for \(w\in\widetilde{W}\), form a \(\Lambda\)-basis of \(\mathcal{H}\).

As in \cite[Definition 2.5, Proposition 2.6]{Yan25}, we can define elements $\theta_\lambda$ for any $\lambda\in \XX_\bullet(T)$ which give the so-called Bernstein presentation of $\mathcal{H}.$ Moreover, the $\Lambda$-subalgebra $\mathcal{R}$ generated by $\theta_\lambda$ for $\lambda\in \XX_\bullet(T)$ is commutative and isomorphic to $\mathcal{O}(\hat T)=\Lambda[\XX_\bullet(T)].$ Under this isomorphism, the center $Z(\mathcal{H})$ is identified with $\Lambda[\XX_\bullet(T)]^W=\mathcal{O}(\widehat{T}/\!/W).$

\begin{defn}
    Let $\xi\in (\hat T/\!/W)(\Lambda).$ Define 
    $$\Rep^{\widehat\unip}(G(F),\Lambda)^{\Adm}_\xi$$
    to be the category of $G(F)$-representations $V$ such that the following conditions hold:
    \begin{enumerate}
        \item $V$ is unipotent, i.e., $H^i(V)$ is generated by its $I$-invariant elements for any integer $i.$
        \item $V$ is admissible, i.e., $\Hom_{\Rep(G(F),\Lambda)}(C,V)$ is a perfect $\Lambda$-module for any compact objects $C$ in $\Rep(G(F),\Lambda).$
        \item When viewed as a $Z(\mathcal{H})$-module, $V^\sI$ is set theoretically supported at the point $\xi.$
    \end{enumerate}
\end{defn}

Let $\xi_{\mathfrak{m},v}\in (\hat T\sslash W)(\Lambda)$ be the conjugacy class of $q^{\frac{1-n}{2}}\rho_{\mathfrak{m}}(\Frob_v)^{\mathrm{ss}}.$ Then 
\begin{prop}\label{U: support of H}
    Assume that $\mathfrak{m}$ is cohomologically generic and
    $H^{2n-2}_{\acute{e}t}(\Sh_{K^vG(O_F)}(\sG_1,\sX_1),\Lambda)_\mathfrak{m}\neq 0.$ Then the representation $\rho_{\mathfrak{m}}$ is unramified at $v.$ Moreover, $H^{2n-2}_{\acute{e}t}(\Sh_{K^v}(\sG_1,\sX_1),\Lambda)_\mathfrak{m}$ lies in the category $\Rep^{\widehat \unip}(G(F),\Lambda)_{\xi_{\mathfrak{m},v}}^\Adm.$ 
\end{prop}
\begin{proof}
    By assumption $H^{2n-2}_{\acute{e}t}(\Sh_{K^vK_v}(\sG_1,\sX_1),\overline\ZZ_\ell)_\mathfrak{m}$ is torsion-free for every compact open subgroup $K_v\subseteq \GL_n(F)$. Then the proof of \cite[Proposition 2.9]{Yan25} works. 
    The unramified property of $\rho_\mathfrak{m}$ at $v$ comes from local-global compatibility when $K_v=G(O_F).$
\end{proof}

In particular, similar to \cite[Proposition 2.9]{Yan25}, if $\mathrm{R}\Gamma(\Sh_{K^vG(O_F)}(\sG_1,\sX_1),\Lambda)_\mathfrak{m}\neq 0,$ then the space $\mathrm{R}\Gamma(\Sh_{K^vG(O_F)}(\sG_1,\sX_1),\Lambda)_\mathfrak{m}$ lies in the category $\Rep^{\widehat\unip}(G(F),\Lambda)^{\Adm}_{\xi_{\mathfrak{m},v}}$ with $\xi_{\mathfrak{m},v}$ defined in Proposition \ref{U: support of H}.

Fix $\xi\in (\hat T/\!/W)(\Lambda).$ Recall the decomposition of Iwahori invariance of objects in $\Rep^{\widehat\unip}(G(F),\Lambda)^{\Adm}_\xi.$ Let $\varsigma: \hat T\rightarrow \hat T/\!/W$ denote the projection. For $x\in \hat T(\Lambda),$ denote $\hat \delta_x=(\text{c-Ind}_\sI^{G(F)}\Lambda)\otimes_{\mathcal{R}}\mathcal{R}_x^\wedge$ as a pro-object in $\Rep^{\widehat\unip}(G(F),\Lambda),$ where $\mathcal{R}_x^\wedge$ is the completion of $\mathcal{R}$ at $x.$ Then
$$
(\text{c-Ind}_\sI^{G(F)}\Lambda)\otimes_{Z(\mathcal{H})}Z(\mathcal{H})_\xi^\wedge\cong \bigoplus_{x\in\varsigma^{-1}(\xi)}\hat\delta_x
$$ as $G(F)$-representations. For any $V\in \Rep^{\widehat\unip}(G(F),\Lambda)^{\Adm}_\xi,$ let $V^{\sI,x}=\Hom_{\Pro\Rep^{\widehat{\unip}}(G(F),\Lambda)}(\hat\delta_x,V).$ Then $V^{\sI,x}$ is set theoretically supported at $x$ and by \cite[Proposition 2.10]{Yan25},
\begin{prop}
    With assumption as above, there is a natural decomposition 
    $$
    V^\sI=\bigoplus_{x\in \varsigma^{-1}(\xi)}V^{\sI,x},
    $$ compatible with $\mathcal{R}$-actions.
\end{prop}

There is another way to describe the decomposition above when $\xi$ is \emph{regular semisimple}, i.e., $\xi$ is in the conjugacy classes of an regular semisimple element in $\hat T(\Lambda).$ 

Let $n=n_1+\cdots+n_t$ be a partition of $n.$ Let $P=P_{n_1,\cdots,n_t}$ be the standard parabolic subgroup of $G$ with Levi subgroup $M\cong \GL_{n_1}\times\cdots\times \GL_{n_t}.$ For a smooth representation $V$ of $M(F),$ we can consider its normalized parabolic induction $\text{n-Ind}_{P(F)}^{G(F)}V.$

\begin{defn}\label{R: level raising pair}
    Let \(\xi\in(\widehat{T}/\!/W)(\Lambda)\) be a regular semisimple element. Let \(E_\xi\subseteq\Lambda^\times\) be the set of eigenvalues of an element in the conjugacy class \(\xi\). Define a set \[Q_\xi=\{(a,b)\in E_\xi\times E_\xi\mid a=qb\}.\] Let \(x=\operatorname{diag}(x_1,\ldots,x_n)\in\varsigma^{-1}(\xi)\) be a lift of \(\xi\) in \(\widehat{T}(\Lambda)\). Define \[P_x=\bigl\{(a,b)\in Q_\xi\mid\text{if }x_i=a\text{ and }x_j=b,\text{ then }i<j\bigr\}\] as a subset of \(Q_\xi\).
\end{defn}

\cite[Proposition 2.17]{Yan25} can easily be generalized to the following:
\begin{prop}\label{R: Hecke action and fixed vector}
Let \(\xi\in(\widehat{T}/\!/W)(\Lambda)\) be a regular semisimple element.
Then the isomorphism classes of irreducible objects in
$
\operatorname{Rep}^{\widehat{\mathrm{unip}}}
(\mathrm{GL}_n(F),\Lambda)_{\xi}^{\mathrm{Adm},\heartsuit}
$
are naturally parametrized by the subsets \(P\subseteq Q_\xi\). Denote by \(\pi_{\xi,P}\) the irreducible representation corresponding to \(P\).
For every \(x\in\varsigma^{-1}(\xi)\) and every irreducible representation \(V\) in this category, we have
\[\dim_\Lambda V^{\sI,x}=
\begin{cases}
1, & \text{if } V\simeq\pi_{\xi,P_x},\\
0, & \text{otherwise}.
\end{cases}
\]
Equivalently,
\[
\dim_\Lambda \pi_{\xi,P}^{\sI,x}=
\begin{cases}
1, & \text{if } P_x=P,\\
0, & \text{if } P_x\neq P.
\end{cases}
\]
Moreover, \(\pi_{\xi,Q_\xi}\simeq\mathrm{St}_\xi\) is the unique Whittaker-generic irreducible representation in this category.
\end{prop}
\begin{remark}
    This suggests that for $V\in \operatorname{Rep}^{\widehat{\mathrm{unip}}}
(\mathrm{GL}_n(F),\Lambda)_{\xi}^{\mathrm{Adm},\heartsuit}$ and $x\in \varsigma^{-1}(\xi),$ $V^{\sI,x}$ can be detected by a suitable choice of parahoric subgroup of $\GL_n(F).$
\end{remark}

We also state an important proposition here even though it will not be used in this article.
\begin{prop}\label{U: rank one}
    Let \(\xi\in(\widehat{T}/\!/W)(\Lambda)\) be a regular semisimple element. Then for any \(x,x'\in\varsigma^{-1}(\xi)\), the space
\[
\operatorname{Hom}_{
  \operatorname{Pro}\operatorname{Rep}^{\widehat{\mathrm{unip}}}
  (G(F),\Lambda)
}
\bigl(\widehat{\delta}_x,\widehat{\delta}_{x'}\bigr)
\]
is concentrated in degree zero and is a free module of rank one over \(Z(\mathcal{H})_{\xi}^{\wedge}\).
\end{prop}
\begin{remark}\label{R: Intertwiner operator}
    The generator can be chosen to be the intertwiner operator in \cite[Section 1.14, 1.15]{HKP10}. Using that the hom space is of rank $1$ the Ihara lemma in \cite{Tao24} can be used to deduce the Ihara lemma in \cite{Yan25} in a very special case. 
\end{remark}

\section{Unipotent categorical local Langlands correspondence}\label{Un}
In this section, we recall the unipotent categorical local Langlands correspondence following \cite[Section 3]{Yan25}.

Let $F$ be a non-archimedean local field over $\QQ_p.$ Let $O_F$ be the ring of integers in $F.$ Let $\varpi\in O_F$ be a uniformizer and $k_F=O_F/(\varpi)$ be the residue field. Denote $q=|k_F|.$ Let $k=\overline{k}_F$ be the algebraic closure of $k_F.$ For a perfect $k_F$-algebra $R,$ denote by $W_{O_F}(R):=W(R)\otimes_{W(k_F)}O_F$ the ring of $O_F$-Witt vectors of $R.$

Let $\mathrm{Perf}^\mathrm{aff}_k$ denote the site of perfect $k$-algebras with \'etale topology. For an object $R\in \mathrm{Perf}^\mathrm{aff}_k,$ denote by $\sigma_R$ the absolute $q$-Frobenius on $R$ and its induced maps on $\Spec R,\Spec W_{O_F}(R)$ and $\Spec W_{O_F}(R)[\frac{1}{p}].$ 

Let $G$ be an unramified connected reductive group over $F.$ Fix a hyperspecial reductive model $\cG/O_F$ with a compatible pinning $(B,T,e).$ Let $\cI$ be the corresponding Iwahori model determined by $B.$ Put $I=\cI(O_F).$ Let $\cG'$ be any parahoric model of $G$ over $O_F.$

Let $\hat G$ be the dual group of $G$ over $\Lambda.$ It is endowed with a pinning $(\hat B,\hat T,\hat e).$ The tuple $(\hat G,\hat B,\hat T,\hat e)$ carries an action of the Weil group $W_F.$ Let ${}^LG$ be the Langlands dual group and $pr:{}^LG\rightarrow W_F$ be the projection map. 

\subsection{Automorphic side}
First we recall some definition needed to form the automorphic side of the unipotent categorical local Langlands correspondence.

\begin{defn}
    Let $LG$ be the group-valued sheaf on $\mathrm{Perf}^{\mathrm{aff}}_k$ that sends $R\in \mathrm{Perf}^{\mathrm{aff}}_k$ to the group $G(W_{O_F}(R)[\frac{1}{p}]).$ Then $LG$ is represented by an ind-perfect scheme. 
    Let $L^+\mathcal{G}'$ be the perfect affine group scheme sending $R\in \mathrm{Perf}^{\mathrm{aff}}_k$ to $\mathcal{G}'(W_{O_F}(R)).$
\end{defn}

\begin{defn}
    Let $\mathrm{Isoc}_G$ be the \'etale stackification of the quotient prestack $[LG/\mathrm{Ad}_{\sigma}LG],$ where $\mathrm{Ad}_\sigma$ is the $\sigma$- conjugation given by $\mathrm{Ad}_\sigma(g)(h)=gh\sigma(g)^{-1}.$ For $R\in \mathrm{Perf}^{\mathrm{aff}}_k,$ the $R$-point of $\mathrm{Isoc}_G$ is identified with the groupoid of $G$-isocrystals $(\mathcal{E},\sigma_\mathcal{E}),$ where $\mathcal{E}$ is a $G$-torsor on $\Spec(W_{O_F}(R)[\frac{1}{p}])$ that is \'etale locally trivial on $R,$ and $\sigma_\mathcal{E}:\sigma_R^*\mathcal{E}\xrightarrow{\sim} \mathcal{E}$ is an isomorphism of $G$-torsors.
\end{defn}

\begin{defn}
    Let $\mathrm{Sht}_{\mathcal{G}'}^{\mathrm{loc}}$ be the \'etale sheafification of the quotient prestack $[LG/\mathrm{Ad}_{\sigma}L^+\mathcal{G}'].$ For $R\in \mathrm{Perf}^{\mathrm{aff}}_k,$ the $R$-points of $\mathrm{Sht}_{\mathcal{G}'}^{\mathrm{loc}}$ is identified with the groupoid of $\mathcal{G}'$-local shtukas $(\mathcal{E},\sigma_{\mathcal{E}}),$ where $\mathcal{E}$ is an $\mathcal{G}'$-torsor over $\Spec(W_{O_F}(R))$ and $\sigma_{\mathcal{E}}:\sigma_R^*(\mathcal{E}|_{\Spec(W_{O_F}(R)[\frac{1}{p}])})\xrightarrow{\sim} \mathcal{E}|_{\Spec(W_{O_F}(R)[\frac{1}{p}])}$ is an isomorphism of $G$-torsors over ${\Spec(W_{O_F}(R))[\frac{1}{p}]}.$
\end{defn}

By \cite[Theorem 3.31, Corollary 3.70]{Zhu25},
\begin{prop}\label{A: stratification of Isoc}
    Let $B(G)=G(\Breve{F})/(g\sim hg\sigma(h)^{-1})$ be the Kottwitz set with $\Breve{F}$ the completion of the maximal unramified extension of $F.$ Then
    \begin{enumerate}
        \item The underlying topological space $|\mathrm{Isoc}_G|$ of $\mathrm{Isoc}_G$ is isomorphic to $B(G).$
        \item For a point $b\in B(G),$ let $i_b:\mathrm{Isoc}_{G,b}\hookrightarrow\mathrm{Isoc}_G$ be the locally closed substack associated to $b.$ Then $\mathrm{Isoc}_{G,b}\simeq \BB_{\mathrm{pro\acute{e}t}}G_b(F).$ Here $\BB_{\mathrm{pro\acute{e}t}}G_b(F)$ is the pro-\'etale classifying stack of the locally profinite group $G_b(F).$
        \item Let $\Shv(-,\Lambda)$ be the $\Lambda$-\'etale ind-constructible (co)sheaf theory defined in \cite[Section 10]{Zhu25}. Then $\Shv(-,\Lambda)$ has a semi-orthogonal decomposition into $\Shv(\mathrm{Isoc}_{G,b},\Lambda)\simeq \mathrm{Rep}(G_b(F),\Lambda)$ for $b\in B(G).$
    \end{enumerate}
\end{prop}

\begin{defn}\label{U: Sheaf category}
We introduce two categories as follows:
\begin{enumerate}
    \item Let $\Rep^{\widehat \unip}(G(F),\Lambda)\subseteq \Rep(G(F),\Lambda)$ be the full subcategory generated by objects of the form c-ind$_P^{G(F)}\pi_P,$ where $P\subseteq G(F)$ is a parahoric with $L_P$ its Levi quotient, and $\pi_P\in \Rep^{\widehat \unip}(L_P),$ regarded as a representation of $P$ via inflation. 
    \item Let $\Rep^{\unip}_{\mathrm{f.g.}}(G(F),\Lambda)\subseteq \Rep_{\mathrm{f.g.}}(G(F),\Lambda)$ be the full subcategory generated by objects of the form c-ind$_P^{G(F)}\pi_P,$ where $P\subseteq G(F)$ is a parahoric with $L_P$ its Levi quotient, and $\pi_P\in \Rep_{\mathrm{c}}^{\unip}(L_P),$ regarded as a representation of $P$ via inflation. 
    \item Let $\Shv^{\widehat \unip}(G(F),\Lambda)\subseteq \Shv(G(F),\Lambda)$ be the category consisting of elements $A\in \Shv(G(F),\Lambda)$ such that $(i_b)^!A\in \Rep^{\widehat \unip}(G_b(F),\Lambda)$ for any $b\in B(G).$
    \item Let $\Shv^{\unip}_{\mathrm{f.g.}}(G(F),\Lambda)\subseteq \Shv(G(F),\Lambda)$ be the category consisting of elements $A\in \Shv(G(F),\Lambda)$ such that $(i_b)^!A\in \Rep^{\unip}_{\mathrm{f.g.}}(G_b(F),\Lambda)$ for any $b\in B(G).$
\end{enumerate}
\end{defn}
\begin{prop}
    Let $\xi\in (\hat T\sslash W)(\Lambda).$ The subcategory $\Rep^{\unip}_{\mathrm{f.g.}}(G(F),\Lambda)_{\xi}\subseteq \Rep_{\mathrm{f.g.}}(G(F),\Lambda)$ is equivalent to $\Rep^{\widehat\unip}(G(F),\Lambda)^{\Adm}_\xi.$
\end{prop}
\begin{proof}
    By \cite[Lemma 2.8]{Yan25}, there is a fully faithful embedding of $\Rep^{\widehat\unip}(G(F),\Lambda)^{\Adm}_\xi$ into $\Rep^{\unip}_{\mathrm{f.g.}}(G(F),\Lambda)_\xi.$ On the other hand, $\text{c-Ind}_\sI^{G(F)}\Lambda\in \Rep^{\unip}_{\mathrm{f.g.}}(G(F),\Lambda)_\xi$ is a compact projective generator. This shows that for any $V\in \Rep^{\unip}_{\mathrm{f.g.}}(G(F),\Lambda)_\xi,$ $V^\sI$ is a perfect $\cH_\sI$ module. Hence for every integer $j,$ $H^j(V^I)$ is finitely generated over $Z(\cH_\sI).$
    Since $V^I$ is supported at $\xi,$ $V^I$ is perfect over $\Lambda.$ This shows that $V\in \Rep^{\widehat\unip}(G(F),\Lambda)^{\Adm}_\xi$ by the remark before \cite[Definition 2.7]{Yan25}.
\end{proof}

\subsection{Spectral side}
Next we recall some definition needed to form the spectral side of the unipotent categorical local Langlands correspondence.

\begin{defn} 
We have the following two definitions:
\begin{enumerate}
    \item For an $\Lambda$-algebra $R,$ a \emph{Langlands parameter} (or \emph{$L$-parameter}) of $G$ with coefficients in $R$ is a strongly continuous homomorphism $\phi:W_F\rightarrow \hat G(R)\rtimes W_F$ such that the composition $pr\circ \phi: W_F\rightarrow W_F$ is the identity map. We can write $\phi=(\phi_0,pr)$ where $\phi_0:W_F\rightarrow \hat G(R)$ is a strongly continuous $1$-cocyle as defined in \cite[Section 2.1.1]{Zhu25}.
    \item Let $I_F\subseteq W_F$ be the inertia subgroup and $P_F\subseteq W_F$ be the wild inertia subgroup. An $L$-parameter $\phi:W_F\rightarrow {}^LG(\Lambda)$ is called \emph{unipotent} if $\phi_0$ is trivial on $P_F$ and unipotent in $\hat G(\Lambda)$ for any $x\in I_F.$
\end{enumerate}
\end{defn}

\begin{defn}
We introduce moduli space of Langlands parameters as follows:
\begin{enumerate}
    \item Let $\Loc_{{}^LG,F}$ be the \emph{stack of $L$-parameters} of $G$ over $\Lambda$ as in \cite[Section 2.1]{Zhu25}.
    \item Let $\Loc_{{}^LG,F}^{\widehat\unip}$ be the \emph{stack of unipotent $L$-parameters} as in \cite[Section 2.2.2]{Zhu25} which can also be identified with the (derived) $\phi$-fixed points stack $\mathcal{L}_\phi(\mathcal{U}_{\hat G}^\wedge/\hat G),$ where $\mathcal{U}_{\hat G}^\wedge$ is the completion of $\hat G$ along the unipotent cone $\mathcal{U}_{\hat G}.$ Here $\phi$ acts on $\mathcal{U}_{\hat G}^\wedge$ by sending $g$ to $\sigma(g)^{1/q},$ where $\sigma$ is the arithmetic Frobenius in $W_F.$
    \item Let $\hat B^-$ be the Borel subgroup of $\hat G$ opposite to $\hat B.$ Define $\Loc^\unip_{{}^LB^-,F}=\mathcal{L}_\phi(\hat U^-/\hat B^-).$ We have a natural morphism $q^\spec:\Loc^\unip_{{}^LB^-,F}\rightarrow \Loc_{{}^LG,F}^{\widehat\unip}$ induced by the natural morphism $\hat U^-/\hat B^-\rightarrow \mathcal{U}_{\hat G}^\wedge/\hat G.$
\end{enumerate}
\end{defn}
\begin{defn}
    Define the \emph{coherent Springer sheaf} as
    $$\CohSpr=\CohSpr^\unip_{{}^LG,F}:=(q^\spec)_*\omega_{\Loc^\unip_{{}^LB^-,F}},$$
    where $\omega_{\Loc^\unip_{{}^LB^-,F}}$ is the dualizing sheaf on $\Loc^\unip_{{}^LB^-,F}.$
\end{defn}

Now we can state the unipotent categorical local Langlands correspondences by \cite[Theorem 5.4]{Zhu25}.
\begin{thm}
    Under the assumption as above, when $\ell$ is large relative to $G$ in the sense of \cite[Section 5.1]{Zhu25} there is a fully faithful embedding
    $$
    \LL^\unip:\Shv^\unip_{\mathrm{f.g.}}(\Isoc_G,\Lambda)\hookrightarrow\Coh(\Loc^{\widehat\unip}_{{}^LG,F})
    $$
    of $\Lambda$-linear categories. Under the above embedding, $\LL((i_1)_*\mathrm{c\text{-}Ind}_I^{G(F)}\Lambda)=\CohSpr,$ with $i_1:\BB G(F)\simeq \Isoc_{G,1}\hookrightarrow \Isoc_G$ induced by $1\in B(G).$
\end{thm}

We also recall the Hecke operators defined in \cite[Section 3.3.2]{Zhu25}.
Let $V\in \Rep(\hat G)^\heartsuit$ be a finite dimensional representation. Define the Hecke operators 
$$
T_V: \Shv^{\unip}_{\mathrm{f.g.}}(\Isoc_G,\Lambda)\rightarrow \Shv^{\unip}_{\mathrm{f.g.}}(\Isoc_G,\Lambda)
$$
by $T_V(\cF)=\widetilde{V}\star \cF,$ where $\star$ is the spectral action defined in \cite[Proposition 3.12]{YZ25} and $\widetilde{V}$ is the associated vector bundle pulled back along $\Loc^{\widehat\unip}_{{}^LG,F}\rightarrow \BB\hat G$. Then $\LL^\unip(T_V(\cF))=\LL^\unip(\cF)\otimes \widetilde{V}.$
When $E/F$ is an unramified extension of non-archimedean local fields and $G_0=\Res_{E/F}G.$ We have the following proposition by \cite[Proposition 3.10]{Yan25}.
\begin{prop}
    There are natural isomorphisms
    $$
    \Isoc_G\simeq \Isoc_{G_0}\text{ and } \Loc^{\widehat\unip}_{{}^LG,F}\simeq \Loc^{\widehat\unip}_{{}^LG_0,E},
    $$
    and the functor $\LL^\unip$ is compatible with the above isomorphisms.
\end{prop}
\section{Generalized Ihara lemma}\label{G}
In this section, we recall the main result of \cite{Yan25}.
\subsection{Localizing at regular semisimple parameters}
Let $G=\GL_{n,F}.$ Assume that $\ell$ is banal. Recall that 
$$
\operatorname{Loc}_{{}^{L}G,F}^{\widehat{\mathrm{unip}}}\simeq\left\{(x,y)\in\widehat{G}\times\mathcal{U}_{\widehat{G}}^{\wedge}\;\middle|\;xy^{q}x^{-1}=y\right\}/\widehat{G}.
$$ There is a morphism $\operatorname{Loc}_{{}^{L}G,F}^{\widehat{\mathrm{unip}}}\rightarrow \hat G/\!/\hat G\cong \hat T/\!/W$ given by sending $(x,y)$ to the conjugacy class $\xi$ of $x.$ Then for any $\xi\in \hat T/\!/W(\Lambda)$ regular semisimple, denote by $$\widehat{L}_{\xi}:=\operatorname{Loc}_{{}^{L}G,F}^{\widehat{\mathrm{unip}}}\times_{\widehat{T}/\!/W}\bigl(\widehat{T}/\!/W\bigr)_{\xi}^{\wedge}$$ the formal completion of $\operatorname{Loc}_{{}^{L}G,F}^{\widehat{\mathrm{unip}}}$ along the preimage of $\xi.$ Then $\Coh(\hat L_\xi)$ is the full subcategory of $\Coh(\Loc^{\widehat\unip}_{{}^LG,F})$ consisting of objects that are set-theoretically supported on the preimages of $\xi.$ By \cite[Proposition 3.11]{Yan25}, the functor $\LL^{\unip}\circ(i_1)_*$ sends objects in $\Rep^{\widehat\unip}(G(F),\Lambda)^{\Adm}_\xi$ to $\Coh(\hat L_\xi).$

Since $\ell$ is banal, there is an element $x_{\mathrm{std}}=\operatorname{diag}(x_1,\ldots,x_n)\in\widehat{T}(\Lambda)$ lifting $\xi$ such that $x_i=qx_j$ only when $j=i+1$. In particular, $P_{x_{\mathrm{std}}}=Q_\xi$. Using $x_{\mathrm{std}}$, we identify $Q_\xi$ with a subset of $\{1,\ldots,n-1\}$ by
$Q_\xi=\bigl\{i\in\{1,\ldots,n-1\}\mid x_i=qx_{i+1}\bigr\}.$ Then by \cite[Proposition 3.12]{Yan25},

\begin{prop}\label{L: localizing parameters}
There is an isomorphism of formal stacks
\[\widehat{L}_\xi\simeq\operatorname{Spf}\left(\frac{\Lambda[v_i]_{i\in Q_\xi}[[u_1,\ldots,u_n]]}{(u_iv_i)_{i\in Q_\xi}}\right)\big/\widehat{T},\]
where $\widehat{T}$ acts on $u_1,\ldots,u_n$ trivially and acts on $v_i$ with $i\in Q_\xi$ via the character $\alpha_i$. Here $\alpha_i=\varepsilon_i-\varepsilon_{i+1} \in\mathbb{X}^{\bullet}(\widehat{T})$ is the $i$-th simple root of $\widehat{G}=\mathrm{GL}_n$.
\end{prop}
\begin{remark}\label{L:universal Frob eigenvalue}
    Let $\sigma\in W_F$ be the arithmetic Frobenius element and $\Frob_v=\sigma^{-1}$ be the geometric Frobenius element. Consider the universal $L$-parameter $\varphi^{\mathrm{univ}}$ over $\hat L_\xi.$ Viewing the coefficient ring as $O(\hat L_\xi),$ then $\varphi^{\mathrm{univ}}(\Frob_v)$ has eigenvalues $\tilde{u}_1,\dots, \tilde{u}_n$ such that $u_n=\tilde u_n-x_n$ and $u_i=\tilde u_i-\frac{x_{i}}{x_{i+1}}\tilde u_{i+1}.$
\end{remark}

Let $j_\xi\colon \widehat{L}_\xi \to \operatorname{Loc}_{{}^{L}G,F}^{\widehat{\mathrm{unip}}}$ be the natural embedding. For a subset $P\subset Q_\xi$, let $X_P\subseteq\widehat{L}_\xi$ be the closed substack defined by the equations $v_i=0$ for every $i\in Q_\xi\setminus P$. Then by \cite[Proposition 3.13]{Yan25},

\begin{prop}
There is a natural isomorphism
\[
(j_\xi)^*\operatorname{CohSpr}
\cong
\bigoplus_{x\in\varsigma^{-1}(\xi)}
\mathcal{O}_{X_{P_x}}
\]
of pro-coherent sheaves on $\widehat{L}_\xi.$
\end{prop}
\begin{remark}\label{L: preimage of O_x}
For $V\in \Rep^{\widehat\unip}(G(F),\Lambda)^{\Adm}_\xi,$ $
V^{I,x}
$ is isomorphic to $
\operatorname{Hom}_{\operatorname{ProCoh}(\widehat{L}_\xi)}
\left(
\mathcal{O}_{X_{P_x}},
\mathbb{L}^{\mathrm{unip}}\bigl((i_1)_*V\bigr)
\right)$ naturally for $x\in\varsigma^{-1}(\xi).$ Hence $\LL^\unip((i_1)_*(\hat \delta_x))\cong \mathcal{O}_{X_{P_x}}$ as pro-objects in $\mathrm{Coh}(\hat L_\xi)$ for $x\in\varsigma^{-1}(\xi).$ 
\end{remark}

By the proof of Proposition \ref{U: rank one} in \cite{Yan25}, for any $x,x'\in \varsigma^{-1}(\xi),$ if we denote $P=P_{x'}\cap P_x,$ then we have a natural surjection $\beta:\mathcal{O}_{X_{P_x}}\twoheadrightarrow \mathcal{O}_{X_{P}}$ and an injection $\alpha:=\prod_{j\in P_{x'}\backslash P}u_j:\mathcal{O}_{P}\hookrightarrow\mathcal{O}_{P_{x'}}.$ Then $\alpha\circ\beta$ gives a generator in $H^0\operatorname{Hom}_{\operatorname{ProCoh}(\widehat{L}_\xi)}
\left(\mathcal{O}_{X_{P_x}},\mathcal{O}_{X_{P_{x'}}}\right)$ and denote it by $\gamma_{x,x'}.$ It can be viewed as the image of the generator of $\operatorname{Hom}_{
  \operatorname{Pro}\operatorname{Rep}^{\widehat{\mathrm{unip}}}
  (G(F),\Lambda)
}
\bigl(\widehat{\delta}_x,\widehat{\delta}_{x'}\bigr)$ under $\LL^\unip\circ(i_1)_*.$ 
\subsection{Cohomology of Shimura varieties via coherent sheaves}

Recall the unitary Shimura data $(\sG_0,\sX_0)$ and $(\sG_1,\sX_1)$ defined in Section~\ref{U: unitary Shimura data}. Let $K^p$ be the neat open compact subgroup and $K_p^v$ be the Iwahori subgroup we fixed in Section~\ref{U:unitary shimura variety}. Let $\sK_{v}=\GL_n(O_F)\subseteq \GL_n(F)$ and $\sI\subseteq \GL_n(F)$ be the standard Iwahori subgroup. Here $B$ is the Borel subgroup consisting of upper triangular matrices contained in $\GL_n.$ For $K=K_pK_vK_p^v$ with $K_v=\sK_v$ or $\sI$ and $a=0,1,$ we have defined $\mathscr{S}^{\ext}_{K}(\sG_a,\sX_a)$ to be the integral model of the extended unitary Shimura variety ${\Sh}^{\ext}_K(\sG_a,\sX_a)$ over $O_F$ and denote by $\overline{\Sh}^{\ext}_K(\sG_a,\sX_a)_k$ the geometric special fiber over $k=\overline{\FF}_p.$ 

Recall we have set $G=\GL_n,G_0=\Res_{F/\QQ_p}\GL_n$ and $\sG_{a,\overline{\QQ}_p}=G_0\times H$ for $a=0,1.$ Generally, for $\mu$ a dominant coweight of $G_0,$ we denote by $\Isoc_{G_0,\leq \mu}$ the closed substack as union of $\Isoc_{G_0,b}$ with $b\in B(G_0,\mu).$ Denote by $i_{\leq \mu}$ the natural closed embedding. Let $\mu^*$ be the dominant Weyl translate of $-\mu$ and define $\Sht_{\cK_v,\mu}^{\mathrm{loc}}$ to be the closed substack of $\Sht_{\cK_v}^{\mathrm{loc}}$ classifying local $K_v$-shtukas $\sigma^*\mathcal{E}\dashrightarrow \mathcal{E}$ bounded by $\mu^*.$ Here $\cK_v$ stands for the hyperspecial or Iwahori group scheme over $\ZZ_p$ associated to $K_v.$

Let $\mu_a$ be the Hodge cocharacter associated to $(\sG_a,\sX_a).$ Let $\mu_{a,1}:\GG_{m,\overline{\QQ}_p}\rightarrow(G_0)_{\overline{\QQ}_p}$ be the projection of $\mu$ to the first component and $\mu_{a,2}:\GG_{m,\overline{\QQ}_p}\rightarrow H_{\overline{\QQ}_p}$ be the projection of $\mu$ to the second component. 


\begin{prop}\label{C: perfect version Cartesian diagram}
    There is a perfect stack $\Igs_{K^v}^a$ over $k$ that fits into a Cartesian diagram
    \[
    \begin{tikzcd}[row sep=large, column sep=large]
    \Sh_{K}^{\ext}
    (\sG_a,\sX_a)_{k}^{\mathrm{perf}}
      \arrow[r, "\operatorname{loc}_v"]
      \arrow[d, "\operatorname{Nt}^{\mathrm{glob}}"']
    &
    \operatorname{Sht}_{\cK_v,\mu_{a,1}}^{\mathrm{loc}}
      \arrow[d, "\operatorname{Nt}"]
    \\
    \operatorname{Igs}_{K^v}^{a}
      \arrow[r, "\operatorname{loc}_v^{0}"]
    &
    \operatorname{Isoc}_{G_0,\leq \mu_{a,1}^{*}} .
    \end{tikzcd}
    \]
\end{prop}
\begin{proof}
    It follows from \cite[Section 6.5]{DvHKZ24} and a similar proof of \cite[Proposition 4.3]{Yan25} for $K_v=\sI.$
\end{proof}

By \cite[Proposition 4.4]{Yan25}, $\Igs_{K^v}^1\times_{\Isoc_{G_0,\leq\mu_{1,1}^*}}\Isoc_{G_0,b_1}\simeq \Igs_{K^v}^0.$ Here $b_1$ is the basic element both in $B(G_0,\mu_{0,1}^*)$ and $B(G_0,\mu_{1,1}^*).$
Let $\Sh_{K}^{\ext}
(\sG_a,\sX_a)_{k,b_1}^{\mathrm{perf}}:=\Sh_{K}^{\ext}
(\sG_a,\sX_a)_{k}^{\mathrm{perf}}\times_{\operatorname{Isoc}_{G_0,\leq \mu_{a,1}^{*}}}\operatorname{Isoc}_{G_0,b_1}$ be the basic locus of $\Sh_{K}^{\ext}
(\sG_a,\sX_a)_{k}^{\mathrm{perf}}$ which has dimension $n-1$ when $a=1,K_v=\sK_v$ by \cite[Theorem 1.1]{Ham15}.

As $\Sh_{K}^{\ext}(\sG_a,\sX_a)_{k}^{\mathrm{perf}}\simeq \operatorname{Igs}_{K^v}^{a}\times_{\operatorname{Isoc}_{G_0,\leq \mu_{a,1}^{*}}}\operatorname{Sht}_{\cK_v,\mu_{a,1}}^{\mathrm{loc}},$ $\Frob_v$ on $\Sh_{K}^{\ext}(\sG_a,\sX_a)_{k}^{\mathrm{perf}}$ is induced by the corresponding $\Frob_{\operatorname{Igs}_{K^v}^{a}}$ on $\operatorname{Igs}_{K^v}^{a}$ and $\Frob_{\operatorname{Sht}_{\cK_v,\mu_{a,1}}^{\mathrm{loc}}}$ on $\operatorname{Sht}_{\cK_v,\mu_{a,1}}^{\mathrm{loc}}.$ Define $\cH^v:=\Lambda[K_p^v\backslash H(\QQ_p)/K_p^v].$ Recall that $H=\GG_{m,\QQ_p}\times \prod_{v'\in \Pi_p\\v'\neq v}\Res_{\sF_{v'}/\QQ_p}\sD_{\sF_{v'}}^\times.$ Let $H'=\prod_{v'\in \Pi_p\\v'\neq v}\Res_{\sF_{v'}/\QQ_p}\sD_{\sF_{v'}}^\times.$ Then $H=\GG_m\times H'$ and put $T_{(p^{-[F:\QQ_p]},1)}:=\mathbbm{1}_{K^v_p(p^{-[F:\QQ_p]},1)K^v_p}\in \cH^v.$
\begin{prop}
    For $a=0,1,$ the action of $\Frob_{\Igs^a_{K^v}}$ on $\mathrm{R}\Gamma\!\left(
  \operatorname{Sh}_{K^v\sI}^{\ext}
  (\sG_a,\sX_a)_{\overline{\mathbb{Q}}_p},
  \Lambda(d_a/2)
\right)[d_a]$ is given by $T_{(p^{-[F:\QQ_p]},1)}.$
\end{prop}
\begin{proof}
    Let $b_2=\mu_{a,2}^*(p)=(p^{-1},1)$ be the basic element of $B(H,\mu_{a,2}).$ Take the $H(\QQ_p)$-isocrystal $D_{b_2}$ determined by $*\rightarrow \BB H(\QQ_p).$
    Recall the proof of \cite[Proposition 4.3]{Yan25}, for any perfect $k$-algebra $R,$
    $\Igs_{K^v}^a$ maps $R$ to $(A,u)$ up to quasi-isogeny where $A\in \Sh_{K}^{\ext}(\sG_a,\sX_a)_{k}^{\mathrm{perf}}(R)$ and $u:D_{b_2}\xrightarrow{\sim} D_A.$ Here $D_A$ is the isocrystal determined by $A.$ Let $F_{D_A}:\sigma^* D_A\to D_A$ be the Frobenius isomorphism. Then $F_{D_A}\circ \sigma^*\eta=\eta\circ b_2.$ This shows that 
    $$
    F_{D_A}^{[F:\QQ_p]}\circ (\sigma^{[F:\QQ_p]})^*\eta=\eta\circ (p^{-{[F:\QQ_p]}},1).
    $$
    Hence we finish the proof by considering the moduli interpretation of $\Sh_{K}^{\ext}(\sG_a,\sX_a)_{k}^{\mathrm{perf}}.$
\end{proof}

When $K_v=\sI,$ put $\delta:\operatorname{Sht}_{\sI,\mu_{a,1}}^{\mathrm{loc}}\rightarrow L^+\sI\backslash LG_0/L^+\sI$ as in \cite[Remark 3.10]{Zhu25} and $Z_{\mu_{a,1}}$ the central sheaf over $L^+\sI\backslash LG_0/L^+\sI$ associated to the irreducible representation of $\hat G_0$ of highest weight $\mu_{a,1}.$ Then $(\loc_v)^!\delta^!Z_{\mu_{a,1}}$ is canonically isomorphic to $R\Psi\Lambda(d/2)[d]$ with $d=\dim \mathscr{S}_{K}^{\ext}(\sG_a,\sX_a)_{k}.$ Let $\Delta_e$ be the standard object. Then $\Nt_*\delta^!Z_{\mu_{1,1}}=T_{V_{\mu_{1,1}}}(\Nt_*\delta^!\Delta_e)$
and $\LL^{\unip}(\Nt_*\delta^!Z_{\mu_{1,1}})\simeq \LL^{\unip}(\Nt_*\delta^!\Delta_e)\otimes \widetilde{V}_{\mu_{a,1}}\simeq \LL^{\unip}((i_1)_*\text{c-Ind}_\sI^{G(F)}\Lambda)\otimes \widetilde{V}_{\mu_{a,1}},$ which is exactly $\CohSpr\otimes \widetilde{V}_{\mu_{a,1}}.$

\begin{defn}\label{C: Igusa sheaf}
    For $a=0,1,$ let $\omega_{\Igs_{K^v}^a}\in \Shv(\Igs_{K^v}^a,\Lambda)$ be the dualizing sheaf and $\mathcal{P}^{\widehat{\unip}}$ be the right adjoint of the embedding $\Shv^{\widehat\unip}(\Isoc_{G_0},\Lambda)\hookrightarrow\Shv(\Isoc_{G_0},\Lambda).$
    \begin{enumerate}
    \item Define the \emph{Igusa sheaf}
    $$
    \mathcal{I}gs_{K^v}^a:=(i_{\leq \mu_{a,1}^*})_*(\loc_v^0)_\flat(\omega_{\Igs_{K^v}^a})\in \Shv(\Isoc_{G_0,\leq \mu_{a,1}^*},\Lambda).
    $$
    Here $(\loc_v^0)_\flat$ is the right adjoint of $(\loc_v^0)^!: \Shv(\Igs_{K^v}^a,\Lambda)\rightarrow \Shv(\Isoc_{G_0,\leq \mu_{a,1}^*},\Lambda).$
    \item Define the \emph{(unipotent) coherent Igusa sheaf}
    $$
    \mathfrak{I}^a:=\LL^\unip(\mathcal{P}^{\widehat{\unip}}(\mathcal{I}gs_{K^v}^a))\in \text{IndCoh}(\Loc_{{}^LG_0,\QQ_p}^{\widehat{\unip}}).
    $$
    \item Consider $\TT^S\otimes \cO(\hat T\sslash W)$-actions on $\mathfrak{I}^a,$ denote the decomposition in \cite[Lemma 4.9]{Yan25} by
    $$
    \mathfrak{I}^a=\bigoplus_{\mathfrak{n},\xi}\mathfrak{I}_{\mathfrak{n},\xi}^a.
    $$
    Here $(\mathfrak{n},\xi)\in (\Spec \TT^S\times \hat T\sslash W)(\Lambda)$ and $\mathfrak{I}^a_{\mathfrak{n},\xi}$ is set theoretically supported at $(n,\xi).$ In particular define 
    $\overline{\mathfrak{I}}^a_{\mathfrak{m}}:=\mathfrak{I}^a_{\mathfrak{n},\xi_{\mathfrak{m},v}}.$
    \end{enumerate}
\end{defn}

Note that there an action of $\TT^S\times \cH_\cI^v$ on both $\mathcal{I}gs_{K^v}^a,\mathfrak{I}^a.$ By \cite[Corollary 1.9]{Zhu25}, there is an action of $\mathcal{H}_\sI$ on $\CohSpr.$ Let $V_{\mu_{a,1}}$ be the irreducible representation of $\hat G_0$ with highest weight $\mu_{a,1}$ and $\widetilde V_{\mu_{a,1}}$ be its pullback to $\Loc^{\widehat \unip}_{{}^LG_0,\QQ_p}$ via the natural map. Let $\Frob_v\in W_F$ be the geometric Frobenius element. Recall the maximal Hecke ideal $\mathfrak{m}$ and $\xi_{\mathfrak{m},v}$ chosen before, then 
\begin{thm}\label{C: YZ's main result}
    Assume that $T_{(p^{-[F:\QQ_p]},1)}$ acts trivially on $\mathrm{R}\Gamma\!\left(
  \operatorname{Sh}_{K^v\sI}^{\ext}
  (\sG_a,\sX_a)_{\overline{\mathbb{Q}}_p},
  \Lambda(d_a/2)
\right)[d_a],$
    there is an $\mathcal{H}_\sI\times \TT^S\times \Frob_v^{\ZZ}$-equivariant isomorphism 
    $$\mathrm{R}\Gamma\!\left(
  \operatorname{Sh}_{K^v\sI}^{\ext}
  (\sG_a,\sX_a)_{\overline{\mathbb{Q}}_p},
  \Lambda(d_a/2)
\right)[d_a]
\simeq
\operatorname{Hom}_{
  \operatorname{IndCoh}\!\left(
    \operatorname{Loc}_{{}^{L}G_0,\mathbb{Q}_p}^{\widehat{\mathrm{unip}}}
  \right)
}\!\left(
  \widetilde{V}_{\mu_{a,1}} \otimes \operatorname{CohSpr},
  \mathfrak{I}^{a}
\right).$$ Here $d_a=2a(n-a)$ is the dimension of $\Sh_{K}(\sG_a,\sX_a).$ In particular, after localizing at $\mathfrak{m},$ we have $\mathcal{H}_\cI\times \TT^S\times \Frob_v^{\ZZ}$-equivariant isomorphisms
$${
  \mathrm{R}\Gamma\!\left(
    \operatorname{Sh}_{K^v \sI}^{\ext}
    (\sG_0,\sX_0)_{\overline{\mathbb{Q}}_p},
    \Lambda
  \right)
}_{\mathfrak{m}}
\simeq
\bigoplus_{\substack{
  x \in \bar{\varsigma}^{-1}(\xi_{\mathfrak{m},v})
}}
\operatorname{Hom}_{
  \operatorname{ProCoh}\!\left(
    \widehat{\mathcal{L}}_{[x_{\mathfrak{m},v}]}
  \right)
}\!\left(
  \mathcal{O}_{X_{P_x}},
  \overline{\mathfrak{I}}_{\mathfrak{m}}^{0}(-\chi)
\right).$$

$${
  \mathrm{R}\Gamma\!\left(
    \operatorname{Sh}_{K^v \sI}^{\ext}
    (\sG_1,\sX_1)_{\overline{\mathbb{Q}}_p},
    \Lambda(n-1)
  \right)
}_{\mathfrak{m}}[2n-2]
\simeq
\bigoplus_{\substack{
  1 \leq i,j \leq n \\
  x \in \bar{\varsigma}^{-1}(\xi_{\mathfrak{m},v})
}}
\operatorname{Hom}_{
  \operatorname{ProCoh}\!\left(
    \widehat{\mathcal{L}}_{[\xi_{\mathfrak{m},v}]}
  \right)
}\!\left(
  \mathcal{O}_{X_{P_x}}(\varepsilon_i-\varepsilon_j),
  \overline{\mathfrak{I}}_{\mathfrak{m}}^{1}(-\chi)
\right).$$ Here $\chi=(1,\dots,1)\in \XX^\bullet(\hat T).$
\end{thm}
\begin{proof}
    The Frobenius action on the right hand side is supposed to be induced by the Frobenius action on $\widetilde{V}_{\mu_{a,1}}$ for $a=0,1.$
    This follows from \cite[Theorem 4.7]{Yan25} and \cite[Lemma 4.25]{YZ25} for $G_0.$ The cases of localizing at $\mathfrak{m}$ follows from Proposition~\ref{U: support of H} and \cite[Proposition 2.9]{Yan25}.
\end{proof}

Let $\varpi\in O_F$ be a uniformizer. Let $\mathrm{S}=\mathbbm{1}_{\sI \varpi I_n \sI}\in \cH_\cI.$ Then $\mathrm{S}$ on $\mathrm{R}\Gamma\!\left(
  \operatorname{Sh}_{K^v\sI}^{\ext}
  (\sG_a,\sX_a)_{\overline{\mathbb{Q}}_p},
  \Lambda(d_a/2)
\right)_\mathfrak{m}[d_a]$ is $\prod^n_{i=1}\tilde u_i$ acting on the right hand side of the isomorphisms in Theorem~\ref{C: YZ's main result} for $a=0,1.$ Now we can state the main result of \cite{Yan25}:
\begin{thm}\label{C: Main result of Yang}
    Let $\mathfrak{m}\subseteq \TT^S$ be a maximal ideal such that $\mathrm{R}\Gamma\!\left(
    \operatorname{Sh}_{K^v \sK_v}^{\ext}
    (\sG_0,\sX_0)_{\overline{\mathbb{Q}}_p},
    \Lambda
  \right)_{\mathfrak{m}}\neq 0.$ Assume
    the following conditions hold:
    \begin{enumerate}
        \item $\ell$ is banal at $v.$
        \item $\xi_{\mathfrak{m},v}$ is regular semisimple.
        \item $F$ is unramified over $\QQ_p$ and $F\neq \QQ_p.$
        \item $\mathfrak{m}$ is cohomologically generic.
    \end{enumerate}
    Let $x,x'\in \hat T(\Lambda)$ be two lifts of $\xi_{\mathfrak{m},v}$ such that $P_{x'}\subseteq P_x.$ Then we have:
    \begin{enumerate}
        \item There is a morphism 
        $$
            \gamma_{x,x'}: \operatorname{Hom}_{
      \operatorname{ProCoh}\!\left(
        \widehat{\mathcal{L}}_{[\xi_{\mathfrak{m},v}]}
      \right)
    }\!\left(
      \mathcal{O}_{X_{P_x}},
      \overline{\mathfrak{I}}_{\mathfrak{m}}^{0}(-\chi)
    \right)\rightarrow \operatorname{Hom}_{
      \operatorname{ProCoh}\!\left(
        \widehat{\mathcal{L}}_{[\xi_{\mathfrak{m},v}]}
      \right)
    }\!\left(
      \mathcal{O}_{X_{P_{x'}}},
      \overline{\mathfrak{I}}_{\mathfrak{m}}^{0}(-\chi)
    \right)
    $$
     is surjective.
     \item There is a morphism 
        $$
            \gamma_{x',x}: \operatorname{Hom}_{
      \operatorname{ProCoh}\!\left(
        \widehat{\mathcal{L}}_{[\xi_{\mathfrak{m},v}]}
      \right)
    }\!\left(
      \mathcal{O}_{X_{P_{x'}}},
      \overline{\mathfrak{I}}_{\mathfrak{m}}^{0}(-\chi)
    \right)\rightarrow \operatorname{Hom}_{
      \operatorname{ProCoh}\!\left(
        \widehat{\mathcal{L}}_{[\xi_{\mathfrak{m},v}]}
      \right)
    }\!\left(
      \mathcal{O}_{X_{P_{x}}},
      \overline{\mathfrak{I}}_{\mathfrak{m}}^{0}(-\chi)
    \right)$$
    \end{enumerate}
    is injective.
\end{thm}
\begin{proof}
    By abuse of notation here, we use $\gamma_{x,x'}$ for the morphism induced by $\gamma_{x',x}:\mathcal{O}_{P_{x'}}\rightarrow\mathcal{O}_{P_x}.$ Then $\gamma_{x,x'}$ and $\gamma_{x',x}$ are exactly the morphisms $\alpha_{x,x'}$ and $\beta_{x,x'}$ in \cite[Theorem 2.23]{Yan25}.
\end{proof}

For our later use, we need a modification of Theorem~\ref{C: Main result of Yang}. Let $\mathsf{L}=\sF \sE_0\sE_1.$ Choose a prime $w$ of $\mathsf{L}$ lying over $v$ such that $\mathsf{L}_w=F.$
\begin{prop}\label{C: indefinite Ihara lemma}
    Let $\mathfrak{m}\subseteq \TT^S$ be a maximal ideal such that $\mathrm{R}\Gamma\!\left(
    \operatorname{Sh}_{K^v \sK_v}^{\ext}
    (\sG_0,\sX_0)_{\overline{\mathbb{Q}}_p},
    \Lambda
  \right)_{\mathfrak{m}}\neq 0.$ Assume the following conditions hold:
    \begin{enumerate}
        \item $\ell$ is banal at $v.$
        \item $\xi_{\mathfrak{m},v}$ is regular semisimple. 
        \item $\mathrm{S}$ and $T_{(p^{-[F:\QQ_p]},1)}$ act trivially on $\mathrm{R}\Gamma\!\left(
          \operatorname{Sh}_{K^v\sI}^{\ext}
          (\sG_a,\sX_a)_{\overline{\mathbb{Q}}_p},
          \Lambda(d_a/2)
        \right)_\mathfrak{m}[d_a]$ for $a=0,1.$
        \item $F$ is unramified over $\QQ_p$ and $F\neq \QQ_p.$
        \item $\mathfrak{m}$ is cohomologically generic.
        \item  For each irreducible Jordan-H\"older factor $S$ of $H^{2n-2}_{\acute{e}t}(\operatorname{Sh}_{K^v \sK_v}^{\ext}(\sG_1,\sX_1)_{\overline{\mathbb{Q}}_p},\Lambda(n-1))_\mathfrak{m},$ as a $\Lambda[\Gal_\mathsf{L}]$-module, assume that if $q$ is a generalized eigenvalue of $\Frob_w$ on $S,$ then $1$ is also a generalized eigenvalue.
    \end{enumerate}
    Let $x,x'\in \hat T(\Lambda)$ be two lifts of $\xi_{\mathfrak{m},v}$ such that $P_{x'}=\emptyset\subseteq P_x=\{(x_i,x_{i+1})\}$ for some integer $1\leq i\leq n-1.$ Then we have:
    The induced morphism 
    $$
        \gamma_{x,x'}: \operatorname{Hom}_{
      \operatorname{ProCoh}\!\left(
        \widehat{\mathcal{L}}_{[\xi_{\mathfrak{m},v}]}
      \right)
    }\!\left(
      \mathcal{O}_{X_{P_x}}(\varepsilon_{i+1}-\varepsilon_{i}),
      \overline{\mathfrak{I}}_{\mathfrak{m}}^{1}(-\chi)
    \right)\rightarrow \operatorname{Hom}_{
      \operatorname{ProCoh}\!\left(
        \widehat{\mathcal{L}}_{[\xi_{\mathfrak{m},v}]}
      \right)
    }\!\left(
      \mathcal{O}_{X_{P_{x'}}}(\varepsilon_{i+1}-\varepsilon_{i}),
      \overline{\mathfrak{I}}_{\mathfrak{m}}^{1}(-\chi)
    \right)
    $$
    is surjective.
\end{prop}
\begin{proof}
    By Proposition~\ref{R: Hecke action and fixed vector}, there exists an isomorphism $(\text{c-Ind}_{\sK_v}^{G(F)}\Lambda)_{\xi_{\mathfrak{m},v}}\simeq \hat\delta_{x'}.$ Composing this isomorphism with the Hecke intertwining operator
    $\hat{\delta}_{x'} \to \hat{\delta}_x$ of Remark~\ref{R: Intertwiner operator} induces a map
\[
\begin{alignedat}{2}
h_{x,x'} &\colon &\quad&
  \operatorname{Hom}\!\left(
    \hat{\delta}_x,\,
    H^{2n-2}_{\text{\'et}}\!\left(
      \mathrm{Sh}^{\mathrm{ext}}_{K^v}(G_1,X_1)_{\overline{\mathbb{Q}}_p},
      \Lambda(n-1)
    \right)_{\mathfrak m}
  \right)
  \\[3pt]
&\longrightarrow & &
  \operatorname{Hom}\!\left(
    \bigl(\mathrm{c\text{-}Ind}_{K_v}^{G(F)}\Lambda\bigr)_{\xi_{\mathfrak m,v}},\,
    H^{2n-2}_{\text{\'et}}\!\left(
      \mathrm{Sh}^{\mathrm{ext}}_{K^v}(G_1,X_1)_{\overline{\mathbb{Q}}_p},
      \Lambda(n-1)
    \right)_{\mathfrak m}
  \right)
  \\[3pt]
&\simeq & &
  H^{2n-2}_{\text{\'et}}\!\left(
    \mathrm{Sh}^{\mathrm{ext}}_{K^v K_v}(G_1,X_1)_{\overline{\mathbb{Q}}_p},
    \Lambda(n-1)
  \right)_{\mathfrak m}.
\end{alignedat}
\]
    Note that $h_{x,x'}$ is $\Gal_\mathsf{L}$-equivariant.

    By \cite[Proposition 4.4]{Yan25}, we can replace the sheaf $\overline{\mathfrak{I}}_\mathfrak{m}^0(-\chi)$ in Theorem~\ref{C: Main result of Yang} by $\overline{\mathfrak{I}}_\mathfrak{m}^1(-\chi).$ Then by 
    Theorem~\ref{C: Main result of Yang} and Assumption (3), the restriction of $h_x$ to the space where $\Frob_v$ has generalized eigenvalue $1$ is surjective, i.e., if $L=\coker h_{x,x'},$ then $L^{\Frob_w=1}=0$ by \cite[Proposition 4.4]{Yan25} Here $L^{\Frob_w=1}$ stands for the generalized eigenspace of $\Frob_w$ in $L$ with eigenvalue $1.$ By assumption, $L^{\Frob_w=q}=0,$ which shows that $\gamma_{x,x'}$ is surjective.
\end{proof}
\begin{remark}
\begin{enumerate}
    \item By convention, we call Theorem~\ref{C: Main result of Yang} the definite Ihara lemma and Proposition~\ref{C: indefinite Ihara lemma} the indefinite Ihara lemma.
    \item If $[\sF^+:\QQ]=2,$ let $\sigma\in \Gal(\sF^+/\QQ)$ be the nontrivial element and $\rho_\mathfrak{m}^\sigma:\Gal(\overline{\sF}/\sF)\rightarrow \GL_n(\Lambda)$ be the map sending $g \in \Gal(\overline{\sF}/\sF)$ to $\rho_\mathfrak{m}(\widetilde\sigma g\widetilde\sigma^{-1}),$ where $\tilde \sigma$ is an arbitrary lift of $\sigma$ in $\Gal(\overline{\sF}/\QQ).$ Then if $\rho_\mathfrak{m}\otimes \wedge^{n-1}\rho_\mathfrak{m}^\sigma$ is absolutely irreducible, Proposition~\ref{C: indefinite Ihara lemma} (6) is satisfied.
\end{enumerate}
\end{remark}

\subsection{Changing signatures}
When $[F:\QQ_p]\geq 4,$ we find that Proposition~\ref{C: indefinite Ihara lemma} (6) is not necessary. To do this, we need to change signatures of $\sG_1$ at infinite places of $\sF.$ From now on, we assume that $[F:\QQ_p]\geq 4.$ Recall that we have already fixed two places $\tau^\circ,\tau^\bullet\in \Sigma_v.$ As $[F:\QQ_p]\geq 4,$ choose another two places $\tau^\star,\tau^\#\in \Sigma_v.$

\begin{lemma}\label{C:Change of signatures}
    There are two unitary similitude groups $\sG_2,\sG_3$ induced from the PEL datum in Section~\ref{U}, such that the following conditions hold:
    \begin{enumerate}
        \item $\sG_2$ is isomorphic to $\sG_1$ over $\QQ.$
        \item $\sG_3$ is a pure inner twist of $\sG_2,$ i.e., there is an $\sG_2$-torsor $Z$ over $\QQ$ such that $\sG_3=\Aut_{\sG_2}(Z).$ Moreover, $Z$ is trivial over $\AAA_f.$ In particular, it induces isomorphisms $\sG_3(\AAA_f)\simeq \sG_1(\AAA_f)$ on $\AAA_f$-points.
        \item The signatures $(a_\tau)_{\tau\in \Sigma_\infty}$ of $\sG_2$ are given as follows:
        $a_{\tau^\circ}=1,a_{\tau^\bullet}=n-1,a_{\tau^\star}=n\quad and \quad a_{\tau}=0~for~\tau \neq \tau^\bullet,\tau^\circ,\tau^\star.$
        \item The signatures $(a_\tau')_{\tau\in \Sigma_\infty}$ of $\sG_3$ are given as follows:
        $a_{\tau^\star}'=a_{\tau^\circ}'=1,a_{\tau^\#}'=a_{\tau^\bullet}'=n-1 \quad and \quad a_{\tau}=0~for~\tau \neq \tau^\bullet,\tau^\circ,\tau^\star,\tau^\#.$
    \end{enumerate}
\end{lemma}
\begin{proof}
    We can construct the isomorphism of $\sG_1$ and $\sG_2$ by constructing an isomorphism of the PEL data. Indeed, take $s\in (\sF^+)^\times$ that is negative at $\tau^\star$ and positive at every other real embedding. Then modifying the Hermitian form associated to $\sG_1$ by $s$ gives the isomorphism. Then the lemma follows from \cite[Lemma 2.9]{HTX17}.
\end{proof}

For $a=1,2,3,$ let $(\sG_a,\sX_a)$ be the corresponding Shimura datum. Let $\mu_a$ be the Hodge cocharacter of $(\sG_a,\sX_a).$ Recall that $\sG_{a,\QQ_p}\simeq G_0\times H$ for $G_0=\Res_{F/\QQ_p}\GL_n$ and $H$ a connected reductive group over $\QQ_p.$ Then the projection of $\mu_a$ to $G_0,$ denoted by $\mu_{a,1},$ is given by
\begin{align*}
    \mu_{1,1}&=(1^1,0^{n-1})\times (1^{n-1},0^1)\times (0^{n})^{[F:\QQ_p]-2}\\
    \mu_{2,1}&=(1^1,0^{n-1})\times (1^{n-1},0^1)\times (1^n)\times (0^{n})^{[F:\QQ_p]-3}\\
    \mu_{3,1}&=(1^1,0^{n-1})\times (1^{n-1},0^1)\times (1^1,0^{n-1})\times (1^{n-1},0^1)\times (0^{n})^{[F:\QQ_p]-4}.
\end{align*}
Then the highest weight representation $V_{\mu_{a,1}}$ associated to $\mu_{a,1}$ is given by
\begin{align*}
    V_{\mu_{1,1}}&=\std\otimes \wedge^{n-1}(\std)=\det\otimes \End(\std)\\
    V_{\mu_{2,1}}&=\std\otimes \wedge^{n-1}(\std)\otimes \det=\det\otimes \det\otimes \End(\std)\\
    V_{\mu_{3,1}}&=\std\otimes \wedge^{n-1}(\std)\otimes \std\otimes \wedge^{n-1}(\std)=\det\otimes \det\otimes \End(\std)\otimes \End(\std).
\end{align*}

There is also a similar version of Proposition~\ref{C: perfect version Cartesian diagram} and denote the Igusa stack by $\Igs_{K^v}^a$ for $a=2,3.$ 

\begin{prop}\label{C: a=2,3}
    There is a natural isomorphism
    $$
    \Igs_{K^v}^{3}\times_{\Isoc_{G,\leq \mu_{3,1}^*}}\Isoc_{G,\leq \mu_{2,1}^{*}} \simeq \Igs_{K^v}^{2}.
    $$
\end{prop}
\begin{proof}
    This follows from \cite[Corollary 4.4.11]{vHS26} after noting that we are considering extended unitary Shimura varieties here so there is no need to assume the Hasse kernel is trival. Essentially, this is because there is no need to assume the Hasse kernel is trivial here for \cite[Proposition 7.3.9]{XZ17}.
\end{proof}

Let $x,x'\in \hat T(\Lambda)$ be two lifts of $\xi_{\mathfrak{m},v}$ such that $P_{x'}=\emptyset\subseteq P_x=\{(x_i,x_{i+1})\}$ for some integer $1\leq i\leq n.$ Let $\eta=\varepsilon_{j}-\varepsilon_{k}$ for $1\leq j,k\leq n$ and $\alpha_i=\varepsilon_{i}-\varepsilon_{i+1}$
Similarly, we can define $\cI^2,\cI^3\in \Ind\Coh(\Loc^{\widehat{\unip}}_{{}^LG_0,\QQ_p}).$ Since $\mathfrak{m}$ is cohomologcically generic, then
$$
    \operatorname{Hom}_{
      \operatorname{ProCoh}\!\left(
        \widehat{\mathcal{L}}_{[\xi_{\mathfrak{m},v}]}
      \right)
    }\!\left(
      \mathcal{O}_{X_{P_y}}(\eta),
      \overline{\mathfrak{I}}_{\mathfrak{m}}^{3}(-2\chi)
    \right)\quad and \quad \operatorname{Hom}_{
      \operatorname{ProCoh}\!\left(
        \widehat{\mathcal{L}}_{[\xi_{\mathfrak{m},v}]}
      \right)
    }\!\left(
      \mathcal{O}_{X_{P_{y}}}(\eta-\alpha_i),
      \overline{\mathfrak{I}}_{\mathfrak{m}}^{3}(-2\chi)
    \right)
$$ are concentrated in degree zero for $y=x,x'$ by considering the decomposition of cohomology groups $\mathrm{R}\Gamma(\Sh^{\ext}_{K^v\sI}(\sG_2,\sX_2)_{\overline{\QQ}_p},\Lambda(n-1))_\mathfrak{m}[2n-2]$ and  
$\mathrm{R}\Gamma(\Sh^{\ext}_{K^v\sI}(\sG_3,\sX_3)_{\overline{\QQ}_p},\Lambda(2n-2))_\mathfrak{m}[4n-4].$
Denote them by $H_{\eta,y}$ and $H_{\eta,y}'$ respectively for $y=x,x'.$
Let \(Y\) be the closed substack of
\(\widehat{L}_{\xi_{\mathfrak{m},v}}\) defined by $u_i=0$ and $v_j=0$ if $j\in Q_{\xi_{\mathfrak{m},v}}\backslash\{i\}.$
There are short exact sequences
\begin{gather*}
  0 \to \mathcal{O}_Y(\eta)
    \xrightarrow{v_i} \mathcal{O}_{X_{P_x}}(\eta-\alpha_i)
    \to \mathcal{O}_{X_{P_{x'}}}(\eta-\alpha_i) \to 0
   \\[1ex]
  0 \to \mathcal{O}_{X_{P_{x'}}}(\eta)
    \xrightarrow{u_i} \mathcal{O}_{X_{P_x}}(\eta)
    \to \mathcal{O}_Y(\eta) \to 0
\end{gather*}
This shows that the induced maps $$\Cone(H_{\eta,x}\xrightarrow{\alpha_{x,x'}} H_{\eta,x'})=\Cone(H_{\eta,x'}'\xrightarrow{\beta_{x',x}}H_{\eta,x}')[1].$$
By \cite[Lemma 4.11]{Yan25}, $\alpha_{x,x'}$ is surjective. 
Let $\cW_a:=H^{2n-2}_{\acute{e}t}(\Sh^{\ext}_{K^v}(\sG_a,\sX_a)_{\overline{\QQ}_p},\Lambda(n-1))_\mathfrak{m}$ for $a=1,2.$ Then by Proposition~\ref{C: a=2,3}, the natural map $\hat\delta_{x’}\hookrightarrow\hat\delta_{x}$ induces a natural surjection
$$
\Hom_{G(F)}(\hat\delta_{x},\cW_2)\twoheadrightarrow \Hom_{G(F)}(\hat\delta_{x'},\cW_2).
$$

Denote the isomorphism of $\sG_1$ and $\sG_2$ over $\QQ$ in Lemma~\ref{C:Change of signatures} by $\Psi$. Then there is a $\sG_1(\RR)\simeq \sG_2(\RR)$-equivariant isomorphism $\sX_1\to\sX_2$ by sending $x\in \sX_1$ to $c_\star x\in \sX_2,$ where $c_\star:\mathbb{S}\to Z(\sG_1)_\RR$ defind by $z/\overline{z}$ at $\tau^\star$ and $1$ at other places. This also gives a map on the level of complex Shimura varieties. Then by Betti-\'etale comparison, there is an isomorphism $\cW_1\simeq \cW_2,$ which gives a commutative diagram:
\[
\begin{tikzcd}[row sep=large, column sep=large]
  \Hom_{G(F)}(\hat\delta_{x},\cW_2) \arrow[r] \arrow[d, "\sim"]
    & \Hom_{G(F)}(\hat\delta_{x’},\cW_2) \arrow[d, "\sim"] \\
  \Hom_{G(F)}(\hat\delta_{x},\cW_1) \arrow[r]
    & \Hom_{G(F)}(\hat\delta_{x’},\cW_1).
\end{tikzcd}
\]
After considering the $(-\chi+\alpha_i)$-component for the action of $\hat T,$ we get the following:
\begin{prop}\label{C: indefinite Ihara lemma 2}
    Let $\mathfrak{m}\subseteq \TT^S$ be a maximal ideal such that $\mathrm{R}\Gamma\!\left(
    \operatorname{Sh}_{K^v \sK_v}^{\ext}
    (\sG_0,\sX_0)_{\overline{\mathbb{Q}}_p},
    \Lambda
  \right)_{\mathfrak{m}}\neq 0.$ Assume the following conditions hold:
    \begin{enumerate}
        \item $\ell$ is banal at $v.$
        \item $[F:\QQ_p]\geq 4.$
        \item $\xi_{\mathfrak{m},v}$ is regular semisimple. 
        \item $F$ is unramified over $\QQ_p$ and $F\neq \QQ_p.$
        \item $\mathfrak{m}$ is cohomologically generic.
    \end{enumerate}
    Let $x,x'\in \hat T(\Lambda)$ be two lifts of $\xi_{\mathfrak{m},v}$ such that $P_{x'}=\emptyset\subseteq P_x=\{(x_i,x_{i+1})\}$ for some integer $1\leq i\leq n.$ Then we have:
    The induced morphism 
    $$
        \gamma_{x,x'}: \operatorname{Hom}_{
      \operatorname{ProCoh}\!\left(
        \widehat{\mathcal{L}}_{[\xi_{\mathfrak{m},v}]}
      \right)
    }\!\left(
      \mathcal{O}_{X_{P_x}}(\varepsilon_{i+1}-\varepsilon_{i}),
      \overline{\mathfrak{I}}_{\mathfrak{m}}^{1}(-\chi)
    \right)\rightarrow \operatorname{Hom}_{
      \operatorname{ProCoh}\!\left(
        \widehat{\mathcal{L}}_{[\xi_{\mathfrak{m},v}]}
      \right)
    }\!\left(
      \mathcal{O}_{X_{P_{x'}}}(\varepsilon_{i+1}-\varepsilon_{i}),
      \overline{\mathfrak{I}}_{\mathfrak{m}}^{1}(-\chi)
    \right)
    $$
    is surjective.
\end{prop}

\section{Arithmetic level raising theorem}\label{A}
\subsection{Bloch's higher chow groups}In this subsection, we recall some facts needed for Bloch's higher chow groups.

\begin{defn}
    Let $X$ be an equidimensional quasi-projective scheme over a field and let $\Delta^n$ denote the standard $n$-simplex $\Spec k[x_0,\dots,x_n]/(\sum_{i=0}^n x_i-1).$ For integers $n,r,$ we define $z^r(X,n)$ to be the free abelian group generated by the integral closed subvarieties $Z$ of $X\times \Delta^n$ such that for any face $F\subseteq \Delta^n,$ we have $\mathrm{codim}_{X\times F}(Z\cap (X\times F))= r.$ Then the groups $z^r(X,n)$ fit into a complex $z^r(X,\bullet)$ with differential given by taking alternating sum of the induced face maps. Define the higher Chow group with coefficient $\Lambda$ to be $\CH^r(X,n,\Lambda):=H_n(z^r(X,\bullet)\otimes_{\ZZ}\Lambda).$
\end{defn}
\begin{prop}\label{B: Comparison}
    Let $X$ be smooth scheme pure of dimension $N$ over a field. Let $Z\subseteq X$ be
    an equidimensional quasi-projective subscheme of codimension $r$ over a field. Assume $\ell$ is invertible.
    Then there is an isomorphism
    $$
    \Psi:\CH^1(Z,1,\Lambda)\xrightarrow{\sim}H^{2r+1}_{Z}(X,\Lambda(r+1)).
    $$
\end{prop}
\begin{proof}
    One possible proof comes from \cite[Corollary 4.7, Proposition 4.9]{KZ24} that for $i\leq n,$
    $$
    \CH^i(Z,n,\Lambda)\xrightarrow{\sim}H^{\mathrm{BM}}_{2N-2r-2i+n}(Z,\Lambda(N-r-i)).
    $$ When $i=1,n=1,$ since $X$ is smooth, this is exactly $H^{2r+1}_{Z}(X,\Lambda(r+1)).$

    There is also a direct proof using \cite[Corollary 1.2]{Nart89}. Let $Z^{(0)}$ be the set of generic points of $Z$ and $Z^{(1)}$ be the set of codimensional one points of $Z$. Then by \cite[Corollary 1.2]{Nart89}, there is a short exact sequence
    $$
    0\rightarrow \CH^1(Z,1,\Lambda)\rightarrow \bigoplus_{\eta\in Z^{(0)}}k(\eta)^\times\otimes \Lambda \xrightarrow{\mathrm{div}\text{ mod }\ell} \bigoplus_{x\in Z^{(1)}}\Lambda
    $$
    Take $Y\subseteq Z$ to be a closed subscheme of $Z$ containing all the singular points of $Z$ but not containing any irreducible components of $Z.$ Then $Z\backslash Y$ is regular and $\mathrm{codim}_X Y\geq r+1.$ There is a short exact sequence
    $$
    H^{2r+1}_{Y}(X,\Lambda(r+1))\rightarrow  H^{2r+1}_{Z}(X,\Lambda(r+1))\rightarrow H^{2r+1}_{Z\backslash Y}(X\backslash Y,\Lambda(r+1))\xrightarrow{\partial} H^{2r+2}_{Y}(X,\Lambda(r+1)).
    $$
    Note that $H^{2r+1}_{Y}(X,\Lambda(r+1))=0$ by purity and $H^{2r+2}_{Y}(X,\Lambda(r+1))\simeq \bigoplus_{x\in Y\cap Z^{(1)}}\Lambda.$
    Also as $Z\backslash Y$ is regular, 
    $
    H^{2r+1}_{Z\backslash Y}(X\backslash Y,\Lambda(r+1))\simeq H^{1}(Z\backslash Y,\Lambda(1)).
    $
    Then after taking direct limit with respect to $Y$ and by Kummer sequence, we get a short exact sequence
    $$
     0\rightarrow H^{2r+1}_{Z}(X,\Lambda(r+1))\rightarrow \bigoplus_{\eta\in Z^{(0)}}H^1(k(\eta),\Lambda(1)) \xrightarrow{\partial} \bigoplus_{x\in Z^{(1)}}\Lambda.
    $$ Here we use that a line bundle becomes trivial after shrinking to a sufficiently small open subset containing all generic point and thus the direct limit of $\mathrm{Pic}(Z\backslash Y)$ with respect to $Y$ is zero.

    Finally, by Kummer theory for $k(\eta)$ for every generic point $\eta,$ we get the isomorphism
    $
    \CH^1(Z,1,\Lambda)\xrightarrow{\sim}H^{2r+1}_{Z}(X,\Lambda(r+1)).
    $
\end{proof}
\begin{prop}\label{B:cycle class map and pushforward}
    Let $X$ be a smooth scheme over a field where $\ell$ is invertible. Recall the motivic cohomology group $H_{\mathcal{M}}^i(X,\ZZ(j))$ defined in \cite[Definition 3.1]{SV98}. 
    \begin{enumerate}
        \item $\CH^j(X,2j-i,\Lambda)\cong H^i_\mathcal{M}(X,\Lambda(j)).$
        \item There is an $\ell$-adic cycle class map 
        $$
        \mathrm{cycl}: \CH^j(X,2j-i,\Lambda)\rightarrow H^i_{\acute{e}t}(X,\Lambda(j)),
        $$
        \item Let $Z$ be a closed subscheme of $X$ of codimension $r.$ Then pushforward of cycles induces a map
        $$
        \CH^i(Z,n,\Lambda)\rightarrow \CH^{i+r}(X,n,\Lambda).
        $$
    \end{enumerate}
\end{prop}
\begin{proof}
    For (1), see \cite[Corollary 2]{Voe02}. For (2), see \cite{Blo86a}. For (3), see \cite[Proposition 1.3]{Blo86b}.
\end{proof}
\subsection{Arithmetic level raising theorem}
Recall $k=\overline{\FF}_p$ and $F=\sF_v$ defined before. Recall $(\sG_1,\sX_1)$ defined in Section \ref{U: unitary Shimura data}. Let $K=K_pK^v_p\sK_v$ with $K_p$ a neat open compact subgroup, $K^v_p$ an Iwahori subgroup fixed before and $\sK_v=\GL_n(O_F).$ In this subsection we  will apply discussion above to $\overline{\Sh}_{K}^{\ext}(\sG_1,\sX_1)$ and $\overline{\Sh}_{K}^{\ext}
(\sG_a,\sX_a)_{b_1},$ which are viewed to be defined over $k_F.$ Let $\mathfrak{m}\subseteq \TT^S$ be a cohomological generic maximal ideal as defined in Definition \ref{G:cohomological generic}. Note that $H^{i}_{\acute{e}t}(\overline{\Sh}_{K}^{\ext}(\sG_1,\sX_1)_{k},\Lambda(n))_{\mathfrak{m}}\neq 0$ only if $i= 2n-2.$

Consider the Hochschild-Serre spectral sequence for the Galois action of $\mathrm{Gal}(k/k_F)$ on the cohomology group $H^{2n-2}_{\acute{e}t}(\overline{\Sh}_{K}^{\ext}(\sG_1,\sX_1)_{k},\Lambda(n))_{\mathfrak{m}},$ we obtain an isomorphism $$H^1(k_F,H^{2n-2}_{\acute{e}t}(\overline{\Sh}_{K}^{\ext}(\sG_1,\sX_1)_{k},\Lambda(n))_{\mathfrak{m}})\xrightarrow{\sim} H^{2n-1}_{\acute{e}t}(\overline{\Sh}_{K}^{\ext}(\sG_1,\sX_1),\Lambda(n))_{\mathfrak{m}}.$$ By Proposition \ref{B:cycle class map and pushforward}, there is a map 
$$
\mathrm{Cycl}:\CH^n(\overline{\Sh}_{K}^{\ext}(\sG_1,\sX_1),1,\Lambda)_{\mathfrak{m}}\rightarrow H^{2n-1}_{\acute{e}t}(\overline{\Sh}_{K}^{\ext}(\sG_1,\sX_1),\Lambda(n))_{\mathfrak{m}}.
$$ Composing with the proper pushforward induced by the closed immersion from $\overline{\Sh}_{K}^{\ext}(\sG_1,\sX_1)_{k}^{\mathrm{ss}}$ to $\overline{\Sh}_{K}^{\ext}(\sG_1,\sX_1)_{k},$ we get the level-raising map
$$
\LR:\CH^1(\overline{\Sh}_{K}^{\ext}
    (\sG_1,\sX_1)_{b_1},1,\Lambda)_\mathfrak{m}\rightarrow H^1(k_F,H^{2n-2}_{\acute{e}t}(\overline{\Sh}_{K}^{\ext}(\sG_1,\sX_1)_{k},\Lambda(n))_{\mathfrak{m}})
$$
Then we can state our main result:
\begin{thm}\label{A:Main theorem}
    Let $\mathfrak{m}\subseteq \TT^S$ be a maximal ideal such that $\mathrm{R}\Gamma\!\left(
    \operatorname{Sh}_{K^v \sK_v}^{\ext}
    (\sG_0,\sX_0)_{\overline{\mathbb{Q}}_p},
    \Lambda
  \right)_{\mathfrak{m}}\neq 0.$ Assume the following conditions hold:
    \begin{enumerate}
        \item $\ell$ is banal at $v.$
        \item $\xi_{\mathfrak{m},v}$ is regular semisimple and $Q_{\xi_{\mathfrak{m},v}}\neq \emptyset.$ 
        \item $\mathrm{S}$ and $T_{(p^{-[F:\QQ_p]},1)}$ act trivially on $\mathrm{R}\Gamma\!\left(
          \operatorname{Sh}_{K^v\sI}^{\ext}
          (\sG_a,\sX_a)_{\overline{\mathbb{Q}}_p},
          \Lambda(d_a/2)
        \right)_\mathfrak{m}[d_a]$ for $a=0,1.$
        \item $F$ is unramified over $\QQ_p$ and $F\neq \QQ_p.$
        \item $\mathfrak{m}$ is cohomologically generic.
        \item $[F:\QQ_p]\geq 4$ or for each irreducible Jordan-H\"older factor $S$ of $H^{2n-2}_{\acute{e}t}(\operatorname{Sh}_{K^v \sK_v}^{\ext}(\sG_1,\sX_1)_{\overline{\mathbb{Q}}_p},\Lambda(n-1))_\mathfrak{m},$ as a $\Lambda[\Gal_\mathsf{L}]$-module, assume that if $q$ is a generalized eigenvalue of $\Frob_w$ on $S,$ then $1$ is also a generalized eigenvalue.
    \end{enumerate}
    Then $\LR$ is surjective.
\end{thm}
\begin{remark}
    The condition that $Q_{\xi_{\mathfrak{m},v}}\neq \emptyset$ is added to make sure that the target of $\LR$ is nonzero.
\end{remark}
To prove Theorem~\ref{A:Main theorem}, we give another description of the level raising map $\LR.$

Recall the map $\Psi$ in Proposition \ref{B: Comparison}. For simplicity, let $X=\mathscr{S}_{K}^{\ext}(\sG_1,\sX_1),Z=\overline{\Sh}_{K}^{\ext}
    (\sG_1,\sX_1)_{b_1}$ and $U=X_{k_F}\backslash Z$ to be the non-basic locus.\footnote{Here we implicitly use that the Cartesian diagram in Proposition~\ref{C: perfect version Cartesian diagram} can be defined over $k_F.$} We use $X_k,Z_k$ and $U_k$ to denote the geometric fiber of $X_{k_F},Z$ and $U.$  Then after localizing at $\mathfrak{m},$ the map $\Psi$ becomes
$$
\Psi_\mathfrak{m}: \CH^1(Z,1,\Lambda)\rightarrow H^{2n-1}_Z(X_{k_F},\Lambda(n)).
$$
Then by excision sequence, we have a short exact sequence
$$
H^{2n-1}_{Z}(X_{k_F},\Lambda(n))_{\mathfrak{m}}\xrightarrow{f}H^{2n-1}_{\acute{e}t}(X_{k_F},\Lambda(n))_{\mathfrak{m}}\xrightarrow{g}H^{2n-1}_{\acute{e}t}(U,\Lambda(n))_{\mathfrak{m}}.
$$
Consider the Hochschild-Serre spectral sequence for the Galois action $\mathrm{Gal}(k/k_F)$ on these three groups. 
\[
\resizebox{\textwidth}{!}{$
\begin{tikzcd}[
    ampersand replacement=\&,
    column sep=large,
    row sep=large
]
0 \arrow[d]
\& 0 \arrow[d]
\& 0 \arrow[d]
\\
H^1\!\left(
    k_F,
    H_{Z_k}^{2n-2}(X_k,\Lambda(n))_{\mathfrak m}
\right)
    \arrow[r, "{f_0}"]
    \arrow[d, hook]
\&
H^1\!\left(
    k_F,
    H_{\mathrm{\acute{e}t}}^{2n-2}
        (X_k,\Lambda(n))_{\mathfrak m}
\right)
    \arrow[r, "{g_0}"]
    \arrow[d, hook,"h"]
\&
H^1\!\left(
    k_F,
    H_{\mathrm{\acute{e}t}}^{2n-2}
        (U_k,\Lambda(n))_{\mathfrak m}
\right)
    \arrow[d, hook]
\\
H_{Z}^{2n-1}(X_{k_F},\Lambda(n))_{\mathfrak m}
    \arrow[r, "f"]
    \arrow[d, two heads]
\&
H_{\mathrm{\acute{e}t}}^{2n-1}
    (X_{k_F},\Lambda(n))_{\mathfrak m}
    \arrow[r, "g"]
    \arrow[d, two heads]
\&
H_{\mathrm{\acute{e}t}}^{2n-1}
    (U,\Lambda(n))_{\mathfrak m}
    \arrow[d, two heads]
\\
    H^0(k_F,H_{Z_k}^{2n-1}(X_k,\Lambda(n))_{\mathfrak m})
    \arrow[r, "f_1"]
    \arrow[d]
\&
    H^0(k_F,H_{\mathrm{\acute{e}t}}^{2n-1}
        (X_k,\Lambda(n))_{\mathfrak m})
    \arrow[r, "g_1"]
    \arrow[d]
\&
    H^0(k_F,H_{\mathrm{\acute{e}t}}^{2n-1}
        (U_k,\Lambda(n))_{\mathfrak m})
    \arrow[d]
\\
0 \& 0 \& 0
\end{tikzcd}
$}
\]

As $\mathfrak{m}$ is cohomologically generic, $H^0(k_F,H_{\mathrm{\acute{e}t}}^{2n-1}
(X_k,\Lambda(n))_{\mathfrak m})=0.$ Then $h^{-1}\circ f\circ\Psi=\LR$ by \cite[Proposition 4.5]{KZ24}. So it suffices to show that $f$ is surjective which can be done if we can show $g_0=0.$ A key step is to describe $H_{\mathrm{\acute{e}t}}^{2n-2}
        (U_k,\Lambda(n))_{\mathfrak m}$ and $H_{\mathrm{\acute{e}t}}^{2n-2}
        (X_k,\Lambda(n))_{\mathfrak m}.$
To do this, we mimic the argument in \cite[Section 4.3]{YZ25} using $S$-correspondence.

\section{$S$-correspondence}\label{S}
\subsection{Cohomological correspondence}
In this subsection we recall general theory of cohomological correspondence following \cite[Appendix A]{XZ17} and \cite[Example 4.22]{YZ25}. Take $\mathbf{C}$ to be a suitable sheaf category so that all the discussion below makes sense.

\begin{defn}
    Let $(X_1,\cF_1),(X_2,\cF_2)$ be two pairs, where $X_1,X_2$ are stacks and $\cF_1,\cF_2\in \mathbf{C}.$ A cohomological correspondence $(C,u):(X_1,\cF_1)\rightarrow (X_2,\cF_2)$ is a stack $C$ with morphisms $(c_l,c_r):$
    $$
    X_1\xleftarrow{c_l} C\xrightarrow{c_r} X_2
    $$ and a morphism $u:c_l^*\cF_1,\rightarrow c_r^!\cF_2$ in $\mathbf{C}.$ We call $C$ is the support of $(C,u).$
\end{defn}

If $(C,u):(X_1,\cF_1)\rightarrow (X_2,\cF_2)$ and $(D,v):(X_2,\cF_2)\rightarrow (X_3,\cF_3)$ are two cohomological correspondences. We define their composition to be $(C\times_{X_2}D,v\circ u):(X_1,\cF_1)\rightarrow (X_3,\cF_3),$ where $v\circ u$
is the following composition
$$
p^*c_l^*\cF_1\xrightarrow{p^*u}p^*c_r^!\cF_1\xrightarrow{\mathrm{BC}^{*!}}q^!d_l^*\cF_2\xrightarrow{q^!v}q^!d^!_r\cF_3.
$$ Here $(p,q):C\times_{X_2}D\rightarrow C,D$ are natural projections and $\mathrm{BC}^{*!}$ is the base change as in \cite[Appendix A.1.5]{XZ17}.

\begin{Constr}\label{C: functoriality of cohomological correspondence}
Now recall some functoriality needed here.
    \begin{enumerate}
    \item 
    Let
    \[
    \begin{tikzcd}[column sep=large, row sep=large]
    X_1 \arrow[d, "f"] &
    C \arrow[l, "c_l"'] \arrow[r, "c_r"] \arrow[d, "h"] &
    X_2 \arrow[d, "g"] \\
    Y_1 &
    D \arrow[l, "d_l"'] \arrow[r, "d_r"] &
    Y_2
    \end{tikzcd}
    \]
    be a commutative diagram. Let $(D,u):(Y_1,\cF_1)\rightarrow (Y_2,\cF_2)$ be a correspondence.
    
    If the left square is Cartesian, we define the $!$-pullback
    $
    h^!(u)\colon (X_1,f^!\mathcal F_1)
        \longrightarrow (X_2,g^!\mathcal F_2)
    $
    by the composite
    \[
    h^!(u)\colon
    c_l^* f^!\mathcal F_1
    \longrightarrow h^! d_l^*\mathcal F_1
    \xrightarrow{\,h^!(u)\,} h^! d_r^!\mathcal F_2
    \simeq c_r^! g^!\mathcal F_2,
    \]
    where the first morphism is the exchange morphism obtained by adjunction.

    If the right diagram is Cartesian, then we define the $*$-pullback $(C,h^*(u)):(X_1,f^*\cF_1)\rightarrow (X_2,g^*\cF_2)$ by the composition
    $$
    h^*(u):(c_l)^*f^*\cF_1\simeq h^*(d_l)^*\cF_1\xrightarrow{h^*(u)}h^*(d_r)^!\cF_2\rightarrow (c_r)^!g^*\cF_2,
    $$
    where the third morphism is defined by adjunction.
    \item 
    Suppose $f=\mathrm{id},g=\mathrm{id}$ and $h$ is proper. Let $(C,v):(X_1,\cF_1)\rightarrow (X_2,\cF_2)$ be a correspondence. Define $*$-pushforward
    $$
    (D,h_*(v)): (d_l)^*\cF_1\rightarrow h_*h^*(d_l)^*\cF_1=h_*(c_l)^*\cF_1\xrightarrow{h_*(v)} h_*(c_r)^!\cF_2=h_*h^!(d_r)^!\cF_2\rightarrow (d_r)^!\cF_2,
    $$
    where the first last morphisms are defined by adjunction using $h$ is proper.
    \item 
    Assume $X_1,X_2$ are separated pfp perfect schemes. Let $(C,u):(X_1,\cF_1)\rightarrow (X_2,\cF_2)$ be a cohomological correspondence supported on $C.$ Then we define the Verdier dual $(C,\mathbb{D}(u))$ by the composition
    \[
    \mathbb{D}(u)\colon
    (c_r)^{*}(\mathbb{D}_{X_2})(\mathcal{F}_2)
    \simeq
    (\mathbb{D}_{C})\bigl((c_r)^{!}\mathcal{F}_2\bigr)
    \xrightarrow{\mathbb{D}_C(u)}
    (\mathbb{D}_{C})\bigl((c_l)^{*}\mathcal{F}_1\bigr)
    \simeq
    (c_l)^{!}(\mathbb{D}_{X_1})(\mathcal{F}_1).
    \]
    \item 
    Assume that there is a commutative diagram
    \[
    \begin{tikzcd}[column sep=large, row sep=large]
    C \arrow[r, "c_r"] \arrow[d, "c_l"]
      & X_2 \arrow[d, "g"] \\
    X_1 \arrow[r, "f"]
      & Z
    \end{tikzcd}
    \,.
    \]
    Let \(u\colon (X_1,\mathcal{F}_1) \to (X_2,\mathcal{F}_2)\)
    be a cohomological correspondence.

If \(c_l\) is proper, we define the \(!\)-pushforward morphism by
\[
f_!\mathcal{F}_1
\longrightarrow f_!(c_l)_*(c_l)^*\mathcal{F}_1
\xrightarrow{f_!(c_l)_*(u)} f_!(c_l)_*(c_r)^!\mathcal{F}_2
\simeq g_!(c_r)_!(c_r)^!\mathcal{F}_2
\longrightarrow g_!\mathcal{F}_2,
\]
where the first and last morphisms are given by adjunction.

If \(c_r\) is proper, we define the \(*\)-pushforward morphism by
\[
f_*\mathcal{F}_1
\longrightarrow f_*(c_l)_*(c_l)^*\mathcal{F}_1
\xrightarrow{f_*(c_l)_*(u)} f_*(c_l)_*(c_r)^!\mathcal{F}_2
\simeq g_*(c_r)_*(c_r)^!\mathcal{F}_2
\longrightarrow g_*\mathcal{F}_2,
\]
where the first and last morphisms are given by adjunction.

In particular, if \(X_1\) and \(X_2\) are separated pfp schemes,
then we can define
\[
\begin{aligned}
\mathrm{R}\Gamma_c(u) &\colon \mathrm{R}\Gamma_c(X_1,\mathcal{F}_1)
              \longrightarrow \mathrm{R}\Gamma_c(X_2,\mathcal{F}_2),\\
\mathrm{R}\Gamma(u)   &\colon \mathrm{R}\Gamma(X_1,\mathcal{F}_1)
              \longrightarrow \mathrm{R}\Gamma(X_2,\mathcal{F}_2),
\end{aligned}
\]
provided that \(c_l\) and \(c_r\) are proper.
    \end{enumerate}
\end{Constr}

\begin{prop}\label{C: Property of cohomological correspondence}
    The following properties can checked easily:
    \begin{enumerate}
        \item Assume that there is a commutative diagram as in Construction~\ref{C: functoriality of cohomological correspondence}(4) with $X_1,X_2$ seperated pfp perfect schemes.
        Let \(u\colon (X_1,\mathcal{F}_1) \to (X_2,\mathcal{F}_2)\)
        be a cohomological correspondence. Then $*$-pushforward of $\mathbb{D}(u)$ is the same as the Verdier dual of the $!$-pushforward of $u$  and $*$-pullback of $\mathbb{D}(u)$ is the same as the Verdier dual of the $!$-pullback of $u.$
        \item Suppose that there is a cube with each face a Cartesian diagram:
        \[
        \begin{tikzcd}[row sep=1.5em, column sep=2em]
          & Y_2 \arrow[rr,"g'"] \arrow[dd, dashed,"h_2"]
          & & Z' \arrow[dd,"h'"] \\
          D \arrow[rr,"d_l"] \arrow[dd,"h"] \arrow[ur,"d_r"]
          & & Y_1 \arrow[dd,"h_1"] \arrow[ur,"f'"] & \\
          & X_2 \arrow[rr, dashed,"g"]
          & & Z \\
          C \arrow[rr,"c_l"] \arrow[ur, dashed,"c_r"]
          & & X_1 \arrow[ur,"f"] &
        \end{tikzcd}
        \] with $c_l,c_r$ proper. Let \(u\colon (X_1,\mathcal{F}_1) \to (X_2,\mathcal{F}_2)\)
        be a cohomological correspondence. Suppose the base change maps $(h')^*f_*\cF_1\rightarrow f_*'h_1^*\cF_1$ and $(h')^*g_*\cF_2\rightarrow g_*'h_2^*\cF_2$ are isomorphisms,
        then the composition of $*$-pushforward with $*$-pullback along $h$ of $u$ is the same as the composition of $(h')^*$ with $*$-pushforward of $u.$
    \end{enumerate}
\end{prop}

\begin{prop}\label{C:extension of correspondence}
Let \(S=\operatorname{Spd}\mathcal O_C\) and
\(\eta=\operatorname{Spd}C\). For a small \(v\)-stack \(T\) over \(S\),
write \(T_\eta=T\times_S\eta\) and let \(j_T:T_\eta\hookrightarrow T\)
denote the natural open immersion.
Consider a correspondence of small \(v\)-stacks over \(S\)
\[
X_1 \xleftarrow{\,c_l\,} W \xrightarrow{\,c_r\,} X_2.
\]
Assume that \(c_{r,!}\) is defined and satisfies base change along
\(j_{X_2}\). Then, for every \(\mathcal F\in D_{\acute{e}t}(X_1,\Lambda)\) and
\(\mathcal B\in D_{\acute{e}t}(X_{2,\eta},\Lambda)\), restriction to the generic
fiber induces a canonical equivalence
\[
\operatorname{RHom}_{D_{\acute{e}t}(W,\Lambda)}
\bigl(c_l^*\mathcal F,\,c_r^!j_{X_2,*}\mathcal B\bigr)
\simeq
\operatorname{RHom}_{D_{\acute{e}t}(W_{\eta},\Lambda)}
\bigl(c_{l,\eta}^*j_{X_1}^*\mathcal F,\,c_{r,\eta}^!\mathcal B\bigr).
\]
\end{prop}

\begin{proof}
Base change for \(c_{r,!}\) gives a canonical equivalence
\[
j_{X_2}^*c_{r,!}\simeq c_{r,\eta,!}j_W^*.
\]
Passing to right adjoints yields
\[
c_r^!j_{X_2,*}\simeq j_{W,*}c_{r,\eta}^!.
\]
Hence, by the adjunction \(j_W^*\dashv j_{W,*}\), we obtain
\[
\begin{aligned}
\operatorname{RHom}_{D_{\acute{e}t}(W,\Lambda)}
\bigl(c_l^*\mathcal F,\,c_r^!j_{X_2,*}\mathcal B\bigr)
&\simeq
\operatorname{RHom}_{D_{\acute{e}t}(W_{\eta},\Lambda)}
\bigl(j_W^*c_l^*\mathcal F,\,c_{r,\eta}^!\mathcal B\bigr)\\
&\simeq
\operatorname{RHom}_{D_{\acute{e}t}(W_{\eta},\Lambda)}
\bigl(c_{l,\eta}^*j_{X_1}^*\mathcal F,\,c_{r,\eta}^!\mathcal B\bigr),
\end{aligned}
\]
where the last equivalence follows from
\(c_l\circ j_W=j_{X_1}\circ c_{l,\eta}\).
\end{proof}

\subsection{$S=T$ for Shimura varieties of Iwahori level structure}
To develop $S$-correspondence, we need to recall the theory of $p$-adic shtukas following \cite[Section 4.3]{YZ25}. Recall $k=\overline{\FF}_p.$ Let $\mathrm{Perfd}_k^{\mathrm{Aff}}$ be the category of affinoid perfectoid spaces over $k.$ For $S=\Spa(R,R^+)\in \mathrm{Perfd}_k^{\mathrm{Aff}},$ denote its possible untilt by $S^\#=\Spa(R^\#,R^{\#+}).$ Let $\mathcal{Y}_{S,[0,\infty)}:=\Spa(W(R^+))\backslash\{[\varpi]=0\}$ where $\varpi\in R^+$ is a pseudo-uniformizer and $[\varpi]\in W(R^+)$ is the Teichm\"uller lift of $\varpi.$ Let $\mathcal{Y}_{S,(0,\infty)}:=\Spa(W(R^+))\backslash\{p[\varpi]=0\}$ be the relative Fargues-Fontaine curve over $S.$ Then $S^\#$ defines a closed Cartier divisor in $\mathcal{Y}_{[0,\infty)},$ which is contained in $\mathcal{Y}_{S,(0,\infty)}$ if and only if $S^\#$ has characteristic $0.$  Let $B^+(S)$ denote the completion of $\mathcal{O}_{\mathcal{Y}_{S,[0,\infty)}}$ at the ideal $\mathcal{I}_{S^\#}$ defined by $S^\#$ and $B(S^\#)=B^+(S^\#)[1/\mathcal{I}_{S^\#}].$ For any stack $X$ defined integrally, we use $j_X$ to define the open immersion of the generic fiber.

Next we recall some $v$-stacks needed and refer to \cite[Section 4.3]{YZ25} for concise definition. Recall that that $G_0=\Res_{F/Q_p}\GL_n$ and $\cI\subseteq G_0$ be the Iwahori subgroup whose $\QQ_p$ points are $\sI$ defined before. 
Let $S=\Spa(R,R^+)\in \mathrm{Perfd}_k^{\mathrm{Aff}}$ with an untilt $S^\#\hookrightarrow \mathcal{Y}_{S,[0,\infty)}.$ Let $\phi_S$ be the Frobenius morphism on $S.$
Define the $p$-adic local Hecke stack $\mathcal{H}k=\mathcal{H}k_{\mathcal I}$ to be the $v$-stack classifying two $\cI$-torsors over $B^+(S^\#)$ with an isomorphism over $B(S^\#).$ 
An $\cI$-shtuka over $(R,R^+)$ with one leg at $S^\#$ is a pair $(\cE,\phi_\cE)$ such that $\cE$ is an $\cI$-torsor over $\mathcal{Y}_{S,[0,\infty)}$ with a $\phi_S$-semilinear isomorphism $\phi_\cE$ of $\cI$-torsors meromorphic along $S^\#.$ Let $\mathcal{S}ht=\mathcal{S}ht_\cI$ denote the $v$-stack over $\Spd\Breve{\ZZ}_p$ classifies $\cI$-shtukas with one leg. A quasi-isogeny between two $\cI$-shtukas $(\cE_1,\phi_{\cE_1})$ and $(\cE_2,\phi_{\cE_2})$ over $S$ with one leg at $S^\#$ is an isomorphism over $\mathcal{Y}_{S,(0,\infty)}$ compatible with $\phi_{\cE_1}$ and $\phi_{\cE_2}.$ 
\begin{defn}
    Let $n\geq 0.$ Define the $v$-stack $\mathrm{Hk}_n(\cS ht)$ by sending $S\in \mathrm{Perfd}_k^{\Aff}$ to the groupoid of data
    $$
    (S^\#,(\cE_i,\phi_{\cE_i})_{i=0,\dots,n},(\gamma_j)_{j=1,\dots,n})
    $$
    where
    \begin{enumerate}
        \item $S^\#$ is an untilt of $S.$
        \item For $i=0,\dots,n,$ $(\cE_i,\phi_{\cE_i})$ is an $\cI$-Shtuka with one leg at $S^\#.$
        \item For $j=1,\dots,n,$ $\gamma_j:(\cE_j,\phi_{\cE_j})\dashrightarrow (\cE_{j-1},\phi_{\cE_{j-1}})$ is a quasi-isogeny.
    \end{enumerate}
    Note that when $n=0,$ $\mathrm{Hk}_0(\cS ht)=\cS ht.$
\end{defn}
Let $\mu\in \XX_\bullet(T)$ be a dominant coweight. We can define $\cI$-shtukas bounded by $\mu$ and denote by $\mathcal{S}ht_\mu$ the closed substack of $\mathcal{S}ht$ classfying such shtukas. Similarly, we can define $\mathrm{Hk}_\bullet(\mathcal{S}ht_\mu)$ and denote by $|\mathrm{Hk}_\bullet(\mathcal{S}ht_\mu)|$ its geometric realization. 

Let $X$ be an algebraic stack over $\Breve{\ZZ}_p,$ there are two ways to associate a $v$-stack to $X:$
\begin{enumerate}
    \item Let $X^\diamond$ be the $v$-sheafification of the prestack sending $\Spa(R,R^+)\in \mathrm{Perfd}_k^{\mathrm{Aff}}$ to an untilt $(R^\#,R^{\#+})$ and a morphism $\Spec R^{\#+}\rightarrow X.$
    \item Let $X^{\Diamond}$ be the $v$-sheafification of the prestack sending $\Spa(R,R^+)\in \mathrm{Perfd}_k^{\mathrm{Aff}}$ to an untilt $(R^\#,R^{\#+})$ and a morphism $\Spec R^{\#}\rightarrow X.$
\end{enumerate}
There is a natural morphism $j_X:X^\diamond\rightarrow X^\Diamond,$ which is an open immersion when $X$ is a separated scheme of finite type over $\Breve{\ZZ}_p.$ 

Let $Y$ be a $v$-stack, there is also a way to associate a perfect stack to $Y.$ For $R$ a ring over $\Breve{\ZZ}_p,$ define $Y^{\mathrm{red}}(R):=Y(\Spd R).$ This provides a right adjoint functor to $\diamond$ functor.

Recall the Shimura datum $(\sG_1,\sX_1)$ defined in Section \ref{U: unitary Shimura data}. Take $K=K^p\sI K^v_p$ as before and consider the integral model of extended Shimura variety $\mathscr{S}^{\ext}_{K}(\sG_1,\sX_1)$ defined before. Let $C$ be the completion of $\overline{\QQ}_p$ and $O_C$ its ring of integers. Consider $\mathscr{S}^{\ext}_{K}(\sG_1,\sX_1)_{O_C}$ and by \cite{DvHKZ24} with modification similar to \cite[Proposition 4.3]{Yan25},  there is a Cartesian diagram:
\[
\begin{tikzcd}[row sep=large, column sep=large]
\mathscr{S}_{K}^{\ext}(\sG_1,\sX_1)^{\diamond}_{O_C}
    \arrow[r, "\operatorname{loc}_v"]
    \arrow[d, "\mathrm{BL}^{\mathrm{glob}}"']
&
\mathit{Sht}_{O_C,\mu_{1,1}}
    \arrow[d, "\mathrm{BL}"]
\\
\mathrm{Igs}
    \arrow[r, "\operatorname{loc}_v^0"]
&
\mathrm{Bun}_{G_0,\leq \mu_{1,1}^*}
\end{tikzcd}
\]
of $v$-stacks over $k.$ Here $G_0=\Res_{F/\QQ_p}\GL_n$ and $\mu_{1,1}$ is the projection of the Hodge cocharacter $\mu_1$ to $G_0$ factor. The $v$-stack $\mathrm{Bun}_{G_0,\leq{\mu^*_{1,1}}}$ is the moduli stack of $G_0$-bundles over the Fargues-Fontaine curve bounded by $\mu^*_{1,1}.$ Using the functor $\mathrm{red}$ above, we reduce to Proposition \ref{C: perfect version Cartesian diagram}. 

Moreover the functor $\mathrm{BL}$ factors through $|\mathrm{Hk}_\bullet(\mathcal{S}ht_{\mu_{1,1}})|$ and define $\mathrm{Hk}_\bullet(\mathscr{S}_{K}^{\ext}(\sG_1,\sX_1)^{\diamond}_{O_C})$ to be the \v{C}ech nerve of 
$$
\mathscr{S}_{K}^{\ext}(\sG_1,\sX_1)^{\diamond}_{O_C}\rightarrow \Igs\times_{\mathrm{Bun}_{G_0,\leq \mu_{1,1}^*}}|\mathrm{Hk}_\bullet(\mathcal{S}ht_{\mu_{1,1}})|.
$$

Recall the category $D^{\ULA}_{\acute{e}t}(\mathcal{H}k_k,\Lambda)$ in \cite[Remark 4.33]{YZ25}. Let $\mathcal{F}\in D^{\ULA}_{\acute{e}t}(\mathcal{H}k_k,\Lambda)$ with $F:\mathcal{F}\rightarrow \phi_*\mathcal{F}.$ Define morphism $\delta: \cS ht_{O_C,\mu_{1,1}}\rightarrow \cH k_{O_C}$ by sending a $p$-adic Shtuka $(\cE,\phi_{\cE})$ with one leg to the modification $(\phi_\cE)^{-1}:\cE|_{\Spec B^+(S^\#)}\dashrightarrow \phi^*\cE|_{\Spec B^+(S^\#)}.$
Also recall the Satake sheaf $\cS_{\mu_{1,1}}\in D_{\acute{e}t}^{\ULA}(\cH k_C,\Lambda)$ associated to the highest weight representation $V_{\mu_{1,1}}$ under the geometric Satake equivalence in \cite[Chapter VI]{FS21}. By \cite[Proposition 6.12]{AGLR22}, the pullback
$$
j_{{\cH k}_{O_C}}^*: D_{\acute{e}t}^{\ULA}(\cH k_{O_C},\Lambda) \rightarrow D_{\acute{e}t}^{\ULA}(\cH k_C,\Lambda).
$$ is an equivalence of categories with inverse given by $j_{{\cH k}_{O_c},*}.$ Let $\cZ_{\mu_{1,1}}:=j_{{\cH k}_{O_c},*}\cS_{\mu_{1,1}}.$
Let $Y\subseteq L^+\cI\backslash LG_0/L^+\cI$ be a Frobenius stable quasi-compact closed substack such that the objects $\cF,\cF^\vee$ are supported on $Y.$ Then there is closed substack of $\Hk_1(\cS ht_{O_C,\mu_{1,1}})$ denoted by $\Hk_1^Y(\cS ht_{O_C,\mu_{1,1}})$ defined as in the paragraph before \cite[Definition 4.38]{YZ25}. For any 
\[
\begin{tikzcd}[row sep=large, column sep=large]
\phi^{*}\mathcal E_2
  \arrow[r, dashed, "\phi_{\mathcal E_2}"]
  \arrow[d, dashed, "\phi^{*}(\gamma)"']
&
\mathcal E_2
  \arrow[d, dashed, "\gamma"]
\\
\phi^{*}\mathcal E_1
  \arrow[r, dashed, "\phi_{\mathcal E_1}"']
&
\mathcal E_1
\end{tikzcd}
\;\in\;
\mathrm{Hk}_1^{Y}
\bigl(\cS ht_{O_C,\mu}\bigr),
\]
define $c_l,c_r:\mathrm{Hk}_1^{Y}
\bigl(\cS ht_{O_C,\mu}\bigr)\rightarrow \cS ht_{O_C,\mu}$ by sending it to $(\cE_1,\phi_{\cE_1})$ and $(\cE_2,\phi_{\cE_2})$ respectively. 

There is an $S$-correspondence 
$$
S_\mathcal{F}^{\corr}:=(\cS ht_{O_C,\mu_{1,1}},\delta^*\cZ_{\mu_{1,1}})\rightarrow (\cS ht_{O_C,\mu_{1,1}},\delta^*\cZ_{\mu_{1,1}})
$$ supported on 
$$\cS ht_{O_C,\mu}\xleftarrow{c_l}\mathrm{Hk}_1^{Y}
\bigl(\cS ht_{O_C,\mu}\bigr)\xrightarrow{c_r}\cS ht_{O_C,\mu}.$$
Consider the structure morphism $\pi^\diamond: \mathscr{S}_{K}^{\ext}(\sG_1,\sX_1)^{\diamond}_{O_C}\rightarrow \Spd O_C,$ then $S_\mathcal{F}^{\corr}$ induces an $S$-operator $\pi^\diamond_*\loc_v^*S_\mathcal{F}^{\corr}$ on $\pi^\diamond_*\loc_v^*\delta^*\cZ_{\mu_{1,1}}=\pi^\diamond_*j_*\Lambda(n-1)[2n-2]$ by \cite[Lemma 4.46]{YZ25}.

Similarly in the perfect case, choose $\cF\in \Shv_{\mathrm{f.g.}}(L^+\cI\backslash LG_0/L^+\cI,\Lambda)$ with $F:\cF\rightarrow \phi_*\cF.$
There is an $S$-correspondence
$$
S_\mathcal{F}^{\corr,!}:=(\Sht^{\loc}_{\sI,\mu_{1,1}},\delta^*Z_{\mu_{1,1}})\rightarrow (\Sht^{\loc}_{\sI,\mu_{1,1}},\delta^*Z_{\mu_{1,1}})
$$ over the special fiber, which induces an $S$-operator $\Nt_*(S_\mathcal{F}^{\corr,!})$ on $\Nt_*\delta^*Z_{\mu_{1,1}}$ in $\Shv^{\unip}_{\mathrm{f.g.}}(\Isoc_{G_0},\Lambda)$ by Construction \ref{C: functoriality of cohomological correspondence}(4).

The endomorphism $F:\cF\rightarrow \phi_*\cF$ induces an $S$-operator $S_\cF$ on $\Nt_*\delta^!(Z_{\mu_{1,1}})$ and an $S$-operator $S_\cF^0$ on $(i_1)_*\text{c-Ind}_\sI^{G(F)}\Lambda.$ Denote its induced map via $\LL^{\unip}$ to be $S_{\cF}^{\spec}$ and $S_{\cF}^{0,\spec}.$ Then $S_{\cF}^{\spec}={\mathrm{id}}\otimes S_{\cF}^{0,\spec}.$ 

\begin{prop}\label{S: Relation of S operators} There are some relations between these operators.
\begin{enumerate}
    \item $\Nt_*(S_\cF^{\corr,!})$ agrees with $S_\cF.$
    \item The pullback of $(S_\mathcal{F}^{\corr,!})^\Diamond$ to $\cS ht_{k,\mu}$ agrees with the restriction of $S^{\corr}_{\cF}$ to the special fiber. Here we use $\cF$ to stands for the sheaf in $\Shv_{\mathrm{f.g.}}(\sI\backslash LG/\sI,\Lambda)$ and its induced sheaf in $D^{\ULA}_{\acute{e}t}(\mathcal{H}k_k,\Lambda).$
    \item Let $d(\cF)$ be the parity of the connected components supporting $\cF.$ Let $\varepsilon_\cF=(-1)^{d(\cF)}$ and $f_\cF$ be the function defined as \cite[Section 4.3.4]{YZ25} via the Weil structure on $\cF.$ Then $S_\cF^0$ agrees the action of $\varepsilon_\cF\cdot f_\cF.$
    \item Let $\cS_{\mu_{1,1}}\in D_{\acute{e}t}^{\ULA}(\cH k_C,\Lambda)$ be the geometric Satake sheaf associated to $V_{\mu_{1,1}}.$ Then 
    $$S_{\cF,C}^{\corr}:(\cS ht_{C,\mu_{1,1}},\delta^*\cS_{\mu_{1,1}})\rightarrow (\cS ht_{C,\mu_{1,1}},\delta^*\cS_{\mu_{1,1}})$$ agrees with the $*$-pullback of the cohomologyical correspondence 
    $$
    S_{\cF}^{corr,0}\boxtimes \mathrm{id}:((\Sht^\loc_{\sI,1})^\Diamond\times \cH k_{C,\mu_{1,1}},\Lambda\boxtimes \cS_{\mu_{1,1}})\rightarrow ((\Sht^\loc_{\sI,1})^\Diamond\times \cH k_{C,\mu_{1,1}},\Lambda\boxtimes \cS_{\mu_{1,1}})
    $$ along the diagram
\[
\begin{tikzcd}[column sep=large, row sep=large]
\cS ht_{C,\mu}
    \arrow[d]
    \arrow[dr, phantom, "\square" description]
&
\mathrm{Hk}_1(\mathit{Sht}_{C,\mu})
    \arrow[l]
    \arrow[r]
    \arrow[d]
    \arrow[dr, phantom, "\square" description]
&
\cS ht_{C,\mu}
    \arrow[d]
\\
(\cS ht^{\mathrm{loc}}_{\sI,1})^\Diamond
    \times \mathcal{H}k_{C,\mu}
&
\mathrm{Hk}_1(\mathrm{Sht}^{\mathrm{loc}}_{\sI,1})^\Diamond
    \times \mathcal{H}k_{C,\mu}
    \arrow[l]
    \arrow[r]
&
(\mathrm{Sht}^{\mathrm{loc}}_{\sI,1})^\Diamond
    \times \mathcal{H}k_{C,\mu}
\end{tikzcd}
\]
with $S_{\cF}^{corr,0}$ defined similarly as above by taking the cocharacter to be trivial.
\end{enumerate}
\end{prop}
\begin{proof}
    See \cite[Lemma 4.39, Lemma 4.41, Proposition 4.43, Lemma 4.45]{YZ25}.
\end{proof}

To give an idea on how to use Proposition \ref{S: Relation of S operators}, we recall the proof of \cite[Theorem 4.19]{YZ25}. 

By Proposition \ref{S: Relation of S operators}(1)(3), $\Nt_*(S_\cF^{\corr,!})$ can be identified with $S_\cF^{\spec}=\mathrm{id}\otimes S_{\cF}^{0,\spec}$ and $S_{\cF}^{0,\spec}$ can be identified with the action of $\varepsilon_\cF\cdot f_\cF$ on $\CohSpr.$ 

On the other hand, the action of $S_\cF$ on ${\mathrm{R}}\Gamma_c(\Sh_{K}^{\ext}(\sG_1,\sX_1)_C,\Lambda(n-1)))[2n-2]$ can be induced by $\mathbb{D}(S_\cF^{\mathrm{glob,corr},!})$ dual to $S_\cF^{\mathrm{glob,corr},!},$ which is induced by the pullback of $S_\cF^{\mathrm{corr},!}$ via $\loc_v$ by \cite[Lemma 4.23]{YZ25}. Then by natural analytification isomorphism on special fiber and Proposition \ref{S: Relation of S operators}(2), it suffices to compute the action of $S_{\cF}^{\mathrm{glob},\corr}$ on $(\pi^\diamond)_*j_*\Lambda(d/2)[d]$ with $\pi:\cS^\diamond_{O_C}\rightarrow \Spd O_C$ the structure map. This follows from calculation on generic fiber by \cite[Proposition 4.47]{YZ25} which provides a way to compare generic fiber and special fiber preserving the action of $S$-operators. The computation on generic fiber follows from Proposition \ref{S: Relation of S operators}(4).

\subsection{Descent to hyperspecial level}
In this subsection, we will use $S$-operators above to describe cohomology groups of $\overline{\operatorname{Sh}}_{K^v \sK_v}^{\ext}
(\sG_1,\sX_1)_{k}$ and its nonbasic locus. Let $\sK_v=\GL(O_F)$ be the hyperspecial subgroup of $\GL_n(F).$ Let 
$X={\mathscr{S}}_{K^v \sK_v}^{\ext}
(\sG_1,\sX_1),U=\overline{\operatorname{Sh}}_{K^v \sK_v}^{\ext}
(\sG_1,\sX_1)_{k_F}\backslash \overline{\Sh}_{K}^{\ext}
    (\sG_1,\sX_1)_{k_F,b_1},\cX=\mathscr{S}_{K^v\sK_v}^{\ext}(\sG_1,\sX_1)^\diamond_{O_C},\cU=\overline{\Sh}_{K^v\sK_v}^{\ext}(\sG_1,\sX_1)^{\diamond}_{k}\backslash \overline{\Sh}_{K}^{\ext}
    (\sG_1,\sX_1)_{k,b_1}^\diamond.$ We use subscript $\sI$ to denote the counterpart of these objects at Iwahori level. Assume $\ell$ is banal, then $[\sK_v:\sI]$ is prime to $\ell.$
\begin{prop}\label{D: Descent to hyperspecial level}
    Let $\mathfrak{m}\subseteq \TT^S$ be a maximal ideal such that $\mathrm{R}\Gamma\!\left(
    \operatorname{Sh}_{K^v \sK_v}^{\ext}
    (\sG_0,\sX_0)_{\overline{\mathbb{Q}}_p},
    \Lambda
  \right)_{\mathfrak{m}}\neq 0.$ Assume the following conditions hold:
    \begin{enumerate}
        \item $\ell$ is banal at $v.$
        \item $\xi_{\mathfrak{m},v}$ is regular semisimple.
        \item $T_{(p^{-[F:\QQ_p]},1)}$ acts trivially on $\mathrm{R}\Gamma\!\left(
          \operatorname{Sh}_{K^v\sI}^{\ext}
          (\sG_1,\sX_1)_{\overline{\mathbb{Q}}_p},
          \Lambda(n-1)
        \right)_\mathfrak{m}[2n-2].$
        \item $F$ is unramified over $\QQ_p$ and $F\neq \QQ_p.$
        \item $\mathfrak{m}$ is cohomologically generic.
    \end{enumerate}
    Then there is an $\mathcal{H}_{\sK_v}\times \TT^S\times \Frob_v^\ZZ$-equivariant isomorphism
   $${
  H^{2n-2}\!\left(
    X_{\overline{\mathbb{Q}}_p},
    \Lambda(n-1)
  \right)
}_{\mathfrak{m}}
\simeq
\bigoplus_{\substack{
  1 \leq i,j \leq n \\
}}
\operatorname{Hom}_{
  \operatorname{ProCoh}\!\left(
    \widehat{\mathcal{L}}_{[\xi_{\mathfrak{m},v}]}
  \right)
}\!\left(
  \mathcal{O}_{X_{\emptyset}}(\varepsilon_i-\varepsilon_j),
  \overline{\mathfrak{I}}_{\mathfrak{m}}^{1}(-\chi)
\right).$$ Here $\chi=(1,\dots,1)\in \XX^\bullet(\hat T).$ In particular, $\LL^{\unip}(T_{V_{\mu_{1,1}}}((i_1)_*(\mathrm{c\text{-}Ind}_{\sK_v}^{\GL_n(F)}\Lambda)_{\xi_{\mathfrak{m},v}}))\simeq  \bigoplus_{\substack{
  1 \leq i,j \leq n \\
}}\mathcal{O}_{X_{\emptyset}}(\varepsilon_i-\varepsilon_j+\chi).$
    \end{prop}
\begin{proof}
    Consider the Hecke projector $e_{\sK_v}$ from $\text{c-Ind}_\sI^{G(F)}\Lambda$ to $\text{c-Ind}_{\sK_v}^{G(F)}\Lambda.$ Then $$e_{\sK_v}{\mathrm{R}\Gamma\!\left(
    X_{\sI,\overline{\mathbb{Q}}_p},
    \Lambda(n-1)
  \right)
}_{\mathfrak{m}}[2n-2]={\mathrm{R}\Gamma\!\left(
    X_{\overline{\mathbb{Q}}_p},
    \Lambda(n-1)
  \right)
}_{\mathfrak{m}}[2n-2].$$
    Then the result follows from Proposition~\ref{R: Hecke action and fixed vector}, Theorem~\ref{C: YZ's main result} and especially \cite[Theorem 4.19]{YZ25}. The fact that taking $\sK_v$-invariants is an exact functor is also needed.
\end{proof}

As $X$ is smooth and proper, this gives a description of $H_{\acute{e}t}^{2n-2}(
    X_{k},
    \Lambda(n)
 )
_{\mathfrak{m}}.$
Let $x_\std=(x_1,\dots,x_n)$ be the lift of $\xi_{\mathfrak{m},v}$ in $\hat T(\Lambda)$ such that $x_i=qx_{j}$ only if $i=j-1.$
By considering the geometric Frobenius action $\phi=\sigma^{-1}$ on $H_{\acute{e}t}^{2n-2}(
    X_{k},
    \Lambda(n)
 )
_{\mathfrak{m}},$ we get 
$$
H^1(k_F,H_{\acute{e}t}^{2n-2}(
    X_{k},
    \Lambda(n)
_{\mathfrak{m}}))=\bigoplus_{\substack{
  1 \leq i,j\leq n
}}
\frac{\operatorname{Hom}_{
  \operatorname{ProCoh}\!\left(
    \widehat{\mathcal{L}}_{[\xi_{\mathfrak{m},v}]}
  \right)
}\!\left(
  \mathcal{O}_{X_{\emptyset}}(\varepsilon_{i}-\varepsilon_{j}),
  \overline{\mathfrak{I}}_{\mathfrak{m}}^{1}(-\chi)
\right)}{(\zeta^{-1} q^{-1}\frac{\tilde u_j}{\tilde u_{i}}-1)},
$$
where $\tilde u_1,\dots,\tilde u_{n}$ are defined in Remark~\ref{L:universal Frob eigenvalue} and $\zeta:=\tilde u_1\tilde u_2\dots\tilde u_n.$ Since $\Lambda=\overline\FF_l,$ if $\zeta=1$ on $H_{\acute{e}t}^{2n-2}(
    X_{k},
    \Lambda(n)
_{\mathfrak{m}}),$
$$
H^1(k_F,H_{\acute{e}t}^{2n-2}(
    X_{k},
    \Lambda(n)
_{\mathfrak{m}}))=\bigoplus_{\substack{
  1 \leq i\leq n-1 \\ x_i=qx_{i+1}
}}
\frac{\operatorname{Hom}_{
  \operatorname{ProCoh}\!\left(
    \widehat{\mathcal{L}}_{[\xi_{\mathfrak{m},v}]}
  \right)
}\!\left(
  \mathcal{O}_{X_{\emptyset}}(\varepsilon_{i+1}-\varepsilon_{i}),
  \overline{\mathfrak{I}}_{\mathfrak{m}}^{1}(-\chi)
\right)}{(q^{-1}\frac{\tilde u_i}{\tilde u_{i+1}}-1)}.
$$

Now we want to do the same thing for $U.$ We need to modify the method of \cite[Theorem 4.19]{YZ25}.

Consider the correspondence 
$$
S_{\mathcal{F}}^{\glob,\corr}:=(\cX_\sI,(\loc_v)^*\delta^*\cS_{\mu_{1,1}})\rightarrow (\cX_\sI,(\loc_v)^*\delta^*\cS_{\mu_{1,1}})
$$
and 
$$
S_{\mathcal{F},C}^{\glob,\corr}:=(\cX_{\sI,C},(\loc_v)^*\delta^*\cZ_{\mu_{1,1}})\rightarrow (\cX_{\sI,C},(\loc_v)^*\delta^*\cZ_{\mu_{1,1}}).
$$
By \cite[Lemma 4.46]{YZ25}, $(\loc_v)^*\delta^*\cZ_{\mu_{1,1}}\simeq j_{\cX_{\sI}*}\Lambda(n-1)[2n-2]$ and $(\loc_v)^*\delta^*\cS_{\mu_{1,1}}\simeq \Lambda(n-1)[2n-2].$ 

Consider the following Cartesian diagram over the generic fiber,
\begin{center}
    \begin{tikzpicture}[
        x=1cm, y=1cm, >=stealth,
        vertex/.style={inner sep=2pt, outer sep=1pt, font=\normalsize},
        full/.style={->, draw=blue!23!black, line width=.55pt},
        restricted/.style={->, draw=teal!76!black, line width=.67pt},
        depth/.style={->, draw=violet!56!black, line width=.55pt},
        bridge/.style={preaction={draw=white, arrows=-, line width=2.8pt}},
        lab/.style={font=\small, inner sep=1.6pt, text=black}
        ]
        \fill[teal!7] (6.10,2.78) -- (8.10,4.17) --
        (8.10,1.39) -- (6.10,0) -- cycle;
        \node[vertex] (flt) at (0,2.78) {$\cX_{\sI,C}$};
        \node[vertex] (fmt) at (6.10,2.78) {$\cX_{\sI,C}\times_{\cX_{C}} \cX_{\sI,C}$};
        \node[vertex] (frt) at (12.20,2.78) {$\cX_{\sI,C}$};
        \node[vertex] (flb) at (0,0) {$\mathbb{B}I$};
        \node[vertex] (fmb) at (6.10,0) {$\sI\backslash \sK_v/\sI$};
        \node[vertex] (frb) at (12.20,0) {$\mathbb{B}\sI$};
        \node[vertex] (blt) at (2.00,4.17) {$\cX_{\sI,C}$};
        \node[vertex] (bmt) at (8.10,4.17) {$\mathrm{Hk}_1(\cX_{\sI,C})$};
        \node[vertex] (brt) at (14.20,4.17) {$\cX_{\sI,C}$};
        \node[vertex] (blb) at (2.00,1.39) {$\mathbb{B}\sI$};
        \node[vertex] (bmb) at (8.10,1.39) {$\sI\backslash G(\QQ_p)/\sI$};
        \node[vertex] (brb) at (14.20,1.39) {$\mathbb{B}\sI$};
        \draw[full] (bmt) -- node[lab,above] {$c_l$} (blt);
        \draw[full] (bmt) -- node[lab,above] {$c_r$} (brt);
        \draw[full] (bmb) -- node[lab,above] {$h_l$} (blb);
        \draw[full] (bmb) -- node[lab,above] {$h_r$} (brb);
        \draw[full] (blt) -- node[lab,pos=.68,right] {$f_1$} (blb);
        \draw[full] (bmt) -- node[lab,pos=.68,right] {$\rho$} (bmb);
        \draw[full] (brt) -- node[lab,pos=.68,right] {$f_2$} (brb);
        \draw[restricted,bridge] (flt) -- node[lab,pos=.30,left] {$f_1$} (flb);
        \draw[restricted,bridge] (fmt) -- node[lab,pos=.30,left] {$\rho'$} (fmb);
        \draw[restricted,bridge] (frt) -- node[lab,pos=.30,left] {$f_2$} (frb);
        \draw[restricted,bridge] (fmt) -- node[lab,above] {$c'_l$} (flt);
        \draw[restricted,bridge] (fmt) -- node[lab,above] {$c'_r$} (frt);
        \draw[restricted,bridge] (fmb) -- node[lab,above] {$h_l'$} (flb);
        \draw[restricted,bridge] (fmb) -- node[lab,above] {$h_r'$} (frb);
        \draw[depth] (flt) -- node[lab,above left] {$\mathrm{id}$} (blt);
        \draw[depth] (fmt) -- node[lab,above left] {$j$} (bmt);
        \draw[depth] (frt) -- node[lab,above left] {$\mathrm{id}$} (brt);
        \draw[depth] (flb) -- node[lab,above left] {$\mathrm{id}$} (blb);
        \draw[depth] (fmb) -- node[lab,above left] {$i$} (bmb);
        \draw[depth] (frb) -- node[lab,above left] {$\mathrm{id}$} (brb);
    \end{tikzpicture}.
\end{center}
Here the middle shaded diagram is Cartesian as $\sI\backslash \sK_v/\sI\times_{\sI\backslash G(\QQ_p)/\sI}\mathrm{Hk}_1(\cX_{\sI,C})\simeq \sI\backslash \sK_v/\sI\times_{\mathbb{B}\sI}\cX_{\sI,C}\simeq \cX_{\sI,C}\times_{\cX_{C}} \cX_{\sI,C}.$ Note that $c_l'$ and $c_r'$ are natural projection maps.
Choose a suitable $\cF$ such that $\varepsilon_\cF\cdot f_\cF$ gives $e_{\sK_v}\in \cH_\sI.$ Define a cohomological correspondence $(\sI\backslash \sK_v/\sI,u):(\mathbb{B}\sI,\Lambda(n-1)[2n-2])\rightarrow (\mathbb{B}\sI,\Lambda(n-1)[2n-2])$ supported on $\sI\backslash\sK_v/\sI$ by $\frac{1}{[\sK_v:\sI]}$ times
$$
(h_l^{'})^*\Lambda(n-1)[2n-2]\simeq \Lambda(n-1)[2n-2]\simeq (h_r^{'})^!\Lambda(n-1)[2n-2].
$$
Then $S_{\mathcal{F},C}^{\glob,\corr}$ is $\rho^*i_*u=j_*(\rho')^*u$. 
Now consider the proper forgetful morphism $f:\cX_\sI\rightarrow \cX,$ which is finite \'etale on generic fibers. Denote by $p_l,p_r$ the natural projection maps of $\cX_{\sI}\times_{\cX}\cX_{\sI}$ to $\cX_{\sI}.$
Consider the cohomological correspondence 
$(\cX_{\sI}\times_{\cX}\cX_{\sI},v):(\cX,j_{\cX_\sI,*}\Lambda(n-1)[2n-2])\to (\cX,j_{\cX_\sI,*}\Lambda(n-1)[2n-2])$ defined by $\frac{1}{[\sK_v:\sI]}$ times 
$$
p_l^*j_{\cX_{\sI},*}\Lambda(n-1)[2n-2]\to j_{\cX_{\sI}\times_{\cX}\cX_{\sI},*}(c_l')^*\Lambda(n-1)[2n-2]\simeq  j_{\cX_{\sI}\times_{\cX}\cX_{\sI},*}(c_r')^!\Lambda(n-1)[2n-2]\simeq p_r^!j_*\Lambda(n-1)[2n-2].
$$
Then $j_{\cX_{\sI,O_C}\times_{\cX_{O_C}}\cX_{\sI,O_C}}^*v=(\rho')^*u.$ Also note that there is a natural proper embedding $i': \cX_{\sI,O_C}\times_{\cX,O_C}\cX_{\sI,O_C}\to \mathrm{Hk}_1^Y(\cX_{\sI,O_C})\to \mathrm{Hk}_1(\cX_{\sI,O_C}).$ Here $Y=L^+\cI\backslash L^+\cK_v/L^+\cI.$ As $j_{\mathrm{Hk}^Y_1(\cX_{\sI,O_C})}^*i'_* v=j_{\mathrm{Hk}^Y_1(\cX_{\sI,O_C})}^* S_{\cF}^{\glob,\corr}$ and by Proposition~\ref{C:extension of correspondence}, $i'_* v=S_{\cF}^{\glob,\corr}.$ As $f_\eta\circ c_l'=f\circ c_r'$ and $f\circ p_l'=f\circ p_r',$
we put $f_*(S_{\mathcal{F}}^{\glob,\corr})=f_*v$ and $f_{\eta,*}(S_{\mathcal{F},C}^{\glob,\corr})=f_{\eta,*}(\rho')^*u$ given by Construction \ref{C: functoriality of cohomological correspondence}(4). Denote $\pi_\sI,\pi_{\sK_v}$ the structure morphism of $\cX_{\sI,O_C}$ and $\cX_{\sK_v,O_C}$ to $\Spd O_C.$ Then $\pi_{\sK_v,*}f_*(S_{\mathcal{F}}^{\glob,\corr})=\pi_{\sI,*}(S^{\glob,\corr}_{\cF}).$
Note that $f_*(\loc_v)^*\delta^*\cZ_{\mu_{1,1}}=j_{\cX,*}f_{\eta,*}\Lambda(n-1)[2n-2],$ we can also consider the average map defined by the finite etale map $f_{\eta}$ on $f_{\eta,*}\Lambda(n-1)[2n-2]$ denoted by $e_\eta$ and its induced map $j_{\cX,*}e_\eta.$ Then by definition, $f_{\eta,*}(S_{\mathcal{F},C}^{\glob,\corr})=e_\eta$ and thus $f_*(S_{\mathcal{F}}^{\glob,\corr})=j_{\cX,*}e_\eta$ by Proposition~\ref{C:extension of correspondence}. After passing to the special fiber, this shows that the image of $f_*(S_{\mathcal{F}}^{\glob,\corr})$ is $\Lambda(n-1)[2n-2]$ as
$X$ is smooth. Note that $e_{\sK_v}$ is a function stable under taking invariance, so we have the same result for $f_*\mathbb{D}^{\mathrm{verd}}(S_{\mathcal{F}}^{\glob,\corr}).$

Consider the following Cartesian cube:
\[
\resizebox{0.5\textwidth}{!}{$
\begin{tikzcd}[
  ampersand replacement=\&,
  row sep=3em,
  column sep=2em
]
\bigl(
  U_k^\perf
\bigr)
  \arrow[rr, "\mathrm{loc}_v"]
  \arrow[dd, "\mathrm{Nt}^{\mathrm{glob}}"']
  \arrow[dr, hook]
\& \&
\bigl(
  \mathrm{Sht}^{\mathrm{loc}}_{K_v,\mu_{1,1}}
\bigr)^{\mathrm{nb}}
  \arrow[dd, dashed, "\mathrm{Nt}" near start]
  \arrow[dr, hook]
\&
\\
\&
X_k^{\mathrm{perf}}
  \arrow[rr, "\mathrm{loc}_v", crossing over]
  \arrow[dd, "\mathrm{Nt}^{\mathrm{glob}}"',
         crossing over]
\& \&
\mathrm{Sht}^{\mathrm{loc}}_{K_v,\mu_{1,1}}
  \arrow[dd, "\mathrm{Nt}"]
\\
\bigl(\mathrm{Igs}_{K^v}^{1}\bigr)^{\mathrm{nb}}
  \arrow[rr, dashed, "\mathrm{loc}_v^0"']
  \arrow[dr, hook]
\& \&
\mathrm{Isoc}_{G_0,\leq\mu_{1,1}^*}^{\mathrm{nb}}
  \arrow[dr, hook]
\&
\\
\&
\mathrm{Igs}_{K^v}^{1}
  \arrow[rr, "\mathrm{loc}_v^0"']
\& \&
\mathrm{Isoc}_{G_0,\leq\mu_{1,1}^*}.
\end{tikzcd}
$}
\]

We also have a similar cube at Iwahori level. We refer to \cite[Corollary 7.6, Remark 7.7]{DvHKZ24} for the compatibility of $\loc_v$ for different level structure. Let $\iota$ be the open immersion of the nonbasic locus.
Then
\begin{align*}
    \mathrm{R}\Gamma(U_{\sI,k},\iota^*R\Psi\Lambda(n-1))[2n-2]&=\mathrm{R}\Gamma(U_{\sI,k},\iota^*(\loc_v)^!\delta^!\cZ_{\mu_{1,1}})\\
    &=\mathrm{R}\Gamma(U_k,\iota^*f_{k,*}(\loc_v)^!\delta^!\cZ_{\mu_{1,1}}))\\
    &=\mathrm{R}\Gamma(X_k,\iota_*\iota^*f_{k,*}(\loc_v)^!\delta^!\cZ_{\mu_{1,1}})
\end{align*}
Let $c_{X_k}:(X_k^\Diamond)_{\acute{e}t}\rightarrow (X_k)_{\acute{e}t}$ be the analytification functor between \'etale sites and $j_X:\cX_k=X_k^\diamond\rightarrow X_k^\Diamond$ be the natural open immersion before. Then by \cite[Lemma 4.48]{YZ25} in the proper case, 
\begin{align*}
    \mathrm{R}\Gamma(U_{\sI,k}^\perf,\iota^*R\Psi\Lambda(n-1))[2n-2]&=\mathrm{R}\Gamma(\cX_k,(j_X)^*(c_X)^*\iota_*\iota^*f_{k,*}(\loc_v)^!\delta^!\cZ_{\mu_{1,1}})\\
    &=\mathrm{R}\Gamma(\cX_k,\iota_*\iota^*f_{k,*}(\loc_v)^*\delta^*\cZ_{\mu_{1,1}})
\end{align*}
By the discussion above,
\begin{align*}
    \iota_*\iota^*f_{k,*}\mathbb{D}^{\mathrm{verd}}(S_{\mathcal{F},k}^{\glob,\corr})\mathrm{R}\Gamma(\cX_k,\iota_*\iota^*f_{k,*}(\loc_v)^*\delta^*\cZ_{\mu_{1,1}})&=
    \mathrm{R}\Gamma(\cX_k,\iota_*\iota^*\Lambda(n-1))[2n-2]\\
    &=\mathrm{R}\Gamma(\cU,\Lambda(n-1))[2n-2]\\
    &=\mathrm{R}\Gamma(U_k,\Lambda(n-1))[2n-2].
\end{align*}
The last equation uses \cite[Lemma 4.1]{GL25} as a non-compact version of \cite[Lemma 4.48]{YZ25}.

On the other hand, 
\begin{align*}
    \mathrm{R}\Gamma(U_{\sI,k},\iota^*R\Psi\Lambda(n-1))[2n-2]&=\mathrm{R}\Gamma(X_{\sI,k},\iota_*\iota^*(\loc_v)^!\delta^!\cZ_{\mu_{1,1}})\\
    &=\mathrm{R}\Gamma(X_{\sI,k},\mathbb{D}^{\mathrm{verd}}((\loc_v)^!\iota_!\iota^!\delta^!\cZ_{\mu_{1,1}}))
\end{align*}
Here we use that $\loc_v$ is pseudo cohomologically pro-smooth by \cite[Theorem 4.1]{YZ25} and we use $f_k$ to denote the induced map on moduli space of shtukas by abuse of notation. 

Denote by $\pi_\sI:X_{\sI,k}\rightarrow \Spec k$ and $\pi:X_{k}\rightarrow \Spec k.$ Then $ \pi_{\sI,*}(\mathbb{D}^{\mathrm {verd}}(\iota_!\iota^!S_{\mathcal{F}}^{\glob,\corr,!}))$ can be identified with $\Nt_*\iota_!\iota^!(S_{\mathcal{F}}^{\corr,!})=\iota_!\iota^!\Nt_*(S_{\mathcal{F}}^{\corr,!})$ by \cite[Lemma 4.23]{YZ25} and Proposition~\ref{C: Property of cohomological correspondence}. Note that also by Proposition~\ref{C: Property of cohomological correspondence}, $$\pi_{\sI,*}(\mathbb{D}^{\mathrm {verd}}(\iota_!\iota^!S_{\mathcal{F}}^{\glob,\corr,!}))=\pi_*f_*(\mathbb{D}^{\mathrm {verd}}(\iota_!\iota^!S_{\mathcal{F}}^{\glob,\corr,!}))=\pi_*\iota_*\iota^*f_*(\mathbb{D}^{\mathrm {verd}}(S_{\mathcal{F}}^{\glob,\corr,!})).$$

So to understand the action $\iota_*\iota^*f_{k,*}\mathbb{D}^{\mathrm{verd}}(S_{\mathcal{F},k}^{\glob,\corr})$ on $\iota_*\iota^*f_{k,*}\mathbb{D}^{\mathrm{verd}}(S_{\mathcal{F},k}^{\glob,\corr}),$ it suffices to understand the action of $\iota_!\iota^!\Nt_*(S_{\mathcal{F}}^{\corr,!}).$
Note that
$$
\mathrm{R}\Gamma(U_{\sI,k},\iota^*R\Psi\Lambda(n-1))[2n-2]=\operatorname{Hom}_{
  \operatorname{\Shv^{\widehat \unip}}{(\Isoc_G,\Lambda)}
}\!\left(
  \iota_!\iota^!\Nt_*\delta^*\cZ_{\mu_{1,1}},\cP^{\widehat{\unip}}(\cI gs_{K^v}^1)
\right).
$$
It suffices to understand the action of $\iota_!\iota^!\Nt_*(S_{\mathcal{F}}^{\corr,!})$ on $\iota_!\iota^!\Nt_*\delta^*\cZ_{\mu_{1,1}}.$
As $\Nt_*(S_{\mathcal{F}}^{\corr,!})$ corresponds to the operator 
$$
S^{\spec}_{\cF}:\widetilde{V}_{\mu_{1,1}}\otimes \CohSpr\rightarrow \widetilde{V}_{\mu_{1,1}}\otimes \CohSpr
$$
under $\LL^\unip$ by Proposition~\ref{S: Relation of S operators}, which is induced by $e_{\sK_v}$ on $\text{c-Ind}_\sI^{G(F)}\Lambda,$ we have 
$$
\mathrm{R}\Gamma(U_k,\Lambda(n-1))[2n-2]=\operatorname{Hom}_{
  \operatorname{\Shv^{\widehat \unip}(\Isoc_G,\Lambda)}
}\!\left(
  \iota_!\iota^!T_{V_{\mu_{1,1}}}((i_1)_*\mathrm{c\text{-}Ind}_{\sK_v}^{\GL_n(F)}\Lambda),\cP^{\widehat{\unip}}(\cI gs_{K^v}^1)
\right).
$$
Thus we get the final result of this section:
\begin{prop}\label{D: nonbasic locus}
    Suppose we are in the condition of Proposition~\ref{D: Descent to hyperspecial level}. 
    There is an $\TT^S\times \Frob_v^\ZZ$-equivariant isomorphism
       $$
    \mathrm{R}\Gamma(U_k,\Lambda(n-1))[2n-2]=\operatorname{Hom}_{
  \operatorname{\Shv^{\widehat \unip}(\Isoc_G,\Lambda)}
}\!\left(
  \iota_!\iota^!T_{V_{\mu_{1,1}}}((i_1)_*\mathrm{c\text{-}Ind}_{\sK_v}^{\GL_n(F)}\Lambda),\cP^{\widehat{\unip}}(\cI gs_{K^v}^1)
\right).
$$
\end{prop}
\begin{proof}
    To see the $\TT^S$-equivariance, it suffices to note that the action of $\TT^S$ is on $\cP^{\widehat{\unip}}(\cI gs_{K^v}^1).$

    To see the $\Frob_v^\ZZ$-equivariance, it suffices to show the isomorphism
    $$
    \mathrm{R}\Gamma(X_{\sI,k},\iota_*\iota^*R\Psi\Lambda(n-1))[2n-2]=\operatorname{Hom}_{
    \operatorname{\Shv^{\widehat \unip}}{(\Isoc_G,\Lambda)}
    }\!\left(
    \iota_!\iota^!\Nt_*\delta^*\cZ_{\mu_{1,1}},\cP^{\widehat{\unip}}(\cI gs_{K^v}^1)
    \right)
    $$ as $\mathrm{R}\Gamma(U_{\sI,k},\iota^*R\Psi\Lambda(n-1))[2n-2]=\mathrm{R}\Gamma(X_{\sI,k},\iota_*\iota^*R\Psi\Lambda(n-1))[2n-2]$ and $\mathrm{R}\Gamma(U_k,\Lambda(n-1))[2n-2]$ is obtained from $\mathrm{R}\Gamma(X_{\sI,k},\iota_*\iota^*R\Psi\Lambda(n-1))[2n-2]$ by considering the action of $e_{\sK_v},$ which commutes with $\Frob_v.$
    Note that we do not assume that $T_{(p^{-[F:\QQ_p]},1)}$ acts trivially on $\mathrm{R}\Gamma(X_{\sI,k},\iota_*\iota^*R\Psi\Lambda(n-1))[2n-2]$ here. The Frobenius action on the right hand side is suppose to be the composition of the Frobenius action induced by $V_{\mu_{1,1}}$ and the Hecke action $T_{(p^{-[F:\QQ_p]},1)}.$ It suffices to identify the action induced by $\Frob_{\operatorname{Sht}_{\cI,\mu_{a,1}}^{\mathrm{loc}}}$ with the Frobenius action induced by $V_{\mu_{1,1}}.$ Here $\cK_v$ is the Iwahori group scheme determined by $\sI$ over $\ZZ_p.$ But this follows from \cite[Lemma 4.25]{YZ25} for $G_0$ as \cite[Lemma 4.23]{YZ25} is stated for arbitrary $\cF.$ 
\end{proof}

\section{Proof of the main theorem}\label{P}
This section is devoted to prove the main result. Assume that $\ell$ is banal, $\mathfrak{m}$ is cohomologically generic and $\xi_{\mathfrak{m},v}$ is regular semisimple. Let $G=\GL_n$ defined over $F$ and $T\subseteq B\subseteq G$ be the maximal torus and Borel subgroup chosen as before. We also fix $\hat T\subseteq \hat B\subseteq \hat G$ to be its dual group.
Choose $x_{\std}=\{x_1,\dots,x_n\}\in \hat T(\Lambda)$ to be the lift of $\xi_{\mathfrak{m},v}$ such that $x_i=qx_j$ only if $j=i+1.$ Recall $Q_{\xi_{\mathfrak{m},v}}$ and $P_x$ for $x\in \hat T(\Lambda)$ any lift of $\xi_{\mathfrak{m},v}$ defined in Definition \ref{R: level raising pair}. Let $\chi=(1,\dots,1)\in \XX^\bullet(\hat T)$ and $\varepsilon_i\in X^\bullet(\hat T)$ for $i=1,\dots,n$ be the fundamental characters.

Let $X=\mathscr{S}_K^{\ext}(\sG_1,\sX_1)$ and $U$ be the nonbasic locus of $X_{k_F}$. Here $K_v=\GL_n(O_F)\subseteq \GL_n(F)$ is a hyperspecial subgroup. Let $Z=X_{k_F}\backslash U$ be its basic locus. Denote the open immersion of $U$ into $X_{k_F}$ by $j$ and the closed immersion of $Z$ by $i.$ We also use the same notation $i$ and $j$ to denote the embeddings of basic and nonbasic loci of $\Isoc_{G_0,\leq \mu_{1,1}^*}.$\footnote{Note that $j$ here is $\iota$ in the previous section.}

\subsection{Coherent sheaf on moduli space of local Langlands parameters}

Recall that the image of $T_{V_{\mu_{1,1}}}((i_1)_*\delta_x)$ under $\LL^{\unip}$ is $\cO_x\otimes \widetilde{V}_{\mu_{1,1}}$ for any $x\in \hat T(\Lambda)$ as a lift of $\xi_{\mathfrak{m},v}.$
For simplicity, let $\cO_{\unr}:=\cO_x$ for any $x\in \hat T(\Lambda)$ a lift of $\xi_{\mathfrak{m},v}$ such that $P_x=\emptyset$ and $\cO_{\unip,i}:=\cO_x$ 
for any $x\in \hat T(\Lambda)$ a lift of $\xi_{\mathfrak{m},v}$ such that $P_x=\{(x_i,x_{i+1})\}.$ 
Denote by $\pi:\cO_{\unip,i}\rightarrow \cO_{\unr}$ 
the natural projection. Let $\cO_{\St,i}$ be the coherent sheaf on
${\hat L}_{\xi_{\mathfrak{m},v}}$ 
determined by $v_j=0$ for $j\neq i$ and $u_i=0.$ Let $\cA_{\sK_v}$ be $(T_{V_{\mu_{1,1}}}((i_1)_*(\mathrm{c\text{-}Ind}_{\sK_v}^{\GL_n(F)}\Lambda)_{\xi_{\mathfrak{m},v}})).$
Also recall the category $\Shv^{\unip}_{\mathrm{f.g}}(\Isoc_G,\Lambda)_{\xi_{\mathfrak{m},v}}$ defined in \cite{YZ25} and
that we have a exact fully faithful functor
$$
\LL^{\unip}: \Shv^{\unip}_{\mathrm{f.g}}(\Isoc_G,\Lambda)_{\xi_{\mathfrak{m},v}} \rightarrow \Coh(\hat L_{\xi_{\mathfrak{m},v}})\subseteq \Coh(\Loc^{\widehat \unip}_{{}^LG,F}).
$$
This also induces an exact fully faithful functor
$$
{\hat \LL}^\unip:=\Pro(\LL^\unip):\Pro\Shv^{\unip}_{\mathrm{f.g}}(\Isoc_G,\Lambda)_{\xi_{\mathfrak{m},v}} \rightarrow \Pro\Coh(\hat L_{\xi_{\mathfrak{m},v}}).
$$

Then we have the following result:
\begin{prop}\label{C: pullback of P_0}
    For $1\leq i< n$ such that $(x_i,x_{i+1})\in Q_{\xi_{\mathfrak{m},v}},$ there exist $\cP^i_0,\cP^i_1\in \Pro\Shv^\unip_{\mathrm{f.g.}}(\Isoc_{G},\Lambda)_{\xi_{\mathfrak{m},v}}$ such that $\hat \LL^{\unip}(\cP^i_0)=\cO_{\unr}(\varepsilon_{i+1}-\varepsilon_{i}+\chi)$ and $\hat\LL^{\unip}(\cP^i_1)=\cO_{\unip,i}(\varepsilon_{i+1}-\varepsilon_{i}+\chi).$ Moreover, we have that $h:j_!j^*\cP^i_0\simeq \cP^i_1$ such that the following diagram is commutative:
    \[
\begin{tikzcd}[row sep=large, column sep=large]
  \mathcal{P}_1
    \arrow[r, "{\pi}"]
    \arrow[d, "h^{-1}"', "\wr"]
  & \mathcal{P}_0
    \arrow[d, equal] \\
  j_!j^*\mathcal{P}_0
    \arrow[r, "\varepsilon_{\mathcal{P}_0}"]
  & \mathcal{P}_0,
\end{tikzcd}
\]
where $\varepsilon_{\cP_0}$ is the counit map for $\cP_0.$
\end{prop}
\begin{proof}
    For simplicity, let $\delta_\sI=\mathrm{c\text{-}Ind}_\sI^{G(F)}\Lambda.$ Then $\delta_{\sI,{\xi_{\mathfrak{m},v}}}=\bigoplus_{x\in \hat T(\Lambda)}\hat\delta_x,$ with $x$ ranges over all the lifts of $\xi_{\mathfrak{m},v}.$ Note that $T_{V_{\mu_{1,1}}}((i_1)_*\delta_{\sI,{\xi_{\mathfrak{m},v}}}))\in \Pro\Shv^{\unip}(\Isoc_G,\Lambda)_{\xi_{\mathfrak{m},v}}$ by \cite[Lemma 3.24]{YZ25}. Also, $\LL^{\unip}(T_{V_{\mu_{1,1}}}((i_1)_*\delta_{\sI,{\xi_{\mathfrak{m},v}}})))=\widetilde{V}_{\mu_{1,1}}\otimes \bigoplus_{x\in \hat T(\Lambda)}\cO_x$ with $x$ ranges over all the lifts of $\xi_{\mathfrak{m},v}.$
    There are natural projection maps $e_0,e_1$ from $\widetilde{V}_{\mu_{1,1}}\otimes \bigoplus_{x\in \hat T(\Lambda)}\cO_x$ to $\cO_{\unr}(\varepsilon_{i+1}-\varepsilon_{i}+\chi)$ and $\cO_{\unip,i}(\varepsilon_{i+1}-\varepsilon_{i}+\chi).$ There are also natural embedding maps $f_0,f_1$ from  $\cO_{\unr}(\varepsilon_{i+1}-\varepsilon_{i}+\chi)$ and $\cO_{\unip,i}(\varepsilon_{i+1}-\varepsilon_{i}+\chi)$ to $\widetilde{V}_{\mu_{1,1}}\otimes \bigoplus_{x\in \hat T(\Lambda)}\cO_x.$ Then by fully-faithfulness of $\hat \LL^{\unip}$ for the map $f_1\circ e_1$ and $f_0\circ e_0,$ we get two morphisms $h_0,h_1$ on $T_{V_{\mu_{1,1}}}((i_1)_*\delta_{\sI,{\xi_{\mathfrak{m},v}}}))$ and define $\cP^i_0,\cP^i_1$ to be the image of $h_0,h_1.$ Then it is easy to see that 
    $$\hat \LL^{\unip}(\cP^i_0)=\cO_{\unr}(\varepsilon_{i+1}-\varepsilon_{i}+\chi)\quad\hat \LL^{\unip}(\cP^i_1)=\cO_{\unip,i}(\varepsilon_{i+1}-\varepsilon_{i}+\chi).$$ We denote the map from $\cP^i_1$ to $\cP^i_0$ induced by natural projection still by $\pi.$

    Let $\alpha_i=\varepsilon_{i}-\varepsilon_{i+1}.$  Then we have the following short exact sequences:
    $$
    0\rightarrow \cO_{\St,i}(\chi)\xrightarrow{v_i} \cO_{\unip,i}(\chi-\alpha_i)\xrightarrow{\pi} \cO_{\unr}(\chi-\alpha_i)\rightarrow 0,
    $$
    $$
    0\rightarrow \cO_{\unr}(\chi)\xrightarrow{u} \cO_{\unip,i}(\chi)\rightarrow \cO_{\St,i}(\chi) \rightarrow 0.
    $$

    Using the second sequence and the fully-faithfulness of $\hat \LL^\unip,$ there exists $\cP^i_2 \in \Pro\Shv^\unip_{\mathrm{f.g.}}(\Isoc_{G},\Lambda)$ such that $\hat \LL^\unip(\cP^i_2)=\cO_{\St,i}(\chi).$
    By \cite[Proposition 5.4]{Yan25}, $\cP^i_2$ is supported on $\Isoc_G^b$ with $b\in B(G,\mu_{1,1})$ the central element. Thus $j^*\cP^i_2=0.$ This shows that $j^* \pi:j^*\cP^i_1\rightarrow j^*\cP^i_0$ is an isomorphism. Note that for any $A \in \Rep^{\widehat \unip}(G(F),\Lambda)^\Adm_{\xi_{\mathfrak{m},v}},$ $A$ can be written as a retract of a finite colimit of $\mathrm{c\text{-}Ind}_\sI^{G(F)}\Lambda$ and $\sI_b=\sI,G_b=G.$ By \cite[Corollary 5.7]{Zhu25}, this shows that $\LL^{\unip}((i_b)_*A)(-\chi)\in \Coh_1(\hat L_{\xi_{\mathfrak{m},v}}).$ Here $i_b:\BB G_b(F)\simeq \Isoc_{G,b}\hookrightarrow \Isoc_G$ is induced by $b\in B(G)$ by Proposition~\ref{A:Main theorem} and $\Coh_1(\hat L_{\xi_{\mathfrak{m},v}})$ is the essential image of the category $\Rep^{\widehat \unip}(G(F),\Lambda)^\Adm_{\xi_{\mathfrak{m},v}}$ under the functor $\LL^{\unip}\circ (i_1)_*.$ 
    $\Hom(\cP^i_1,i_{b,*}A)=0$ for any $A\in \Rep^{\widehat \unip}(G(F),\Lambda)_{\xi_{\mathfrak{m},v}}^{\Adm}$ is equivalent to $\Hom(\cO_{\unip,i}(-\alpha_i),\cO_Z(\alpha_P)[m])=0$ where $m$ is an integer, $\cO_Z$ is the coherent sheaf of $\hat L_{\xi_{\mathfrak{m},v}}$ determined by $\Lambda[v_j]_{j\in Q_{\xi_{\mathfrak{m},v}}}$ and $\alpha_P=\sum_{j\in \alpha_P} \alpha_j$ with $P\subseteq Q_{\xi_{\mathfrak{m},v}}$ by the proof of \cite[Proposition 5.4]{Yan25}. Then it follows from considering a resolution of $\cO_{\unip,i}(-\alpha_i)$ inductively as in \cite[Lemma 5.6]{Yan25} and \cite[Proposition 5.5 (1)]{Yan25}
  Thus $\Hom(i_b^*\cP^i_1,A)=0,$ which implies that $i_b^*\cP^i_1=0.$
    Consider the counit maps for $\cP^i_1$ and $\cP^i_0$ and the functoriality for $\pi:$
    \[
    \begin{tikzcd}[row sep=large, column sep=large]
      j_!j^*\mathcal P^i_1
        \arrow[r, "\varepsilon_{\mathcal P^i_1}", "\sim"']
        \arrow[d, "{j_!j^*(\pi)}"', "\sim"]
      & \mathcal P^i_1
        \arrow[d, "\pi"] \\
      j_!j^*\mathcal P^i_0
        \arrow[r, "\varepsilon_{\mathcal P^i_0}"']
      & \mathcal P^i_0 .
    \end{tikzcd}.
    \] Here $\varepsilon_{\cP^i_1}$ is an isomorphism for the same reason as above. Then take $h=\varepsilon_{\cP^i_1}\circ j_!j^*(\pi)^{-1}$ and the commutativity of the diagram follows.
\end{proof}

As $\hat \LL^\unip$ is fully faithful, the Frobenius actions on $\cO_{\unr}(\varepsilon_{i+1}-\varepsilon_i+\chi)$ and $\cO_{\unip,i}(\varepsilon_{i+1}-\varepsilon_i+\chi)$ induce morphisms on $\cP_{0}^i,\cP_{1}^i,$ denoted by $f_0^i,f_1^i.$ Then $\pi\circ f_1^i=f_0^i\circ \pi.$ By the functoriality of $\varepsilon_{\cP_1^i},\varepsilon_{\cP_1^i}$ and $j_!j^*,$ $h\circ j_!j^*f_0^i=f_1^i\circ h.$
\subsection{Proof of the main result}
Using the same method in the proof, we can show that $\cP^i_0$ is also a direct summand of $\cA_{\sK_v}.$ Also there are subsheaves $\cP^{\widehat \unip}(\cI gs_{K^v}^1)_\mathfrak{m}$ and $\cP^{\widehat \unip}(\cI gs_{K^v}^1)_{\mathfrak{m},\xi_{\mathfrak{m},v}}$ of $\cP^{\widehat \unip}(\cI gs_{K^v}^1)_\mathfrak{m}$ whose images under $\LL^\unip$ are $\mathfrak{I}_\mathfrak{m}^1$ and $\overline{\mathfrak{I}}_\mathfrak{m}^1.$ Denote by $g_0:H^1(k_F,H_{\mathrm{\acute{e}t}}^{2n-2}(X_k,\Lambda(n))_{\mathfrak m})\rightarrow H^1(k_F,H^{2n-2}_{\acute{e}t}(U_k,\Lambda(n))_\mathfrak{m})$ the map induced by $j^*: H_{\mathrm{\acute{e}t}}^{2n-2}(X_k,\Lambda(n))_{\mathfrak m}\rightarrow H^{2n-2}_{\acute{e}t}(U_k,\Lambda(n))_\mathfrak{m}.$ Note that $$H^1(k_F,H_{\mathrm{\acute{e}t}}^{2n-2}(X_k,\Lambda(n))_{\mathfrak m})=\bigoplus_{i}\frac{\Hom_{\Pro\Shv^{\widehat\unip}(\Isoc_{G},\Lambda)}(\cP^i_0,\cP^{\widehat \unip}(\cI gs_{K^v}^1)_{\mathfrak{m},\xi_{\mathfrak{m},v}})}{q^{-1}\Phi_i-1},$$ where $\Phi_i$ is induced by the geometric Frobenius action on $\operatorname{Hom}_{
  \operatorname{ProCoh}\!\left(
    \widehat{\mathcal{L}}_{[\xi_{\mathfrak{m},v}]}
  \right)
}\!\left(
  \mathcal{O}_{X_{\emptyset}}(\varepsilon_{i+1}-\varepsilon_{i}),
  \overline{\mathfrak{I}}_{\mathfrak{m}}^{1}(-\chi)
\right)$ and $i$ ranges over integers such that $(x_i,x_{i+1})\in Q_{\xi_{\mathfrak{m},v}}.$ 
By Proposition~\ref{D: nonbasic locus},
$$
    H^{2n-2}_{\acute{e}t}(U_k,\Lambda(n-1))_{\mathfrak{m}}=H^0\operatorname{Hom}_{
  \operatorname{\Shv^{\widehat \unip}(\Isoc_G,\Lambda)}
}\!\left(
  j_!j^!\cA_{\sK_v},\cP^{\widehat \unip}(\cI gs_{K^v}^1)_\mathfrak{m}
\right).
$$
Review the proof of Proposition~\ref{D: nonbasic locus}, the restriction $j^*$ is induced by the counit map 
$
\varepsilon_{\mathcal \cA_{\sK_v}}:j_!j^*\cA_{\sK_v}\to \cA_{\sK_v}
$ on the right hand side.

By the commutative diagram
\[
    \begin{tikzcd}[row sep=large, column sep=large]
      j_!j^*\cA_{\sK_v}
        \arrow[r, "\varepsilon_{\mathcal \cA_{\sK_v}}"]
        \arrow[d]
      & \mathcal \cA_{\sK_v}
        \arrow[d] \\
      j_!j^*\mathcal P^i_0
        \arrow[r, "\varepsilon_{\mathcal P^i_0}"']
      & \mathcal P^i_0 ,
    \end{tikzcd}
\]Proposition \ref{D: nonbasic locus} and Proposition \ref{C: pullback of P_0}, $g_0$ factors through the map
$$\Pi:
\bigoplus_{i}\frac{\Hom_{\Pro\Shv^{\widehat\unip}(\Isoc_{G},\Lambda)}(\cP^i_0,\cP^{\widehat \unip}(\cI gs_{K^v}^1)_{\mathfrak{m},\xi_{\mathfrak{m},v}})}{q^{-1}\Phi_i-1}\rightarrow \bigoplus_{i}\frac{\Hom_{\Pro\Shv^{\widehat\unip}(\Isoc_{G},\Lambda)}(\cP^i_1,\cP^{\widehat \unip}(\cI gs_{K^v}^1)_{\mathfrak{m},\xi_{\mathfrak{m},v}})}{q^{-1}\Phi_i-1},
$$
where the $i$-th component is induced by the natural projection from $\cP_1^i$ to $\cP_0^i.$
Applying $\LL^\unip,$ $g_0$ factors through
\[
\begin{aligned}
\mathbb{L}^{\mathrm{unip}}(\Pi)\colon
&\quad
\bigoplus_i
\frac{
  \operatorname{Hom}_{\mathrm{ProCoh}
    (\widehat{\mathcal L}_{[\xi_{\mathfrak m,v}]})}
  \bigl(
    \mathcal O_{\mathrm{unr}}(\varepsilon_{i+1}-\varepsilon_i+\chi),
    \overline{\mathfrak I}_{\mathfrak m}^{1}
  \bigr)
}{
  q^{-1}\frac{\tilde u_i}{\tilde u_{i+1}}-1
}
\\[1ex]
\longrightarrow
&\quad
\bigoplus_i
\frac{
  \operatorname{Hom}_{\mathrm{ProCoh}
    (\widehat{\mathcal L}_{[\xi_{\mathfrak m,v}]})}
  \bigl(
    \mathcal O_{\mathrm{unip},i}(\varepsilon_{i+1}-\varepsilon_i+\chi),
     \overline{\mathfrak I}_{\mathfrak m}^{1}
  \bigr)
}{
  q^{-1}\frac{\tilde u_i}{\tilde u_{i+1}}-1
}.
\end{aligned}
\]
To show $g_0=0,$ it suffices to show $\mathbb{L}^{\mathrm{unip}}(\Pi)=0.$

By Proposition~\ref{C: indefinite Ihara lemma} and Proposition~\ref{C: indefinite Ihara lemma 2}, there is a surjection 
$$
\Pi': 
\bigoplus_{i}{\Hom_{\operatorname{ProCoh}(
    \widehat{\mathcal{L}}_{[\xi_{\mathfrak{m},v}]})}(\cO_{\unip,i}(\varepsilon_{i+1}-\varepsilon_i+\chi), \overline{\mathfrak I}^1_\mathfrak{m})}\rightarrow
\bigoplus_{i}{\Hom_{\operatorname{ProCoh}(
    \widehat{\mathcal{L}}_{[\xi_{\mathfrak{m},v}]})}(\cO_{\unr}(\varepsilon_{i+1}-\varepsilon_i+\chi), \overline{\mathfrak I}^1_\mathfrak{m})},
$$ which is induced by $\cO_{\unr,i}\xrightarrow{u_i} \cO_{\unip,i}$ for all $i$ appearing in the direct sum. 
Thus $\Pi\circ\Pi'$ is induced by $\cO_{\unip,i}\xrightarrow{u_i} \cO_{\unip,i}$ for all $i$ appearing in the direct sum. Note that $q^{-1}\frac{\tilde u_i}{\tilde u_{i+1}}-1=q^{-1}\frac{u_i}{\tilde u_{i+1}}.$ This shows that the image of $\Pi_i\circ\Pi'_i$ is contained in $q^{-1}\frac{\tilde u_i}{\tilde u_{i+1}}-1$ for all $i$ appearing in the direct sum. By the surjectivity of $\Pi',$ $\Pi=0.$ As $h\circ j_!j^*f_0^i=f_1^i\circ h,$ the map $j_!j^*\cA_{\sK_v}\to j_!j^*\cP_0^i\xrightarrow{h} \cP_1^i$ induces
\begin{multline*}
    (q^{-1}\Phi_i-1)({\Hom_{\Pro\Shv^{\widehat\unip}(\Isoc_{G},\Lambda)}(\cP^i_1,\cP^{\widehat \unip}(\cI gs_{K^v}^1)_{\mathfrak{m},\xi_{\mathfrak{m},v}})})\\
    \subseteq (q^{-1}\Phi_i-1)({\Hom_{\Pro\Shv^{\widehat\unip}(\Isoc_{G},\Lambda)}(j_!j^!\cA_{\sK_v},\cP^{\widehat \unip}(\cI gs_{K^v}^1)_{\mathfrak{m},\xi_{\mathfrak{m},v}})})
\end{multline*}
Hence we finish the proof of Theorem~\ref{A:Main theorem}.

\newpage
\bibliographystyle{alpha}
\bibliography{main}
\end{document}